\documentclass[11pt,reqno]{amsart}

\usepackage{amsmath}
\usepackage{dsfont}  
\usepackage{amsthm}
\usepackage{graphicx}
\usepackage{mathtools}
\usepackage{amsfonts}
\usepackage{amssymb}
\usepackage{hyperref}
\usepackage{enumerate}
\usepackage{enumitem}
\usepackage{bm}
\usepackage{comment}
\usepackage[margin=1 in]{geometry}
\usepackage[normalem]{ulem}
\usepackage{tikz}
\usepackage{tikz-cd}
\usepackage{xcolor}
\usetikzlibrary{matrix,arrows,positioning,automata}
  \usepackage{cancel}

\usepackage[numbers]{natbib}
\usepackage{todonotes}

\numberwithin{equation}{section}
\newtheorem{theorem}{Theorem}[section]
\newtheorem{lemma}[theorem]{Lemma}

\newtheorem{corollary}[theorem]{Corollary}
\newtheorem{assumption}[theorem]{Assumption}

\theoremstyle{definition}
\newtheorem{example}[theorem]{Example}
\newtheorem{definition}[theorem]{Definition}
\newtheorem{remark}[theorem]{Remark}

\def\E{{\mathbb E}}

\def\R{{\mathbb R}}

\def\P{{\mathcal P}}

\def\V{{\mathcal V}}

\def\X{{\mathcal X}}

\def\T{{\mathbb T}}

\def\F{{\mathcal F}}

\newcommand{\bx}{\mathbf{x}}

\DeclareMathOperator*{\argmin}{arg\,min}

\newcommand\cC{\mathcal C}

\newcommand\cF{\mathcal F}

\def \E{\mathbb{E}}
\def \F{\mathbb{F}}

\def \P{\mathbb{P}}

\def \R{\mathbb{R}}

\def \T{\mathbb{T}}

\def \V{\mathbb{V}}

\def \X{\mathbb{X}}

\DeclareMathOperator*{\esssup}{ess\,sup}

\thanks{The first and second authors (in alphabetical order) acknowledge financial support by NSF CAREER award DMS-2143861. The second author acknowledges financial support by AFOSR grant FA9550-23-1-0324.
}
 
\title[The convergence problem for ergodic mean field games]{The convergence problem for ergodic mean field games}
\author{Ludovic Tangpi and Kaiwen Zhang}
\address{Princeton University}
\email{ludovic.tangpi@princeton.edu}
\email{kezhang@princeton.edu}

\begin{document}
\maketitle

\begin{abstract}
The convergence of Nash equilibria of large N-player games to mean field game equilibria has been extensively studied over the past decade, particularly for finite horizon games. For infinite horizon ergodic games, however, this convergence problem remains less well understood and is known to fail in general. In this paper, we address the question for open-loop equilibria in the displacement monotone setting and derive explicit convergence rates. Specifically, we study ergodic games with drift and volatility control, as well as common noise, without requiring time-homogeneous coefficients. Our approach is based on a version of the Pontryagin maximum principle adapted for ergodic control problems and the resulting infinite horizon McKean-Vlasov Forward Backward Stochastic Differential Equations (FBSDEs), for which we prove well-posedness. Solutions to these FBSDEs are shown to correspond to particular equilibria of feedback nature, for which we prove quantitative convergence using uniform in time propagation of chaos estimates. In contrast to the finite horizon setting, the particular equilibria found using FBSDEs need not be unique, and we analyze situations when the convergence result can be extended for general equilibria.
\end{abstract}

\tableofcontents

\section{Introduction}
Lasry and Lions \cite{LasryLionsI, LasryLionsII, LasryLions} and Caines, Huang, and Malhamé \cite{HuangCainesMalhame04, CainesHuangMalhame06} introduced mean field games to study symmetric competitive games in the large population limit. By studying a representative player interacting with a distribution representing the whole population, they bypass the need to track a large number of players individually. In the finite horizon setting, the study of these limit models has been theoretically justified by numerous convergence results, starting with Lacker \cite{Lacker16, Lacker20}, Fischer \cite{Fischer17}, and Cardaliaguet, Delarue, Lasry, and Lions \cite{cardaliaguet19}, who showed that \emph{any sequence of Nash equilibria} converges to a mean field equilibrium in an appropriate sense. On the other hand, for games formulated on an infinite horizon with an ergodic cost, the convergence problem for Nash equilibria still remains open and is much more delicate than for finite horizon games. Indeed, Cardaliaguet and Rainer \cite{Rainer20} showed that it is possible to construct a sequence of non Markovian closed-loop ergodic Nash equilibria admitting a limit that is not a mean field equilibrium, contrasting the finite horizon result in \cite{Lacker20}. Our goal in this paper is to provide conditions under which it is still possible to recover convergence of ergodic Nash equilibria. In different settings, we will discuss what modes of convergence can occur for ergodic Nash equilibria and when convergence can fail.\par
Mean field games formulated on an infinite horizon with an ergodic cost have been considered early on in \cite{LasryLionsI, LasryLions}, as a way to study time independent problems and to understand stationary solutions of mean field systems. Ergodic mean field games have gained further interest due to the turnpike phenomenon for mean field games, discussed e.g., by \cite{CLLP12, CLLP13,CardaliaguetPorretta, CirantPorretta, CarmonaZeng, Cirant24, Cecchin26}, showing that stationary solutions of ergodic mean field games can be used to describe the behavior of large but finite horizon mean field games. Further, ergodic mean field games also arise as the vanishing discount limit of infinite horizon mean field games with discounted cost as studied, e.g., by Carmona, Tangpi and Zhang \cite{Car-Tan-Zhang24}, Cardaliaguet and Porretta \cite{CardaliaguetPorretta}, and Cirant and Porretta \cite{CirantPorretta}. Ergodic mean field games are often considered in applications such as in the study of the Jetlag model by Carmona and Graves \cite{CarmonaGraves} or the Kuramoto model by Carmona, Cormier, and Soner \cite{Cormier}, and Höfer and Soner \cite{Hofer}.

We will work on the canonical space $(\Omega^N, \cF^N, \P^N)$ where $\Omega^N: = (\R^n)^N \times \cC_0^{N+1}$ with $\cC_0$ being the space of $\mathbb{R}^d$ valued continuous functions $\omega$ on $[0,\infty)$ with $\omega_0=0$, $\cF^N$ the Borel sigma-algebra on $\Omega^N$ with respect to the product topology, where $\mathcal{C}_0$ is equipped with the topology of uniform convergence on compacts, and $\P^N = (m_0^N\times (\P^0)^{N+1})$, where $\P^0$ is the Wiener measure on $\cC_0$ and $m_0$ is some probability measure on $\R^n$ with finite second moment.
We denote elements of $\Omega^N$ by $(\bx, \boldsymbol{\omega}) = (x^1,\dots, x^N, \omega^0,\omega^1,\dots,\omega^N)$ and define the canonical processes as
\begin{equation*}
    \xi^i(\bx, \boldsymbol{\omega}) = x^i,\quad \mbox{and}\quad   W_t^i(\bx, \boldsymbol{\omega}) = \omega^i(t).
\end{equation*}
Then, $(\xi^1,\dots,\xi^N)$ are i.i.d. $\cF_0^N$-measurable random variables with law $m_0$ and $W^0,W^1,\dots, W^N$ are independent Brownian motions.
Denote by $\F^0$ the natural filtration of $W^0$, and by $\F^N$ the $\P^N$-completion of the filtration $(\sigma(\xi^1, \dots, \xi^N, W^0_{[0, t]},\dots,W^N_{[0, t]}))_{t\geq 0}$.
We will use the convention
\begin{equation*}
    (\Omega,\cF,\P) := (\Omega^1, \cF^1, \P^1)\mbox{ and } \Bar{W}:= (W^1,W^0).
\end{equation*}

\subsection{The ergodic $N$-player game}

The ergodic game we are interested in takes the following form:
Let $A\subseteq \R^k$ be a given action space assumed to be closed and convex with non empty interior (and containing $0$ for simplicity).
There are $N$ players each using as controls $\F^N$-progressively measurable stochastic processes $\alpha^i$ taking values in $A$ and satisfying the integrability property \eqref{eq:defi.A}.
We denote by $\mathcal{A}_N$ the set of admissible controls.
Given an admissible control $\alpha^{i,N} \in \mathcal{A}_N$, the state process of player $i$ is given by
\begin{align}
\notag
    X_t^{i,N} &= \xi^i + \int_0^t (B^0_s + B^1_s \alpha^{i,N}_s + B^2_s X^{i,N}_s) ds 
    + \int_0^t (\Sigma^0_s + \Sigma^1_s \alpha^{i,N}_s + \Sigma^2_s X^{i,N}_s) dW_s^i \\\label{eq:controlled.SDE.intro}
        &\quad+ \int_0^t (\Sigma^{0,0}_s + \Sigma^{0,1}_s \alpha^{i,N}_s + \Sigma^{0,2}_s X^{i,N}_s) dW^0_s
\end{align}
for suitable $\mathbb{F}^0$-progressively measurable $(B^j, \Sigma^{j} ,\Sigma^{0,j})_{j=0,1,2}$ of appropriate dimensions. In particular, we understand $\Sigma^2$ and $\Sigma^{0, 2}$ as $(\mathbb{R}^{n \times d})^n$ valued processes, and refer to Section \ref{sec:notation_and_assumption} for notational conventions. For each player $i$, we consider the cost function
\begin{equation}\label{eq: def NP cost}
    J^{i,N}(\boldsymbol{\alpha}^N) := \limsup_{T\to\infty} \frac{1}{T}\E\bigg[\int_0^TL_s(X^{i,N}_s, \alpha^{i,N}_s, m^N_s)ds \bigg]
\end{equation}
with
\begin{equation*}
    \boldsymbol{\alpha}^N:= (\alpha^{1,N},\dots, \alpha^{N,N})\mbox{ and }  m^N_t = \frac{1}{N}\sum_{i=1}^N\delta_{X^{i,N}_t}.
\end{equation*}
We will show that with the integrability property of the control and the growth conditions imposed on the coefficients in Assumption \ref{assum:exists}, the cost functions $J^{i, N}$ are well-defined, see Lemma \ref{lem: erg bnd}.
The main objects of our study are Nash equilibria of the game defined above.
\begin{definition}
    We call an $N$-tuple of controls $\boldsymbol{\alpha}^N \in \mathcal{A}_N^N$ a Nash equilibrium of the $N$-player game if
    \begin{equation*}
        J^{i,N}(\boldsymbol{\alpha}^N) \le J^{i,N}(\boldsymbol{\alpha}^{-i,N}, \beta)\mbox{ for all } i = 1,\dots,N \mbox{ and } \beta\in \mathcal{A}_N
    \end{equation*}
    with $(\boldsymbol{\alpha}^{-i,N}, \beta):= (\alpha^{1,N},\dots,\alpha^{i-1,N},\beta,\alpha^{i+1,N},\dots, \alpha^{N,N})$. \par
    A Nash equilibrium $\boldsymbol{\alpha}^N$ is said to be in \emph{Markovian} form if for each $i=1,\dots,N$, there is a Borel-measurable function $\varphi^i:(\R^n)^N\to A$ such that $\alpha^{i,N}_t = \varphi^i(X^{1,N}_t, \dots, X^{N,N}_t)$ $dt \times \mathbb{P}$-a.s., where $X^{i,N}$ is the state process associated to the control $\boldsymbol{\alpha}^{i,N}$.
\end{definition}
Let us point out that our definition of Nash equilibria falls into the category of open-loop Nash equilibria, since in our probabilistic setup, controls are considered as functions of the underlying noise, not the states. We refer to \cite[Chapter 2.1.2]{CarmonaDelarue} for an in-depth discussion on different notions of equilibria. Consequently, even when we consider controls in Markovian form, for the sake of the definition of an open-loop equilibrium, the controls are still to be understood as functions of the underlying noise. In particular, even when one of the controls is replaced by another control $\beta$ and the state processes change, the remaining state processes remain untouched.\par
Let us also point out that when we speak of Markovian form, we implicitly mean time homogeneous Markovian. Furthermore, note that even when $\boldsymbol{\alpha}^N$ is a control of Markovian form, the state $X^{i, N}$ does not have to be a Markov process. That is only the case if the coefficients of the problem are deterministic and time homogeneous and the associated Markov process is well posed, as in the setting we discuss under Assumption \ref{asmp: erg}.

\subsection{The ergodic mean field game}

We consider the following ergodic mean field game (EMFG):
Given a fixed $\F^0$-adapted flow of probability measures $(m_t)_{t \geq 0}$ in $\mathcal{P}(\mathbb{R}^n)$ satisfying suitable integrability conditions, a representative player is faced with the ergodic cost
\begin{equation}\label{eq: def MF cost}
    J(m,\alpha) :=  \limsup_{T\rightarrow\infty} \frac{1}{T}\mathbb{E}\bigg[\int_0^T L_s(X_s, \alpha_s, m_s)ds\bigg]
\end{equation}
where for each admissible strategy $\alpha \in \mathfrak{A}$ (see \eqref{eq:defi.A}), the associated state process $X$ is given by
\begin{align}
\label{eq:controlled.SDE.MFG.intro}
    X_t &= \xi + \int_0^t (B^0_s + B^1_s \alpha_s + B^2_s X_s)ds 
    + \int_0^t (\Sigma^0_s + \Sigma^1_s \alpha_s + \Sigma^2_s X_s) dW_s \notag\\
    &\quad+ \int_0^t (\Sigma^{0,0}_s + \Sigma^{0,1}_s \alpha_s + \Sigma^{0,2}_s X_s) dW^0_s.
\end{align}

It will also follow from Assumption \ref{assum:exists} and Lemma \ref{lem: erg bnd} that for every admissible $\alpha$ and every $m$, $J(m, \alpha)<\infty$. We call a pair $(\alpha,m)$ a mean field equilibrium if $m = (m_t)_{t\ge0}$ is an $\F^0$-adapted flow of probability measures and $\alpha \in \mathfrak{A}$ is such that 
$$
    J(m,\alpha)\le J(m,\beta) \mbox{ for all } \beta \in \mathfrak{A}  \mbox{ and } \mathcal{L}( X_t|\cF^0_t) = m_t,\,\P \mbox{-a.s. } \forall t\ge0
$$
where $\mathcal{L}(X_t\vert \mathcal{F}^0_t)$ denotes the conditional law of $X_t$ given $\mathcal{F}^0_t$. When the context is clear, we will refer only to the control $\alpha$ as a mean field equilibrium.

\subsection{Main results}
Let us now present the main results of the paper. 
These results are stated under
Assumption \ref{assum:exists} given in Section \ref{sec:notation_and_assumption} below.
These are essentially a dissipativity condition on the coefficients of the state process and smoothness, convexity and monotonicity conditions on the cost function $L$.
In fact, the crucial condition allowing us to prove existence of mean field equilibria and convergence of open-loop Nash equilibria is the following displacement monotonicity condition:
\begin{align}\notag
 &\exists C_L>0:\mbox{ for any $t\geq 0$ and square integrable random variables $X$, $X'$, $\alpha$ and $\alpha'$, it holds that}\\\notag
    &\mathbb{E}\Big[(X-X')\cdot\big( D_xL_t(X, \alpha, \mathcal{L}(X))- D_xL_t(X', \alpha', \mathcal{L}(X')) \big) \\\label{asmp: L}
    &\quad+ (\alpha - \alpha')\cdot\big(D_aL_t(X, \alpha, \mathcal{L}(X))- D_aL_t(X', \alpha', \mathcal{L}(X')) \big) \Big]\geq C_L\mathbb{E}[\Vert \alpha - \alpha'\Vert^2],\\
    &\mbox{where $\mathcal{L}(X)$ and $\mathcal{L}(X')$ denote the laws of $X$ and $X'$ respectively.}\notag
\end{align}
Let us point out that under this assumption, following e.g.\ \cite[Lemma 2.4]{Meszaros24}, for fixed $m$, $L_t(\cdot, \cdot, m)$ is convex in $(x, a)$, and $C_L$-strongly convex in $a$.\par
\begin{theorem}\label{thm: ce}
    Let Assumption \ref{assum:exists} be satisfied.\begin{itemize}
        \item[(i)]There exists a mean field equilibrium $(\hat{m}, \hat{\alpha})$.
        \item[(ii)] Let $\hat{X}$ be the state process associated to $\hat{\alpha}$. If $(m, \alpha)$ is any other mean field equilibrium, we have
        $$\liminf_{T\to \infty}\frac1T\E\bigg[\int_0^T\Vert X_s - \hat{X}_s\Vert^2 ds\bigg] = \liminf_{T\to \infty}\frac1T\E\bigg[\int_0^T\Vert \alpha_s-\hat{\alpha}_s\Vert^2ds\bigg] = 0.$$
    \end{itemize}
\end{theorem}
A key obstacle in the analysis of ergodic equilibria is that they are highly non unique when we allow controls to be any progressively measurable process that does not need to admit any kind of time homogeneity. The mean field equilibrium $(\hat{m}, \hat{\alpha})$ constructed in Theorem \ref{thm: ce} is a particular one that we call the canonical mean field equilibrium. For the precise construction of this equilibrium, we refer to Definition \ref{def: can mfe} and Theorem \ref{thm: IH FBSDE E} below. The second statement of this result demonstrates that although mean field equilibria are non unique, their fundamental behavior is still described by the canonical equilibrium, see also Example \ref{exp: mf NU}. That is, any mean field equilibrium approaches the canonical one arbitrarily closely an infinite number of times. Example \ref{exp: mf NU} also shows that the uniqueness result cannot be strengthened.\par
Our main convergence result demonstrates that the canonical mean field equilibrium characterizes the limit of Nash equilibria in the following sense.

\begin{theorem}\label{thm: gnr NE cnv}
    Let Assumptions \ref{assum:exists}, \ref{assum:NPG}, and \ref{assum:PC} be satisfied. Then, there exists some $N_0 \geq 1$ and $C>0$, such that for any $N \geq N_0$, if $\boldsymbol{\alpha}^N$ is a Nash equilibrium of the $N$ player game, we have
    $$\liminf_{T\rightarrow\infty} \sum_{i = 1}^N \frac{1}{T}\mathbb{E}\bigg[\int_0^T \Vert X^{i, N}_s - \hat{X}^i_s\Vert^2 + \Vert \alpha^{i, N}_s - \hat{\alpha}^i_s\Vert^2 ds\bigg] \leq C,$$
    as well as
    $$\liminf_{T\rightarrow\infty} \frac{1}{T}\mathbb{E}\bigg[\int_0^T \Vert X^{i, N}_s - \hat{X}^i_s\Vert^2 + \Vert \alpha^{i, N}_s - \hat{\alpha}^i_s\Vert^2 ds\bigg] \leq\frac{C}{N}$$
    for all $1\leq i \leq N$.
    Here, $(X^{1, N}, \dots, X^{N, N})$ is the state of the $N$-player game under control $\boldsymbol{\alpha}^N$ and the $(\hat{X}^1,\dots,\hat{X}^N)$ and $(\hat{\alpha}^1,\dots, \hat{\alpha}^N)$ are conditionally independent\footnote{A process $\zeta^i$ is said to be a conditionally independent (or more precisely $\F^0$-conditionally independent) copy of an $E$-valued process $\zeta$ if there is a mapping $\hat\zeta:[0,\infty)\times\R^n\times \cC_0\times\cC_0\to E $ such that $\zeta_t = \hat\zeta_t(\xi, W_{[0,t]}^0, W_{[0,t]})$ and $\zeta^i_t = \hat\zeta_t(\xi^i, W_{[0,t]}^0,W_{[0,t]}^i )$.} copies of $\hat{X}$ and $\hat{\alpha}$, with $\hat{X}$ being the state under the control $\hat{\alpha}$.
\end{theorem}
Just like mean field equilibria, Nash equilibria are also highly non unique, see for instance Example \ref{exp: gnr NE}. This in particular is the reason why it is only possible to bound the $\liminf$ of the time averaged distance between equilibria, since, in general, they do not need to be eventually close, but only approach each other arbitrarily often.\par
Still, we are able to recover some weaker notion of uniqueness for Nash equilibria as well. To do so, we again construct a canonical one that is approached substantially often up to an error that vanishes asymptotically. Notably, we are also able to strengthen our convergence for the canonical Nash equilibria.
\begin{theorem}\label{thm: unq}
    Let Assumptions \ref{assum:exists} and \ref{assum:NPG} be satisfied.\begin{itemize}
        \item[(i)]There is $N_0\geq 1$ such that for any $N\geq N_0$, one can construct a canonical Nash equilibrium $\hat{\boldsymbol{\alpha}}^N$. We denote by $(\hat{X}^{1, N}, \dots, \hat{X}^{N, N})$ the state controlled by $\hat{\boldsymbol{\alpha}}^N$. We have for any $i, j$ that $J^{i, N}(\hat{\boldsymbol{\alpha}}^{N}) = J^{j, N}(\hat{\boldsymbol{\alpha}}^N)$.
        \item[(ii)]There is $C>0$ such that if $\boldsymbol{\alpha}^N$ is any other Nash equilibrium, we have for $N\geq N_0$,
        $$\liminf_{T\rightarrow\infty} \sum_{i = 1}^N \frac{1}{T}\mathbb{E}\bigg[\int_0^T \Vert X^{i, N}_s - \hat{X}^{i, N}_s\Vert^2 + \Vert \alpha^{i, N}_s - \hat{\alpha}^{i, N}_s\Vert^2 ds\bigg] \leq C,$$
        as well as
        $$\liminf_{T\rightarrow\infty} \frac{1}{T}\mathbb{E}\bigg[\int_0^T \Vert X^{i, N}_s - \hat{X}^{i, N}_s\Vert^2 + \Vert \alpha^{i, N}_s - \hat{\alpha}^{i, N}_s\Vert^2 ds\bigg] \leq\frac{C}{N}$$
        for all $1\leq i \leq N$.
        \item[(iii)]If, in addition, Assumption \ref{assum:PC} is satisfied, for some $C>0$, we have for $N\geq N_0$,
        $$\limsup_{T\to\infty}\frac1T\E\bigg[\int_0^T\Vert \hat{X}^{i,N}_t - \hat{X}^i_t\Vert^2dt\bigg] + \limsup_{T\to\infty}\frac1T\E\bigg[\int_0^T\Vert \hat{\alpha}^{i,N}_t - \hat{\alpha}^i_t\Vert^2dt\bigg]\le \frac{C}{N}$$
        and $\vert J^{i, N}(\hat{\boldsymbol{\alpha}}^N) - J(\hat{m}, \hat{\alpha})\vert \leq \frac{C}{N}$.
    \end{itemize}
\end{theorem}
For the construction of canonical Nash equilibria, we refer to Definition \ref{def: c NE} and Theorem \ref{thm: exst NE}. For a stronger version of the last statement, we also refer to Theorem \ref{thm: ceSDE cvg}. Let us also point out that, as we demonstrate in Example \ref{exp: gnr NE}, unlike in the case of mean field equilibria, there is no uniqueness of Nash equilibria in a weak ergodic sense. That is, the $\liminf$ expressions in $(ii)$ do not need to be zero in general.\par
Lastly, let us provide some additional intuition behind canonical Nash equilibria.
\begin{theorem}\label{thm:Nplayer-MaxPrin}
    Let Assumptions \ref{assum:exists}, \ref{assum:NPG}, and \ref{asmp: erg} hold. Then, for $N\geq N_0$, the canonical Nash equilibrium $\hat{\boldsymbol{\alpha}}^N$ is the unique Nash equilibrium of Markovian form.
\end{theorem}
When Assumption \ref{asmp: erg} does not hold, i.e.\ when our coefficients are allowed to be stochastic and time inhomogeneous, canonical Nash equilibria of course do not need to be time homogeneous or Markovian, which is why we have decided to call them canonical in the general setting.

\subsection{Related work}
The large population limit of ergodic mean field games has previously been considered by Lasry and Lions \cite{LasryLions}, Feleqi \cite{Feleqi13}, Arapostathis, Biswas, and Carroll \cite{Arapostathis}, and Bardi and Priuli \cite{Bardi14}, who discuss convergence of ergodic Nash equilibria, but only for equilibria in which controls are taken to be distributed, i.e.\ when each player is only allowed to act based on their individual noise and state. As is well known from the finite horizon case, the convergence problem of distributed equilibria is much easier since the control of each player cannot react to the state or noise of the other players, so that in particular, the dynamics of the states of the players become independent. Further, these works only consider time homogeneous equilibria in Markovian form. The counterexample constructed in \cite{Rainer20} shows that the restriction to such equilibria does not provide a complete picture of the ergodic convergence problem. In their counterexample, players observe the past paths of other players to penalize players that deviate from a previously agreed-upon strategy, allowing them to construct sequences of closed-loop Nash equilibria that can admit any limit dynamics, not just the one of the mean field equilibrium. \cite{Rainer20} identifies the non Markovian structure as the driving cause for their counterexample. Of course, since we study open-loop Nash equilibria instead, such penalization equilibria are not implementable in our framework.\par
Still, even in the open-loop setting, the set of equilibria is richer than just the ones of Markovian form. They are included in our results, since by Theorem \ref{thm:Nplayer-MaxPrin}, when the coefficients of the game are time homogeneous and deterministic, they are exactly the canonical ones, but we do not restrict our discussion to them. In sharp contrast to the finite horizon setting, for ergodic games, both mean field and Nash equilibria are not unique, and we demonstrate in Examples \ref{exp: mf NU} and \ref{exp: gnr NE} that the behavior of general equilibria can differ fundamentally from the canonical ones: 
\begin{itemize}
    \item In Example \ref{exp: mf NU}, we show that arbitrarily often on arbitrarily large intervals, general mean field equilibria can deviate from the canonical solution by moving to a state with lower cost, as long as they return to the canonical equilibrium often enough. Although such behavior is temporarily suboptimal in the sense of the optimality condition for mean field equilibria, these deviations are not captured by the $\limsup$ in the cost \eqref{eq: def MF cost}.
    \item In Example \ref{exp: gnr NE}, we present a different way in which Nash equilibria can deviate from the canonical Nash equilibrium. Players can agree on time intervals in which only one player plays optimally, while the others agree to a different strategy. This can be done so that the single player who plays optimally still faces a higher cost than the remaining players. Then, as long as the role of the singled out player rotates among all players on different time intervals, such a constellation still forms a Nash equilibrium. Players are thus faced with a situation in which they play against a population that is not playing optimally in the Nash sense, creating a constellation of asymmetry that stands in stark contrast with the fixed point condition imposed for mean field equilibria. Unlike in the previous example, these Nash equilibria do not need to return to the canonical Nash equilibrium at any time.
\end{itemize}
These examples show that, as opposed to prior work, it is not sufficient to only study the equilibria of Markovian form to fully understand the ergodic convergence problem. We therefore also see that the convergence problem in the ergodic setting is much more intricate than in the finite horizon setting. \par
Although we do not restrict ourselves to just the canonical equilibria, these still play an important role in our discussion. As we show in Theorem \ref{thm: gnr NE cnv}, the canonical mean field equilibrium is still the limit point of general sequences of Nash equilibria in an ergodic weak sense, and in Theorem \ref{thm: unq}, we show a stronger convergence result for canonical Nash equilibria. Our approach to studying the canonical equilibria is strongly related to the previous work by Jackson and Tangpi \cite{TangpiJackson}. Together with the preceding work by Laurière and Tangpi \cite{Lauriere22}, the work in \cite{TangpiJackson} initiated the quantitative analysis of the convergence of Nash equilibria to the mean field limit in a strong probabilistic setting. In particular, \cite{TangpiJackson} identifies the displacement monotonicity condition \eqref{asmp: L} as a powerful framework that allows us to bypass smallness assumptions as in \cite{Lauriere22} or strong dissipativity assumptions as used by Possama\"i and Tangpi \cite{PossamaiTangpi}. This approach admits the additional advantage to naturally accommodate models with common noise and volatility control, and can also be used to consider mean field games with interaction through the law of the control, as done by Jackson and Mészáros \cite{Meszaros25}. Previously, the displacement monotonicity condition has been introduced into the mean field game literature by Gangbo, Mészáros, Mou and Zhang \cite{Gangbo} to argue existence and uniqueness of solutions to mean field games and was also used by Cirant and Mészáros \cite{Cirant24} to study stationary solutions of ergodic mean field games, not in the context of $N$-player game convergence, but to study long time behavior of mean field games.\par
A central step in the approach by \cite{TangpiJackson} is to characterize mean field and Nash equilibria as solutions of forward backward stochastic differential equations (FBSDEs) to compare their dynamics. However in the infinite horizon setting, the theory of FBSDEs, in particular those of McKean-Vlasov type, is less developed than the theory on finite horizon. Infinite horizon McKean-Vlasov FBSDEs have been studied by Bayraktar and Zhang \cite{Bayraktar} and recently by Hua and Luo \cite{Hua24}. In Theorems \ref{thm: IH FBSDE E} and \ref{thm: exst NE}, we discuss infinite horizon FBSDEs that arise in our framework under the monotonicity condition \eqref{asmp: L}, relying on the method of continuation. In contrast to prior work, we only require the monotonicity to be strict in the control.\par
When we extend our analysis to non canonical equilibria, it is no longer possible to rely on the ideas used for the finite horizon problem. In particular, general equilibria can no longer be described solely using FBSDEs, compelling us to find new methods to tackle them. Instead, we only rely on the ergodic maximum principle introduced by Orrieri, Tessitore and Veverka \cite{Orrieri} that we adapt to study time inhomogeneous ergodic control problems.
The ergodic maximum principle is much weaker than the finite horizon one. For finite horizon control problems, the first order optimality condition implies that the optimal control needs to minimize the Hamiltonian along the adjoint variables almost surely for almost every time, which is no longer true for ergodic control problems. Instead, optimal controls only need to minimize the Hamiltonian in a long time averaged sense. Further, even when the cost function is convex, the necessary condition for the ergodic maximum principle is much weaker than the sufficient condition. These discrepancies are pivotal for the additional behavior observed for mean field and Nash equilibria and are the core obstacles to proving Theorems \ref{thm: gnr NE cnv} and \ref{thm: unq}.\par
The study of time inhomogeneous solutions raises another important issue that has not been addressed previously. When solutions do not need to become stationary, the underlying ergodic control problem changes when we formulate the costs \eqref{eq: cost NP inf} and \eqref{eq: cost MF inf} using a $\liminf$ instead of a $\limsup$. As we show in Example \ref{exp: liminf}, this radically changes the behavior of the $N$-player game, as we are now able to construct a sequence of Nash equilibria that does not converge to any mean field equilibrium. Instead, the empirical measures of the players of these Nash equilibria converge to the law of the solution to the cooperative limit problem, in a similar spirit to the counterexample in \cite{Rainer20}. This construction again relies on the constellations of asymmetries used in Example \ref{exp: gnr NE}, but the effect caused by this asymmetry is far more detrimental in the $\liminf$ formulation, as it does not vanish asymptotically for large population sizes. This demonstrates that formulating the ergodic cost \eqref{eq: def NP cost} for $N$ player games with a $\limsup$ is indeed the adequate formulation to consider.\par
As another extension of the existing literature, we allow for time inhomogeneous coefficients for the state dynamics and cost, covering a class of ergodic games that has not previously been addressed. This general framework includes but is not limited to periodic in time models. In addition, our setting allows for common noise so that we can include stochastic coefficients in our framework. At the same time, we do not require any nondegeneracy condition so that we are able to consider deterministic models as well. Our state dynamics is kept general in the sense that we allow for volatility control for both the idiosyncratic and common noise, but we restrict ourselves to affine state dynamics. We have chosen to do so as it allows for a clearer representation of the stochastic maximum principle, allowing us to better highlight the novel effects of ergodic $N$-player games we have uncovered. By following the arguments of \cite{TangpiJackson} and \cite{Orrieri}, our results can be extended to more general state dynamics.

\subsection{Outline of the paper}
In Section \ref{sec:notation_and_assumption}, we first gather some frequently used notation and state the assumptions under which our main results are formulated. We will then start our analysis in Section \ref{sec: CE} by discussing the canonical equilibria. In Theorem \ref{thm: IH FBSDE E}, we construct the canonical mean field equilibrium as in the first statement of Theorem \ref{thm: ce}, and in Theorem \ref{thm: exst NE}, the canonical Nash equilibrium as in the first statement of Theorem \ref{thm: unq}. In Section \ref{sec: cnv CE} and Theorem \ref{thm: ceSDE cvg} therein, we discuss the convergence of canonical Nash equilibria as in the last statement of Theorem \ref{thm: unq}.\par
We finish our proofs of the main results in Section \ref{sec: unq} by discussing how general equilibria relate to the canonical one and how we can recover some weak notion of uniqueness of solutions to ergodic games. We do so first for the ergodic mean field game in Section \ref{sec: unq MFG} and prove the second statement of Theorem \ref{thm: ce}. We proceed in Section \ref{sec: unq NPG} with the discussion of the $N$-player game and finish the proof of Theorem \ref{thm: unq} by proving the second statement. Our convergence result Theorem \ref{thm: gnr NE cnv} then follows as a consequence of Theorems \ref{thm: ce} and \ref{thm: unq}. We finish by proving Theorem \ref{thm:Nplayer-MaxPrin} in Section \ref{sec: unq fb}.\par
Lastly, in Section \ref{sec: liminf}, we discuss how our results change if we replace the $\limsup$ in the costs \eqref{eq: def NP cost} and \eqref{eq: def MF cost} by a $\liminf$. In particular, in Example \ref{exp: liminf}, we demonstrate that in a time inhomogeneous setting, the game formulated with the $\limsup$ cost is the more appropriate one to consider. In Appendices \ref{apdx: SMP} and \ref{apdx: sw}, we state some auxiliary results used in our proofs.

\section{Notation and assumptions}\label{sec:notation_and_assumption}
Given a probability space $(\mathcal{S}, \mathcal{G}, \mu)$, and a closed subset $E$ of a Banach space, we denote the space of square integrable measurable mappings $\mathcal{S} \rightarrow E$ by $\mathbb{L}^2(\mathcal{S},\mathcal{G}, E)$. If the underlying $\sigma$ algebra is clear, we omit it from the notation. For $e \in E$ and $r > 0$, we write $B_e(r)$ for the open ball around $e$ with radius $r$. $\mathcal{P}(E)$ denotes the space of probability measures on $E$, and $\mathcal{P}_p(E)$ denotes the $p$-th Wasserstein space. For a filtered probability space $\mathcal{S}$, unless otherwise specified, $[0, \infty) \times \mathcal{S}$ is always equipped with the progressive $\sigma$ algebra. We denote by $\mathbb{S}^2(\mathcal{S}, E)$ the space of progressively measurable $E$ valued processes $\phi$ on $[0, \infty) \times \mathcal{S}$ such that $\Vert \phi \Vert_{\infty}^2 := \esssup_{t \geq 0} \mathbb{E}[\Vert \phi_t \Vert_E^2] < \infty$. Note that all of these spaces are complete.\par
Furthermore, by convention, we write elements $C\in (\mathbb{R}^{l \times m})^r$ also as $C = (C^i)_{1 \leq i \leq r}$ with $C^i \in \mathbb{R}^{l \times m}$ so that $C$ induces a linear map $\mathbb{R}^r \rightarrow \mathbb{R}^{l \times m}$ that we write as $v \mapsto Cv := \sum_{i = 1}^r v_i C^i$. Additionally, we also say that there exists a linear map $\mathbb{R}^{l \times m} \rightarrow \mathbb{R}^r$ given by $B \mapsto C^\top  B := (tr((C^i)^\top B))_{1 \leq i \leq r}$. For matrices, unless otherwise specified, we always use the Frobenius norm, and for $C\in (\mathbb{R}^{l\times m})^r$, we write $\Vert C \Vert^2 = \sum_{i=1}^r \Vert C^i \Vert^2$.\par

Let us conclude by defining two spaces, $\T^2_\beta$ and $\V^2$, that will play crucial roles in the proofs.
For a progressively measurable process $\phi$ valued in a Polish space $E$ and a fixed $\beta > 0$, we define the norms
$$\Vert \phi \Vert_{\beta, t}^2 := e^{-2\beta t}\mathbb{E}\bigg[\int_0^t e^{2\beta s}\Vert \phi_s \Vert_E^2 ds\bigg]+ e^{2 \beta t}\mathbb{E}\bigg[\int_t^\infty e^{-2 \beta s}\Vert \phi_s \Vert_E^2 ds\bigg], \quad \Vert \phi \Vert_{\beta}^2 := \sup_{t\geq 0} \Vert \phi \Vert_{\beta, t}^2$$
and $\mathbb{T}^2_\beta(\mathcal{S}, E)$ the space of $\phi$ for which $\Vert \phi \Vert_{\beta}$ is finite. 
Clearly, $\mathbb{T}^2_\beta$ is complete and contains $\mathbb{S}^2(\mathcal{S}, E)$ as a subspace. As we show in Lemma \ref{lem: T spc}, for $0 < \beta' \leq \beta$, we have $\mathbb{T}_{\beta'}^2(\mathcal{S}, E) \subset \mathbb{T}_\beta^2(\mathcal{S}, E)$, and $\beta' \Vert \phi \Vert_{\beta'}^2 \leq \beta \Vert \phi \Vert_\beta^2$.

In order not to have to fix a $\beta$ a priori, we work with the space 
\begin{equation*}
\label{eq:defi.Vp}
    \mathbb{V}^2(\mathcal{S},E) = \cup_{\beta > 0} \mathbb{T}^2_{\beta}(\mathcal{S},E).
\end{equation*}
Finally, we define our set of admissible controls as
\begin{equation}
\label{eq:defi.A}
    \mathcal{A}_N =  \V^2(\Omega^N,A)\mbox{ and } \mathfrak{A}: =  \V^2(\Omega,A).
\end{equation}

For later use, let us define the Hamiltonian $h:[0, \infty) \times \mathcal{C}_0 \times \mathbb{R}^n \times A \times \mathcal{P}_2(\mathbb{R}^n) \times \mathbb{R}^n \times \mathbb{R}^{n \times 2d} \rightarrow \R$ by
\begin{eqnarray*}
    &&h_t(x, a, m, y, z, z^0) = L_t(x, a, m) + y^\top (B^0_t + B^1_t a + B^2_t x) \\
    &+& tr(z^\top (\Sigma^0_t + \Sigma^1_t a + \Sigma^2_t x)) + tr((z^0)^\top (\Sigma^{0, 0}_t + \Sigma^{0, 1}_t a + \Sigma^{0, 2}_t x))\\
    &=& L_t(x, a, m) + y^\top (B^0_t + B^1_t a + B^2_t x) + tr(\Bar{z}^\top (\Bar{\Sigma}^0_t + \Bar{\Sigma}^1_t a + \Bar{\Sigma}^2_t x))    
\end{eqnarray*}
with adequately defined $\Bar{\Sigma}^0$, $\Bar{\Sigma}^1$, $\Bar{\Sigma}^2$, and $\bar{z} = (z, z^0)$.

\begin{assumption}
\label{assum:exists}
The running cost $L:[0, \infty) \times \mathcal{C}_0 \times \mathbb{R}^n \times A \times \mathcal{P}_2(\mathbb{R}^n) \rightarrow \mathbb{R}$ satisfies the following:
\begin{enumerate}
\item[(i)] $L$ is $\mathbb{F}^0$-progressively measurable in the sense that for any fixed $x, a, m$, $L_\cdot(x, a, m)$, is a $\mathbb{F}^0$-progressively measurable process, whereas we do not explicitly denote the common noise dependence for notational purposes. Further, $\sqrt{\vert L_\cdot(0, 0, \delta_0) \vert} \in \mathbb{V}^2(\Omega^N,\mathbb{F}^0,  \mathbb{R})$ and $\vert L_\cdot (0, 0, m) -  L_\cdot (0, 0, \delta_0) \vert \leq  M_L \int \Vert y^2 \Vert m(dy)$ for some $M_L> 0$;
\item[(ii)] $L$ is $dt \times \mathbb{P}$ a.e.\ continuously differentiable in $(x,a)$ with derivatives $D_xL$ and $D_aL$ such that $D_xL_\cdot(0, 0, \delta_0) \in \mathbb{V}^2(\Omega^N, \mathbb{F}^0, \mathbb{R}^n)$, $D_aL_\cdot(0, 0, \delta_0) \in \mathbb{V}^2(\Omega^N, \mathbb{F}^0, \mathbb{R}^k)$ and for some $\ell_L > 0$, $dt \times \mathbb{P}$ a.e.,
$$\Vert D_xL_t(x', a', m') - D_xL_t(x, a, m)\Vert \leq \ell_L(\Vert x' - x\Vert + \Vert a' - a\Vert + \mathcal{W}_2(m', m))$$
and
$$\Vert D_aL_t(x', a', m') - D_aL_t(x, a, m)\Vert \leq \ell_L(\Vert x' - x\Vert + \Vert a' - a\Vert + \mathcal{W}_2(m', m))$$
for any $x, x' \in \mathbb{R}^n$, $a, a' \in A$, and $m, m' \in \mathcal{P}_2(\mathbb{R}^n)$. When $A$ is a strict subset of $\mathbb{R}^k$, the derivative only needs to exist in the interior of $A$ with a continuous extension to the boundary;
\item[(iii)] $L$ satisfies $dt \times \mathbb{P}$ a.e.\ condition \eqref{asmp: L}.
\end{enumerate}
The coefficients of the state process satisfy:
\begin{enumerate}
    \item[(iv)] $(B^0, \Sigma^0, \Sigma^{0,0}) \in \mathbb{V}^2(\Omega^N, \mathbb{F}^0, \mathbb{R}^n\times\mathbb{R}^{n \times d}\times\mathbb{R}^{n \times d})$, and
    $$\Vert B^1 \Vert, \Vert B^2 \Vert, \Vert \Sigma^1 \Vert, \Vert \Sigma^2\Vert, \Vert \Sigma^{0,1} \Vert, \Vert \Sigma^{0,2}\Vert \leq M$$
    for some constant $M >0$;
    \item[(v)] there are constants $k_L>\frac12$ and $c>0$ such that $dt\times \mathbb{P}$ a.e., for every $x\in \mathbb{R}^n$,
    \begin{equation}
        x^\top B^2_t x + k_L \Vert \Bar{\Sigma}^2_t x \Vert^2 \leq -c\Vert x \Vert^2.
\end{equation}
\end{enumerate}
\end{assumption}
\begin{assumption}\label{assum:NPG}
    $dt \times \mathbb{P}$ a.e., $L$ is jointly Lions-differentiable in $m$. The Lions derivative $D_mL$ satisfies $D_mL_\cdot(0, 0, \delta_0, 0) \in \mathbb{V}^2(\Omega^N, \mathbb{F}^0, \mathbb{R}^n)$ and for some $\ell_m > 0$, $dt \times \mathbb{P}$ a.e.,
    $$\Vert D_mL_t(x', a', m', y') - D_mL_t(x, a, m, y)\Vert \leq \ell_L(\Vert x' - x\Vert + \Vert a' - a\Vert + \mathcal{W}_2(m', m) + \Vert y'-y\Vert)$$
    for any $x, x', y, y' \in \mathbb{R}^n$, $a, a' \in A$, and $m, m' \in \mathcal{P}_2(\mathbb{R}^n)$.
\end{assumption}
To derive our convergence rates, we will rely on quantitative propagation of chaos bounds that require additional smoothness.
\begin{assumption}\label{assum:PC}
    $dt \times \mathbb{P}$ a.e., for any x, a, $D_xL$ and $D_aL$ admit linear derivatives $\delta_mD_xL$ and $\delta_mD_aL$ in $m$ that are $\ell_\delta$-Lipschitz in $m$ and the auxiliary variable, i.e.\ for any $m, m' \in \mathcal{P}_2(R^n), y, y' \in \mathbb{R}^n$, we have
    $$\Vert \delta_m D_xL_t(x, a, m, y) - \delta_m D_xL_t(x, a, m', y')\Vert \leq \ell_\delta(\mathcal{W}_2(m, m') + \Vert y - y' \Vert)$$
    and
    $$\Vert \delta_m D_aL_t(x, a, m, y) - \delta_m D_aL_t(x, a, m', y')\Vert \leq \ell_\delta(\mathcal{W}_2(m, m') + \Vert y - y' \Vert).$$
\end{assumption}

When we would like to rely on the properties of ergodic Markov processes, we may additionally assume
 \begin{assumption}\label{asmp: erg}
    \begin{enumerate}
        \item The volatility is uncontrolled, i.e.\ $\Sigma^1 = \Sigma^{0,1} = 0$.
        \item The remaining coefficients $B^0$, $B^1$, $B^2$, $\Sigma^0$, $\Sigma^2$, $\Sigma^{0,0}$, $\Sigma^{0,2}$ and $L$ are independent of time and the common noise.
        \item The idiosyncratic volatility is locally uniformly elliptic, i.e.\ for any $R>0$,
        $$\inf_{x \in B_0(R)} \inf_{\lambda \in \partial B_0(1)} \lambda^\top (\Sigma^0 + \Sigma^2 x)(\Sigma^0 + \Sigma^2x)^\top \lambda > 0$$ 
        \item The action space $A$ is bounded, i.e.\ $\sup_{a \in A} \Vert a \Vert < \Bar{A}$ for some $\Bar{A}>0$.
    \end{enumerate}
\end{assumption}

\section{Construction of canonical equilibria}\label{sec: CE}
In this section, we will construct the canonical equilibria as in Theorem \ref{thm: ce} and \ref{thm: unq}. As we describe in Theorems \ref{thm:nsc smp} and \ref{thm: sfc smp}, optimality of controls is characterized by an adjoint equation via the stochastic maximum principle. But, in contrast to finite horizon control problems, optimal controls only need to minimize the Hamiltonian along the adjoint variables in a long time average sense. We will construct the canonical equilibria as those equilibria that for their respective control problems, still minimize the Hamiltonian $dt \times \mathbb{P}$ almost everywhere. These equilibria necessarily are solutions to fully coupled infinite horizon FBSDEs.
\subsection{Preliminary estimates}
We begin with some results in a general setting:
\begin{lemma}\label{lem: prl estm}
    Consider any $(B^1, B^2, \Bar{\Sigma}^1, \Bar{\Sigma}^2)$ that satisfy Assumption \ref{assum:exists}, but are allowed to be $\mathbb{F}$-progressively measurable instead of only $\mathbb{F}^0$-progressively measurable. Further, for some $\beta^0 \in (0, \frac{c}{2}]$, consider any $(B^0, \Bar{\Sigma}^0, \alpha, F) \in \mathbb{T}_{\beta^0}^2(\Omega,\mathbb{F}, \mathbb{R}^n \times \mathbb{R}^{n \times 2d} \times A\times \mathbb{R}^n)$. Then, there is a unique $X \in \mathbb{S}^2(\Omega, \mathbb{R}^n)$ solving
    $$X_t = \xi + \int_0^t (B^0_s + B^1_s \alpha_s + B^2_s X_s) ds + \int_0^t (\Bar{\Sigma}^0_s + \Bar{\Sigma}^1_s \alpha_s + \Bar{\Sigma}^2_s X_s) d\Bar{W}_s,$$
    and there is a unique $(Y, \Bar{Z}) \in \mathbb{S}^2(\Omega, \mathbb{R}^n) \times \mathbb{T}_{\beta^0}^2(\Omega, \mathbb{R}^{n \times 2d})$ such that
    $$Y_t = Y_T + \int_t^T F_s + (B^2_s)^\top Y_s + (\Bar{\Sigma}^2_s)^\top \Bar{Z}_s ds - \int_t^T \Bar{Z}_s d\Bar{W}_s, \;\; 0 \leq t \leq T<\infty.$$
    Consider any $\beta \in [-\frac{c}{2}, \frac{c}{2}]$. Then, there is $\ell_\Theta$ only depending on $M, k_L, c, l_L$ but independent of $\beta, \beta^0, t, T, n, d$ such that
    $$
        \mathbb{E}\bigg[e^{2\beta T}\Vert X_T\Vert^2 + \int_t^T e^{2\beta s} \Vert X_s \Vert^2 ds\bigg] \leq \ell_\Theta \mathbb{E}\bigg[ e^{2 \beta t}\Vert  X_t\Vert^2+ \int_t^Te^{2\beta s} (\Vert  \alpha_s \Vert^2 + \Vert B^0_s\Vert^2 + \Vert \Bar{\Sigma}^0_s\Vert^2)ds \bigg], 
    $$
    and
    \begin{eqnarray*}
        &&\mathbb{E}\bigg[e^{2\beta t}\Vert Y_t \Vert^2 + \int_t^T e^{2\beta s}(\Vert  Y_s \Vert^2+\Vert  \Bar{Z}_s\Vert^2)ds \bigg] \leq \ell_\Theta \mathbb{E}\bigg[ e^{2\beta T} \Vert  Y_T \Vert^2 + \int_t^T e^{2\beta s} \Vert F_s \Vert^2 ds\bigg],
    \end{eqnarray*}
    and such that $\Vert X \Vert_{\beta^0, t}^2 \leq \ell_\Theta (\Vert \alpha \Vert_{\beta^0, t}^2 + \Vert B^0 \Vert_{\beta^0, t}^2 + \Vert \Bar{\Sigma}^0 \Vert_{\beta^0, t}^2)$ and $\Vert Y \Vert_{\beta^0, t}^2 + \Vert \Bar{Z}\Vert_{\beta^0, t}^2 \leq \ell_\Theta\Vert F \Vert_{\beta^0, t}^2$ for all $t\geq 0$. In particular, if $(B^0, \Bar{\Sigma}^0, F, \alpha) \in \mathbb{V}^2(\Omega, \mathbb{R}^n \times \mathbb{R}^{n \times 2d} \times \mathbb{R}^n\times A)$, we have $\bar{Z} \in \mathbb{V}^2(\Omega, \mathbb{R}^{n \times 2 d})$.
\end{lemma}
\begin{proof}
    Given $\alpha$, the forward equation is a standard SDE with square integrable Lipschitz coefficients and thus admits a unique strong solution $X$ that is square integrable on any finite time interval. By Itô`s lemma, for any $0 \leq t \leq T$, we have
    \begin{eqnarray*}
        &&\mathbb{E}[e^{2\beta T}\Vert X_T \Vert^2 - e^{2\beta t} \Vert X_t \Vert^2]\\ 
        &=& \mathbb{E}\bigg[\int_t^T e^{2\beta s}\Big(2 \beta \Vert X_s \Vert^2 + 2 X_s^\top(B^0_s + B^1 \alpha_s + B^2 X_s) + \Vert \Bar{\Sigma}^0_s + \Bar{\Sigma}^1_s \alpha_s + \Bar{\Sigma}^2_s X_s\Vert^2\Big)ds\bigg]\\
        &\leq& \mathbb{E}\bigg[\int_t^Te^{2\beta s}\bigg(\bigg(2\beta - \frac{3c}{2}\bigg)\Vert X_s \Vert^2 + \frac{4}{c}(\Vert B^0_s \Vert^2 + M^2 \Vert \alpha_s \Vert^2) + \frac{4k_L}{2k_L-1}(\Vert \Bar{\Sigma}^0_s \Vert^2 + M^2 \Vert \alpha_s \Vert^2)\bigg)ds\bigg]
    \end{eqnarray*}
    so that for $\beta \leq \frac{c}{2}$,
    \begin{eqnarray*}
        &&\mathbb{E}\bigg[e^{2 \beta T}\Vert X_T\Vert^2 + \frac{c}{2} \int_t^T e^{2\beta s} \Vert X_s \Vert^2ds\bigg] \\
        &\leq& \mathbb{E}\bigg[e^{2\beta t}\Vert X_t \Vert^2 + \int_t^T e^{2\beta s} \bigg(4M^2\bigg(\frac{1}{c} + \frac{k_L}{2k_L - 1}\bigg) \Vert \alpha_s \Vert^2 + \frac{4}{c}\Vert B^0_s \Vert^2 + \frac{4k_L}{2k_L - 1} \Vert \Bar{\Sigma}^0_s \Vert^2\bigg) ds\bigg].
    \end{eqnarray*}
    Then, by taking $0 < \beta < \min(\beta^0, \frac{c}{2})$, we see that $X \in \mathbb{S}^2(\Omega, \mathbb{R}^n)$. By adding these estimates for $\beta$ and $-\beta$ on the intervals $[0, t]$ and $[t, \infty)$, it further follows that for any $t\geq 0$ that
    $$\Vert X \Vert_{\beta, t}^2 \leq \frac{8M^2}{c}\bigg(\frac{1}{c} + \frac{k_L}{2k_L - 1}\bigg) \Vert \alpha \Vert_{\beta, t}^2 + \frac{4}{c}\Vert B^0 \Vert_{\beta, t}^2 + \frac{4k_L}{2k_L - 1} \Vert \Bar{\Sigma}^0 \Vert_{\beta, t}^2$$
    if $(B^0, \Bar{\Sigma}^0, F, \alpha) \in \mathbb{T}_{\beta}^2(\Omega, \mathbb{R}^n \times \mathbb{R}^{n \times 2d} \times \mathbb{R}^n\times A)$.\par
    For the backward equation, noting that by Young's inequality, $Y_t^\top((B^2_t)^\top Y_t + (\Bar{\Sigma}^2_t)^\top \Bar{Z}_t) \leq - c\Vert Y_t\Vert^2 + \frac{1}{4k_L} \Vert \Bar{Z}_t\Vert^2$ with $\frac{1}{4k_L} < \frac{1}{2}$, by a slight modification of \cite[Theorem 3.1.]{Pardoux98}, there is a unique solution $(Y, \Bar{Z})$ to the backward equation such that $\mathbb{E}[\int_0^T e^{-\beta s} \Vert \Bar{Z}_s \Vert^2 ds] <\infty$, and further $Y \in\mathbb{S}^2(\Omega, \mathbb{R}^n)$. Again, by Itô's lemma, for any $0 \leq t \leq T$,
    \begin{eqnarray*}
        &&\mathbb{E}[e^{2\beta t} \Vert Y_t \Vert^2] \\
        &=& \mathbb{E}\bigg[e^{2\beta T} \Vert Y_T \Vert^2 + \int_t^T e^{2\beta s}(-2\beta \Vert Y_s \Vert^2 + 2Y_s^\top(F_s + (B^2_s)^\top Y_s + (\Bar{\Sigma}^2_s)^\top \Bar{Z}_s) - \Vert \Bar{Z}_s \Vert^2)ds\bigg]\\
        &\leq&\mathbb{E}\bigg[e^{2\beta T} \Vert Y_T\Vert^2 + \int_t^T e^{2\beta s}\bigg(-\bigg(2\beta + \frac{3c}{2}\bigg)\Vert Y_s \Vert^2 + \frac{2}{c} \Vert F_s \Vert^2 -\bigg(1 - \frac{1}{2k_L}\bigg)\Vert \Bar{Z}_s \Vert^2 \bigg)ds\bigg]
    \end{eqnarray*}
    so that as long as $\beta \geq - \frac{c}{2}$,
    \begin{eqnarray*}
        \mathbb{E}\bigg[e^{2\beta t}\Vert Y_t \Vert^2 +\int_t^T e^{2\beta s}\bigg(\frac{c}{2}\Vert Y_s \Vert^2+ \frac{2k_L - 1}{2k_L}\Vert \Bar{Z}_s \Vert^2 \bigg)ds\bigg]\leq \mathbb{E}\bigg[e^{2\beta T}\Vert Y_T \Vert^2 + \int_t^T e^{2\beta s} \frac{2}{c} \Vert F_s \Vert^2 ds\bigg].
    \end{eqnarray*}
    As we have already shown that $Y \in \mathbb{S}^2(\Omega, \mathbb{R}^n)$, for $\beta < 0$, we have $\lim_{T\rightarrow\infty}\mathbb{E}[e^{2\beta T} \Vert Y_T \Vert^2] = 0$. In particular, this implies that as long as $(B^0, \Bar{\Sigma}^0, F, \alpha) \in \mathbb{T}_{\beta}^2(\Omega, \mathbb{R}^n \times \mathbb{R}^{n \times 2d} \times \mathbb{R}^n\times A)$, we also have $\Vert Y \Vert_{\beta, t}^2 + \Vert \Bar{Z} \Vert_{\beta, t}^2 \leq \min(\frac{c}{2},\frac{2k_L-1}{2k_L})^{-1}\frac{2}{c}\Vert F \Vert_{\beta, t}^2 <\infty$.
\end{proof}
\begin{corollary}\label{cor: tht estm}
    Consider any $\beta^0$ and $(B^0, B^1, B^2, \Bar{\Sigma}^0, \Bar{\Sigma}^1, \Bar{\Sigma}^2)$ as in Lemma \ref{lem: prl estm}. Let $\tilde{\alpha}$, $\tilde{B}^0$ and $\tilde{\Bar{\Sigma}}^0$ satisfy the same assumptions as $\alpha$, $B^0$ and $\Bar{\Sigma}^0$. Further, consider $F, \tilde{F}:[0, \infty) \times \Omega \times \mathbb{R}^n \times A \times \mathcal{P}_2(\mathbb{R}^n) \rightarrow \mathbb{R}^n$ that are $\ell_F$-Lipschitz in $(x, a, m)$ for some $\ell_F >0$ and such that $ F(0, 0, \delta_0), \tilde{F}(0, 0, \delta_0) \in \mathbb{T}_{\beta^0}^2(\Omega, \mathbb{F}, \mathbb{R}^n)$. Let $(X, Y, \Bar{Z}) \in \mathbb{S}^2(\Omega, \mathbb{R}^n \times \mathbb{R}^n) \times \mathbb{T}_{\beta^0}^2(\Omega, \mathbb{R}^{n\times 2d})$ be the solution to the decoupled FBSDE
    \begin{equation*}
     \begin{cases}
        X_t = \xi + \int_0^t (B^0_s + B^1_s \alpha_s + B^2_s X_s) ds + \int_0^t (\Bar{\Sigma}^0_s + \Bar{\Sigma}^1_s \alpha_s + \Bar{\Sigma}^2_s X_s) d\Bar{W}_s,\\     
        Y_t = Y_T + \int_t^T F_s(X_s, \alpha_s, m_s) + (B^2_s)^\top Y_s + (\Bar{\Sigma}^2_s)^\top \Bar{Z}_s ds - \int_t^T \Bar{Z}_s d\Bar{W}_s, \;\; 0 \leq t \leq T<\infty,\\
        m_t = \mathcal{L}(X_t \vert \mathcal{F}^0_t)
     \end{cases}
    \end{equation*}
    and let $(\tilde{X}, \tilde{Y}, \tilde{\Bar{Z}}) \in \mathbb{S}^2(\Omega, \mathbb{R}^n \times \mathbb{R}^n) \times \mathbb{T}_{\beta^0}^2(\Omega, \mathbb{R}^{n\times 2d})$ be the solution to the FBSDE where $B^0, \Bar{\Sigma}^0, F$ are replaced by $\tilde{B}^0, \tilde{\Bar{\Sigma}}^0, \tilde{F}$. Write
    $$(\Delta B^0, \Delta \Bar{\Sigma}^0, \Delta \alpha, \Delta X, \Delta Y, \Delta \Bar{Z}) = (\tilde{B}^0 - B^0, \tilde{\Bar{\Sigma}}^0 - \Bar{\Sigma}^0, \tilde{\alpha}-\alpha, \tilde{X} - X, \tilde{Y}-Y, \tilde{\Bar{Z}} - \Bar{Z})$$
    and $\Delta F_t = \tilde{F}_t(X_t, \alpha_t, m_t) - F_t(X_t, \alpha_t, m_t)$.
    Let $\beta \in [-\frac{c}{2}, \frac{c}{2}]$. Then, for a potentially larger $\ell_\Theta > 0$, but still only depending on $M, k_L, c, l_F$ and independent of $\beta, \beta^0, t, T, n, d$, we have
    \begin{eqnarray*}
        &&\mathbb{E}\bigg[e^{2\beta T}\Vert\Delta X_T\Vert^2 + \int_t^T e^{2\beta s} \Vert\Delta X_s \Vert^2 ds\bigg] \\
        &\leq& \ell_\Theta \mathbb{E}\bigg[ e^{2 \beta t}\Vert \Delta X_t\Vert^2+ \int_t^Te^{2\beta s} (\Vert \Delta \alpha_s \Vert^2 + \Vert \Delta B^0_s\Vert^2 + \Vert \Delta \Bar{\Sigma}^0_s\Vert^2)ds \bigg],
    \end{eqnarray*}
    and
    \begin{eqnarray*}
        &&\mathbb{E}\bigg[e^{2\beta t}\Vert \Delta Y_t \Vert^2 + \int_t^T e^{2\beta s}(\Vert \Delta Y_s \Vert^2+\Vert  \Delta \Bar{Z}_s\Vert^2)ds \bigg] \\
        &\leq& \ell_\Theta \mathbb{E}\bigg[ e^{2\beta t}\Vert \Delta X_t \Vert^2 +  e^{2\beta T} \Vert \Delta Y_T \Vert^2 + \int_t^T e^{2\beta s} (\Vert \Delta F_s \Vert^2 + \Vert \Delta \alpha_s \Vert^2 + \Vert \Delta B^0_s\Vert^2 + \Vert \Delta \Bar{\Sigma}^0_s\Vert^2) ds\bigg],
    \end{eqnarray*}
    as well as
    $$\Vert \Delta X \Vert_{\beta^0, t}^2 + \Vert \Delta Y \Vert_{\beta^0, t}^2 + \Vert \Delta \Bar{Z}\Vert_{\beta^0, t}^2 \leq \ell_\Theta(\Vert \Delta F \Vert_{\beta^0, t}^2+ \Vert \Delta \alpha \Vert_{\beta^0, t}^2 + \Vert \Delta B^0 \Vert_{\beta^0 , t}^2 + \Vert \Delta \Bar{\Sigma}^0 \Vert_{\beta^0, t}^2)$$
    for all $t\geq 0$.
\end{corollary}
\begin{proof}
    The estimates for the forward equation are an immediate consequence of Lemma \ref{lem: prl estm} since the equation is linear. The estimates for the backward equation can also be obtained as a consequence of the previous estimates and relying on $\tilde{F}$ being Lipschitz.
\end{proof}

\subsection{Canonical mean field equilibria}
From now on, we assume that all coefficients satisfy Assumption \ref{assum:exists}. Let $(m, \alpha)$ be any mean field equilibrium. By Lemma \ref{lem: prl estm}, we can consider the adjoint processes $(Y, \Bar{Z}) \in \mathbb{V}^2(\Omega, \mathbb{R}^n \times \mathbb{R}^{n \times 2d})$ as the unique solution of
\begin{equation}\label{eq: bkw adj}
    Y_t = Y_T + \int_t^T D_xh_s(X_s, \alpha_s, m_s, Y_s, \Bar{Z}_s)ds - \int_t^T \Bar{Z}_s d\Bar{W}_s.
\end{equation}
Since $\alpha$ needs to minimize $J(m, \cdot)$, by the ergodic maximum principle as in Theorem \ref{thm:nsc smp}, for any $\beta \in \mathfrak{A}$,
$$\limsup_{T\rightarrow\infty} \frac{1}{T} \mathbb{E}\bigg[\int_0^T (\beta_s - \alpha_s)^\top D_ah_s(X_s, \alpha_s, m_s, Y_s, \Bar{Z}_s)ds\bigg] \geq 0.$$
Writing
$$\hat{\alpha}_t(x,m,y,z,z^0) : = \argmin_{a\in A} h_t(x,a,m,y,z,z^0),$$
we can see that this property is weaker than $\alpha_t = \hat{\alpha}_t(X_t, m_t, Y_t, \Bar{Z}_t)$, which is the usual optimality condition found in finite horizon control problems. Note that $\hat{\alpha}$ is well defined and Lipschitz as $h_t$ is strongly convex in $a$. This leads us to consider a particular kind of mean field equilibria.
\begin{definition}\label{def: can mfe}
    Let $(m, \alpha)$ be a mean field equilibrium and let $(Y, \Bar{Z})$ be the solution to \eqref{eq: bkw adj}. We call $(m, \alpha)$ a canonical mean field equilibrium if $dt \times \mathbb{P}$ a.e., $\alpha_t = \hat{\alpha}_t(X_t, m_t, Y_t, \Bar{Z}_t)$.
\end{definition}
By definition, finding canonical mean field equilibria amounts to solving the fully coupled infinite horizon McKean-Vlasov FBSDE
\begin{equation}\label{eq: afn ICMFBSDE}
    \begin{cases}
        X_t = \xi + \int_0^t (B^0_s + B^1_s \alpha_s + B^2_s X_s) ds + \int_0^t (\Bar{\Sigma}^0_s + \Bar{\Sigma}^1_s \alpha_s + \Bar{\Sigma}^2_s X_s) d\Bar{W}_s\\     
        Y_t = Y_T + \int_t^T D_xh_s(X_s, \alpha_s, m_s, Y_s, \Bar{Z}_s)ds - \int_t^T \Bar{Z}_s d\Bar{W}_s, \;\; 0 \leq t \leq T<\infty\\
        m_t = \mathcal{L}(X_t\vert \mathcal{F}^0_t), \;\; \alpha_t = \hat{\alpha}_t( X_t, m_t, Y_t, \Bar{Z}_t)  .
    \end{cases}
\end{equation}
We say that $(X, Y, \Bar{Z})$ is a solution to the equation \eqref{eq: afn ICMFBSDE}, if it satisfies \eqref{eq: afn ICMFBSDE}, and belongs to $\mathbb{S}^2(\Omega, \mathbb{R}^n \times \mathbb{R}^n)\times \mathbb{V}^2(\Omega, \mathbb{R}^{n \times 2d})$. Since $\hat{\alpha}$ is Lipschitz, for any solution $(X,Y,\Bar{Z})$, the process $\alpha$ must belong to $\mathbb{V}^2(\Omega,A)$.\par
To prove existence of solutions, we extend the method of continuation initiated in \cite{peng1999fully} in the case of stochastic control problems and further used e.g. in \cite{TangpiJackson} for finite horizon mean field games. Recall however that the convexity condition used in \cite{TangpiJackson} is weaker than the one used in the present paper, which requires new arguments.\par
In the subsequent analysis, we will first fix some $\beta \in (0, \frac{c}{2}]$ such that $(B^0, \Bar{\Sigma}^0) \in \mathbb{T}_\beta^2(\Omega, \mathbb{R}^n \times \mathbb{R}^{n \times 2d} )$. Let us denote by $\Psi=\mathbb{T}^2_\beta(\Omega, \mathbb{R}^n \times \mathbb{R}^n \times \mathbb{R}^{n\times 2d} \times \mathbb{R}^k)$ the space of all processes $\psi^0 = (b^0, f^0, \sigma^0, l^0)$. For any $\delta \in [0,1]$ and $\psi^0 \in \Psi$, we define a family of infinite horizon FBSDEs:
\begin{equation}\label{eq: afn ICMFBSD delta}
\tag{$\mathfrak{E}(\delta, \psi^0)$}
\begin{cases}
\vspace{.2cm}
    X_t = \xi + \int_0^t (\delta(B^0_s + B^1_s \alpha_s + B^2_s X_s) - (1-\delta)cX_s + b^0_s) ds\\ \vspace{.2cm}
    \quad + \int_0^t (\delta(\Bar{\Sigma}^0_s + \Bar{\Sigma}^1_s \alpha_s + \Bar{\Sigma}^2_s X_s) + \sigma^0_s) d\Bar{W}_s\\
    Y_t = Y_T + \int_t^T (\delta D_xh_s(X_s, \alpha_s, m_s, Y_s, \Bar{Z}_s) -c (1-\delta)Y_s + f^0_s)ds - \int_t^T \Bar{Z}_s d\Bar{W}_s\\
    m_t = \mathcal{L}(X_t \vert \mathcal{F}^0_t),\;\; \alpha_t = \hat{\alpha}^\delta_t( X_t, m_t, Y_t, \Bar{Z}_t, l^0_t)
\end{cases}
\end{equation}
with the function $\hat{\alpha}^\delta$ defined as $$\hat{\alpha}^\delta_t( x, m, y, \Bar{z}, l) = \arg\min_{a\in A} \Big(\delta h_t(x, a, m, y, \Bar{z}) + (1-\delta)\frac{C_L}{2}\Vert a\Vert^2 + a^\top l\Big).$$ 
Note that the equation $\mathfrak{E}(1, 0)$ coincides with \eqref{eq: afn ICMFBSDE}.\par
First, we again consider for any $\psi^0 \in \Psi$ the equation $\mathfrak{E}(0, \psi^0)$. 
This system is decoupled and the solution is thus given by Lemma \ref{lem: prl estm}.\par
For $\delta > 0$, observe that if we are given an arbitrary $\alpha \in \mathbb{T}^2_\beta(\Omega, A)$, inserting it into equation $\mathfrak{E}(\delta, \psi^0)$ without the optimality condition decouples the system. In particular, for each $\alpha \in \T^2_\beta(\Omega,A)$ and $\psi^0\in \Psi$, by Lemma \ref{lem: prl estm}, there exists a unique solution $(X, Y, \Bar{Z})$. 
This allows us to define a map $\Theta^\delta =(X^\delta, Y^\delta, \Bar{Z}^\delta): \mathbb{T}^2_\beta(\Omega, A) \times \Psi \rightarrow \mathbb{T}^2_\beta(\Omega, \mathbb{R}^n \times \mathbb{R}^n \times \mathbb{R}^{n \times 2d})$, mapping $\alpha$ and $\psi^0$ to the solution $(X,Y,Z)$ of the decoupled FBSDE
\begin{equation*}
\begin{cases}
\vspace{.2cm}
    X_t = \xi + \int_0^t (\delta(B^0_s + B^1_s \alpha_s + B^2_s X_s) - (1-\delta)cX_s + b^0_s) ds\\ \vspace{.2cm}
    \quad + \int_0^t (\delta(\Bar{\Sigma}^0_s + \Bar{\Sigma}^1_s \alpha_s + \Bar{\Sigma}^2_s X_s)+ \sigma^0_s) d\Bar{W}_s\\
    Y_t = Y_T + \int_t^T (\delta D_xh_s(X_s, \alpha_s, m_s, Y_s, \Bar{Z}_s) -c (1-\delta)Y_s + f^0_s)ds - \int_t^T \Bar{Z}_s d\Bar{W}_s,\,     m_t = \mathcal{L}(X_t \vert \mathcal{F}^0_t).
\end{cases}
\end{equation*}
Note that the coefficients of the decoupled FBSDE satisfy the conditions of Corollary \ref{cor: tht estm} uniformly in $\delta$. This shows that $\Theta^\delta$ is $\ell_\Theta$-Lipschitz with $\ell_\Theta$ independent of $\delta$ and $\beta$.\par
Now, using displacement monotonicity, if we actually consider solutions of the coupled FBSDE $\mathfrak{E}(\delta, (\psi^0))$, we can derive the following estimate.
\begin{lemma}\label{lem: IH alph estm}
    For a fixed $\delta \in [0, 1]$, and $i \in \lbrace 1, 2\rbrace$, let $\Theta^i=(X^i, Y^i, \Bar{Z}^i)$ together with $\alpha^i$ and $m^i$ be solutions of $\mathfrak{E}(\delta, (\psi^0)^i)$ for $(\psi^0)^i \in \Psi$. 
    Then, there exists $\Bar{\beta}\in (0, \frac{c}{2}]$ small enough such that $(B^0, \Bar{\Sigma}^0) \in \mathbb{T}_{\Bar{\beta}}^2(\Omega, \mathbb{R}^n \times \mathbb{R}^{n \times 2d})$ and otherwise only depending on $M$, $k_L$, $c$ and $\ell_L$ but independent of $\delta$, such that for any $0 < \beta < \Bar{\beta}$, we have $\Vert \alpha^1 - \alpha^2 \Vert_\beta^2 \leq \frac{4}{C_L} \Vert (\psi^0)^1 - (\psi^0)^2\Vert_\beta^2$.
\end{lemma}
\begin{proof}
Given two solutions $(X^i, Y^i, \Bar{Z}^i)$ for $i \in \lbrace 1, 2\rbrace$, let us also write $m^i_\cdot = \mathcal{L}(X^i_\cdot\vert \mathcal{F}^0_\cdot)$, as well as $\Delta (X, Y, \Bar{Z}) = (X^1, Y^1, \Bar{Z}^1) - (X^2, Y^2, \Bar{Z}^2)$, $\Delta \alpha = \alpha^1 - \alpha^2$ and $\Delta \psi^0 = (\psi^0)^1 - (\psi^0)^2$. By Itô's Lemma, for any $t \leq T$,
\begin{eqnarray*}
    &&\mathbb{E}[e^{2\beta T}\Delta X_T^\top \Delta Y_T - e^{2\beta t}\Delta X_t^\top \Delta Y_t]\\
    &=&\mathbb{E}\bigg[\int_t^T e^{2\beta s}(2\beta \Delta X_s^\top \Delta Y_s  + \Delta Y_s^\top \Delta b^0_s - \Delta X_s^\top \Delta f^0_s + tr(\Delta \Bar{Z}_s^\top \Delta \sigma^0_s))ds\\
    &+& \delta \int_t^T e^{2\beta s} (((B^1_s)^\top \Delta Y_s + \langle \Bar{\Sigma}^1_s, \Delta \Bar{Z}_s \rangle )^\top \Delta \alpha_s \\
    &-& \Delta X_s^\top (D_xL_s(X^1_s, \alpha^1_s , m^1_s) - D_xL_s(X^2_s, \alpha^2, m^2_s))) ds\bigg]\\
    &\leq&\mathbb{E}\bigg[\int_t^T e^{2\beta s}(2\beta \Delta X_s^\top \Delta Y_s  + \Delta Y_s^\top \Delta b^0_s - \Delta X_s^\top \Delta f^0_s + tr(\Delta \Bar{Z}_s^\top \Delta \sigma^0_s))ds\\
    &-&\int_t^T e^{2\beta s} \Delta \alpha_s^\top(\delta(D_aL_s(X^1_s, \alpha^1_s, m^1_s) - D_aL_s(X^2_s, \alpha^2_s, m^2_s))+(1-\delta)C_L\Delta \alpha_s + \Delta l^0_s)ds\\
    &-& \delta \int_t^T e^{2\beta s} \Delta X_s^\top (D_xL_s(X^1_s, \alpha^1_s , m^1_s) - D_xL_s(X^2_s, \alpha^2, m^2_s)) ds\bigg]\\
    &\leq& \mathbb{E}\bigg[\int_t^T e^{2\beta s}\bigg(\vert \beta \vert + \frac{C_L}{4\ell_\Theta}\bigg)\Vert \Delta X_s \Vert^2 + \bigg(\vert \beta \vert + \frac{C_L}{4\ell_\Theta}\bigg)\Vert \Delta Y_s \Vert^2 + \frac{C_L}{4\ell_\Theta} \Vert \Delta \Bar{Z}_s \Vert^2 + \frac{C_L}{4}\Vert \Delta \alpha_s \Vert^2 ds\\
    &+&\int_t^T e^{2\beta s}\bigg(\frac{\ell_\Theta}{C_L}\Vert \Delta f^0_s\Vert^2 + \frac{\ell_\Theta}{C_L}\Vert \Delta b^0_s \Vert^2 + \frac{\ell_\Theta}{C_L}\Vert \Delta \sigma^0_s\Vert^2 + \frac{1}{C_L}\Vert \Delta l^0_s \Vert^2 - C_L \Vert \Delta\alpha_s\Vert^2\bigg)ds\bigg]
\end{eqnarray*}
where the first inequality relied on optimality of $\alpha^1$ and $\alpha^2$ respectively, and the second inequality used displacement monotonicity applied conditionally on $\mathcal{F}^0_s$. Using Corollary \ref{cor: tht estm}, we thus have
$$\bigg(\frac{C_L}{2} - \vert \beta \vert \ell_\Theta\bigg) \Vert \Delta \alpha \Vert_\beta^2 \leq \ell_\Theta\bigg(\beta + \frac{C_L}{4 \ell_\Theta} + \frac{1}{C_L}\bigg)(\Vert \Delta b^0_s \Vert_\beta^2 + \Vert \Delta \sigma^0_s \Vert_\beta^2 + \Vert \Delta f^0_s \Vert_\beta^2) + \frac{1}{C_L}\Vert \Delta l^0_s \Vert_\beta^2 $$
so that the statement follows by taking $\Bar{\beta} = \min(\frac{C_L}{2\ell_\Theta},\frac{c}{2})$.

\end{proof}
We are ready to prove our main result on infinite horizon McKean-Vlasov FBSDEs.

\begin{theorem}\label{thm: IH FBSDE E}
    Let Assumption \ref{assum:exists} be satisfied. Then, equation \eqref{eq: afn ICMFBSDE} admits a unique solution $(\hat{X}, \hat{Y}, \hat{\Bar{Z}}) \in \mathbb{S}^2(\Omega, \mathbb{R}^n \times \mathbb{R}^n) \times \mathbb{V}^2(\Omega, \mathbb{R}^{n\times 2d})$ with corresponding $\hat{\alpha} \in \mathfrak{A}$.\par
    Consequently, writing $\hat{m}_t = \mathcal{L}(\hat{X}_t\vert \mathcal{F}^0_t)$, $(\hat{m}, \hat{\alpha})$ is the unique canonical mean field equilibrium.
\end{theorem}
\begin{proof}
    Take $\Bar{\beta}$ like in Lemma \ref{lem: IH alph estm}. For $\beta \in (0, \Bar{\beta})$, uniqueness of solutions in $\mathbb{S}^2(\Omega, \mathbb{R}^n \times \mathbb{R}^n) \times \mathbb{T}_{\beta}(\Omega, \mathbb{R}^{n \times 2d})$ is immediate using Lemma \ref{lem: IH alph estm}, which clearly also implies uniqueness in $\mathbb{S}^2(\Omega, \mathbb{R}^n \times \mathbb{R}^n) \times \mathbb{V}^2(\Omega, \mathbb{R}^{n\times 2d})$.\par
    For existence, as mentioned before, we rely on the method of continuation. Fix $\beta \in (0, \Bar{\beta})$ for now. We introduce the map
\begin{eqnarray*}
    &&\mathfrak{D}: \mathbb{T}^2_\beta( \Omega, \mathbb{R}^n \times \mathbb{R}^n \times \mathbb{R}^{n\times 2d})\times\mathbb{T}^2_\beta(\Omega, A)\rightarrow \Psi\\
    &&(\Theta, \alpha) \mapsto (B^0 + B^1\alpha + B^2 X + cX, D_xh(X, \alpha, \mathcal{L}(X\vert\mathcal{F}^0_\cdot), Y, Z) + cY,\\
    &&\Bar{\Sigma}^0 + \Bar{\Sigma}^1 \alpha + \Bar{\Sigma}^2 X,D_ah(X, \alpha, \mathcal{L}(X\vert\mathcal{F}^0_\cdot), Y, Z) - C_L \alpha).
\end{eqnarray*}
By Lemma \ref{lem: prl estm}, the image of $\mathfrak{D}$ does indeed lie in $\Psi$. Further, independently of $\delta$ and $\beta$, the function $\mathfrak{D}$ is $\ell_{\mathfrak{D}}$-Lipschitz for some constant $\ell_{\mathfrak{D}}> 0$ with respect to $\Vert \cdot \Vert_\beta$.\par
We have already seen that for any $\psi^0 \in \Psi$, there is a unique solution to $\mathfrak{E}(0, \psi^0)$. Let us now consider a $\delta \in [0, 1]$ such that $\mathfrak{E}(\delta, \psi^0)$ admits a unique solution for any $\psi^0 \in \Psi$ which together with the optimal control we denote by $\mathfrak{a}^\delta(\psi^0)=(\Theta, \alpha)$.\par
Fix $\epsilon \in (0, 1]$ and $\psi^0\in \Psi$. We consider the map $\hat{\mathfrak{a}}^{\epsilon, \delta}_{\psi^0}:\mathbb{T}^2_\beta( \Omega, \mathbb{R}^n \times \mathbb{R}^n \times \mathbb{R}^{n\times 2d})\times\mathbb{T}^2_\beta(\Omega, A) \rightarrow \mathbb{T}^2_\beta( \Omega, \mathbb{R}^n \times \mathbb{R}^n \times \mathbb{R}^{n\times 2d})\times\mathbb{T}^2_\beta(\Omega, A),(\Theta, \alpha) \mapsto \mathfrak{a}^\delta(\psi^0 + \epsilon\mathfrak{D}(\Theta, \alpha))$. For $i \in \lbrace 1, 2\rbrace$, consider $(\Theta^i, \alpha^i)\in\mathbb{T}^2_\beta( \Omega, \mathbb{R}^n \times \mathbb{R}^n \times \mathbb{R}^{n\times 2d})\times\mathbb{T}^2_\beta(\Omega, A)$ and $(\hat{\Theta}^i, \hat{\alpha}^i) = \hat{\mathfrak{a}}^{\epsilon, \delta}_{\psi^0}(\Theta^i, \alpha^i)$. Using the Lemmata \ref{lem: prl estm} and \ref{lem: IH alph estm}, we have
\begin{align*}
    \Vert \hat{\Theta}^1 - \hat{\Theta}^2 \Vert_\beta^2 + \Vert \hat{\alpha}^1 - \hat{\alpha}^2 \Vert_\beta^2 &\leq (\ell_\Theta + 1) \Vert \hat{\alpha}^1 - \hat{\alpha}^2 \Vert_\beta^2 + \ell_\Theta \epsilon^2 \Vert \mathfrak{D}(\Theta^1, \alpha^1) - \mathfrak{D}(\Theta^2, \alpha^2)\Vert_\beta^2\\
    &\leq\bigg(\frac{4(\ell_\Theta + 1)}{C_L} + \ell_\Theta\bigg)\epsilon^2 \Vert \mathfrak{D}(\Theta^1, \alpha^1) - \mathfrak{D}(\Theta^2, \alpha^2)\Vert_\beta^2 \\
    &\leq \ell_\mathfrak{D}^2 \bigg(\frac{4(\ell_\Theta + 1)}{C_L} + \ell_\Theta\bigg)\epsilon^2 (\Vert \Theta^1 -  \Theta^2 \Vert_\beta^2 + \Vert \alpha^1 -\alpha^2 \Vert_\beta^2).
\end{align*}
Therefore, we can see that if we choose $\epsilon_0 = \frac{1}{2\ell_{\mathfrak{D}}\sqrt{\frac{4(\ell_\Theta + 1)}{C_L} + \ell_\Theta}}$, which is a constant independent of $\delta$ and $\beta$, we can see that $\hat{\mathfrak{a}}^{\epsilon, \delta}_{\psi^0}$ is for $\epsilon \leq \epsilon_0$ an $\frac{1}{2}$ contraction over a complete space, and must admit a fixed point.\par
Now, for any $\epsilon \leq \min(\epsilon_0, 1 - \delta)$ we consider such a fixed point $(\Theta^{\epsilon, \delta}_{\psi^0}, \alpha^{\epsilon, \delta}_{\psi^0})$ of $\hat{\mathfrak{a}}^{\epsilon, \delta}_{\psi^0}$. Clearly, by comparing the equations we can see that $(\Theta^{\epsilon, \delta}_{\psi^0}, \alpha^{\epsilon, \delta}_{\psi^0})$ solving $\mathfrak{E}(\delta, \psi^0 + \epsilon \mathfrak{D}(\Theta^{\epsilon, \delta}_{\psi^0}, \alpha^{\epsilon, \delta}_{\psi^0}))$ actually implies that $(\Theta^{\epsilon, \delta}_{\psi^0}, \alpha^{\epsilon, \delta}_{\psi^0})$ is also a solution of $\mathfrak{E}(\delta + \epsilon, \psi^0)$. As $\psi^0$ was chosen arbitrary, this thus shows that for any $\psi^0$, for $\delta' \in [\delta, \min(1, \delta + \epsilon_0)]$, the equation $\mathfrak{E}(\delta', \psi^0)$ admits a solution. As $\epsilon_0$ is independent of $\delta$, this inductively shows that $\mathfrak{E}(1, 0)$ and thus \eqref{eq: afn ICMFBSDE} admits a solution $(\hat{\Theta}, \hat{\alpha})$.\par
Next, let us show $\hat{\alpha} \in \mathbb{V}^2(\Omega, A)$. Let $\epsilon_0$ be as above and write $m = \lceil \frac{1}{\epsilon_0} \rceil$ and $\epsilon = \frac{1}{m}$. Note that $\epsilon_0$ and $m$ are independent of $\beta$.\par
As we have shown above, given any $\psi^0 \in \Psi$, $\hat{\mathfrak{a}}^{\epsilon, \delta}_{\psi^0}$ is a $\frac{1}{2}$-contraction and thus admits a fixed point $(\Theta^{\epsilon, \delta}_{\psi^0}, \alpha^{\epsilon, \delta}_{\psi^0})$ which solves $\mathfrak{E}(\delta + \epsilon, \psi^0)$. Like in the proof of Banach's fixed point theorem, this fixed point can be constructed via an iterative scheme, and we have the bound
$$\Vert \Theta^{\epsilon, \delta}_{\psi^0}\Vert_\beta^2 + \Vert \alpha^{\epsilon, \delta}_{\psi^0} \Vert_\beta^2 \leq 4 \Vert \hat{a}^{\epsilon, \delta}_{\psi^0}(0,0) \Vert^2.$$
Note that $\hat{a}^{\epsilon, \delta}_{\psi^0}(0, 0)$ is by definition the unique solution of $\mathfrak{E}(\delta, \psi^0 + \epsilon \mathfrak{D}(0, 0))$.\par
Inductively, we can thus see that our solution satisfies
$$\Vert \Theta \Vert_\beta^2 + \Vert \alpha \Vert_\beta^2 \leq 4^m(\Vert \Theta^0 \Vert_\beta^2 + \Vert \alpha^0 \Vert_\beta^2)$$
where $\Theta^0$ together with $\alpha^0$ is the unique solution of $\mathfrak{E}(0, \mathfrak{D}(0, 0))$.\par
The equation $\mathfrak{E}(0, \mathfrak{D}(0, 0))$ can be solved explicitly. In fact, it is fully decoupled and $(X^0, Y^0, Z^0)$ is determined independently of $\alpha^0$. By Lemma \ref{lem: prl estm}, we have $\Vert X^0 \Vert_\beta^2 \leq \ell_\Theta(\Vert B^0 \Vert_\beta^2 + \Vert \Bar{\Sigma}^0 \Vert_\beta^2)$, $\Vert Y^0 \Vert_\beta^2 + \Vert Z^0 \Vert_\beta^2 \leq \ell_\Theta \Vert D_x L(0, 0, \delta_0) \Vert_\beta^2$, and $\Vert \alpha^0\Vert_\beta^2 \leq \frac{1}{C_L^2}\Vert D_aL(0, 0, \delta_0) \Vert_\beta^2$. Hence, 
$$\Vert \hat{\Theta} \Vert_\beta^2 + \Vert \hat{\alpha} \Vert_\beta^2 \leq 4^m(\ell_\Theta(\Vert B^0 \Vert_\beta^2 + \Vert \Bar{\Sigma}^0 \Vert_\beta^2) + \ell_\Theta \Vert D_x L(0, 0, \delta_0) \Vert_\beta^2 +  \frac{1}{C_L^2}\Vert D_aL(0, 0, \delta_0) \Vert_\beta^2).$$
Since the constants appearing in this estimate are all independent of $\beta$, this shows $(\hat{\Theta}, \hat{\alpha}) \in \mathbb{V}^2(\Omega, \mathbb{R}^n \times \mathbb{R}^n \times \mathbb{R}^{n \times 2d} \times A)$.\par
Lastly, by Theorem \ref{thm: sfc smp}, it is immediate that $(\hat{m}, \hat{\alpha})$ is a mean field equilibrium.

\end{proof}
\subsection{Canonical Nash equilibria}
In analogy to our mean field equilibria discussion, we will define canonical Nash equilibria as follows
\begin{definition}\label{def: c NE}
    Let $\boldsymbol{\alpha}^N \in \mathcal{A}_N^N$ be a Nash equilibrium and consider the adjoint equation
    \begin{eqnarray*}
        Y^{i,N}_t &=& Y^{i, N}_T + \int_t^T D_xh_s(X^{i,N}_s,\alpha^{i,N}_s, m^N_s,Y^{i,N}_s,Z^{i,i,N}_s, Z^{i,0,N}_s )\\ 
        &+& \frac1ND_mL_s(X^{i,N}_s,\alpha^{i,N}_s, m^N_s, X^{i,N}_s)ds - \sum_{j=1}^N\int_t^T Z^{i,j,N}_sdW^j_s - \int_t^T Z^{i,0,N}_sdW_s^0.
    \end{eqnarray*}
    We say that $\boldsymbol{\alpha}$ is a canonical Nash equilibrium if $dt \times \mathbb{P}$ a.e., $\alpha^{i, N}_t = \hat{\alpha}_t( X^{i, N}_t, m^N_t, Y^{i, N}_t, Z^{i, i, N}_t, Z^{i,0,N}_t)$.
\end{definition}
We will thus again look for solutions of the FBSDE 
\begin{equation}
    \label{eq:N-FBSDE}
        \begin{cases}
            X^{i,N}_t = \xi^i + \int_0^t (B^0_s + B^1_s \alpha^{i, N}_s + B^2_s X^{i,N}_s) ds + \int_0^t (\Bar{\Sigma}^0_s + \Bar{\Sigma}^1_s\alpha^{i, N}_s + \Bar{\Sigma}^2_s X^{i,N}_s) d\Bar{W}^i_s\\ 
            Y^{i,N}_t = Y^{i, N}_T + \int_t^T D_xh_s(X^{i,N}_s,\alpha^{i,N}_s, m^N_s, Y^{i,N}_s,Z^{i,i,N}_s, Z^{i,0,N}_s )\\ 
               + \frac1ND_mL_s(X^{i,N}_s,\alpha^{i,N}_s, m^N_s, X^{i,N}_s)ds 
             - \sum_{j=1}^N\int_t^T Z^{i,j,N}_sdW^j_s - \int_t^T Z^{i,0,N}_sdW_s^0.\\
             \alpha^{i, N}_t = \hat{\alpha}_t( X^{i, N}_t, m^N_t, Y^{i, N}_t, Z^{i, i, N}_t, Z^{i,0,N}_t)
        \end{cases}
    \end{equation}
where $\Bar{W}^i := (W^i, W^0)$. Before we discuss well posedness of \eqref{eq:N-FBSDE}, let us first prove a slightly stronger version of the ergodic maximum principle. This is necessary since in the control problem faced by each player, the running cost function is in general no longer convex in the state variable as it also appears in the empirical measure, whereas $L$ only needs to be convex in $x$ for fixed $m$. Still, as we will see, for sufficiently large $N$, we can instead rely on the strong convexity of $a$.
\begin{lemma}\label{lem: NP opt}
    Let Assumptions \ref{assum:exists} and \ref{assum:NPG} hold. Consider any $\boldsymbol{\alpha}^N \in \mathcal{A}_N^N$ and any other $\Bar{\alpha} \in \mathcal{A}_N$. Let $(Y^{i, N}, Z^{i, j, N}, Z^{i, 0, N})$ be the solution to
    \begin{eqnarray*}
        Y^{i,N}_t &=& Y^{i, N}_T + \int_t^T D_xh_s(X^{i,N}_s,\alpha^{i,N}_s, m^N_s, Y^{i,N}_s,Z^{i,i,N}_s, Z^{i,0,N}_s )\\ 
               &+& \frac1ND_mL_s(X^{i,N}_s,\alpha^{i,N}_s, m^N_s, X^{i,N}_s)ds 
             - \sum_{j=1}^N\int_t^T Z^{i,j,N}_sdW^j_s - \int_t^T Z^{i,0,N}_sdW_s^0.
    \end{eqnarray*}
    and let $\Bar{X}^{i, N}$ be the state of player $i$ when choosing control $\Bar{\alpha}$ instead of $\alpha^{i, N}$, as well as $\Bar{m}^{i, N}_t = \frac{1}{N}(\delta_{\Bar{X}^{i, N}_ t} + \sum_{j \neq i} \delta_{X^{j, N}_t})$. Then, there is $N_0 \geq 1$ such that for any $N \geq N_0$ and $T > 0$,
    \begin{eqnarray*}
        &&\frac{1}{T}\mathbb{E}\bigg[\int_0^T L_s(\bar{X}^{i, N}_s, \bar{\alpha}_s, \bar{m}^{i, N}_s) - L_s(X^{i, N}_s, \alpha^{i, N}_s, m^N_s)ds\bigg] \geq \frac{1}{T}\mathbb{E}\bigg[-(\bar{X}^{i, N}_T - X^{i, N}_T)^\top Y^{i, N}_T \\
        &+& \int_0^T \frac{C_L}{4}\Vert \bar{\alpha}_s - \alpha^{i, N}_s\Vert^2 +(\bar{\alpha}_s - \alpha^{i, N}_s)^\top(D_ah_s(X^{i, N}_s, \alpha^{i, N}_s, m^N_s, Y^{i, N}_s,Z^{i, i, N}_s,Z^{i,0,N}_s)ds\bigg].
    \end{eqnarray*}
    In particular, if 
    $$\liminf_{T\rightarrow\infty} \frac{1}{T}\mathbb{E}\bigg[\int_0^T(\bar{\alpha}_s - \alpha^{i, N}_s)^\top(D_ah_s(X^{i, N}_s, \alpha^{i, N}_s, m^N_s, Y^{i, N}_s,Z^{i, i, N}_s,Z^{i,0,N}_s)ds\bigg] \geq 0,$$
    we have $J^{i, N}(\boldsymbol{\alpha}^{-i, N}, \Bar{\alpha}) - J^{i, N}(\boldsymbol{\alpha}^N) \geq \frac{C_L}{4} \liminf_{T\rightarrow \infty} \frac{1}{T} \mathbb{E}[\int_0^T \Vert \Bar{\alpha}_s - \alpha^{i, N}_s \Vert^2 ds] \geq 0$.
\end{lemma}
\begin{proof}
    By the convexity property of $(x, a) \mapsto L_t(x, a, m)$, we have
    \begin{eqnarray*}
        &&\frac{1}{T}\mathbb{E}\bigg[\int_0^T L_s(\bar{X}^{i, N}_s, \bar{\alpha}_s, m^N_s) - L_s(X^{i, N}_s, \alpha^{i, N}_s, m^N_s)ds\bigg]\geq \frac{1}{T}\mathbb{E}\bigg[\int_0^T\frac{C_L}{2}\Vert \bar{\alpha}_s - \alpha^{i, N}_s \Vert^2\\
        &+&(\bar{X}^{i, N}_s - X^{i, N}_s)^\top D_xL_s(X^{i, N}_s, \alpha^{i, N}_s, m^N_s)+(\bar{\alpha}_s - \alpha^{i, N}_s)^\top D_aL_s(X^{i, N}_s, \alpha^{i, N}_s, m^N_s) ds\bigg]\\
        &=&\frac{1}{T}\mathbb{E}\bigg[\int_0^T\frac{C_L}{2}\Vert\bar{\alpha}_s - \alpha^{i, N}_s\Vert^2\\
        &+&(\bar{\alpha}_s - \alpha^{i, N}_s)^\top(D_aL_s(X^{i, N}_s, \alpha^{i, N}_s, m^N_s)+(B^1_s)^\top Y^{i, N}_s + (\Sigma^1_s)^\top Z^{i, i, N}_s + (\Sigma^{0,1}_s)^\top Z^{i,0,N}_s)\\
        &-& \frac{1}{N}(\bar{X}^{i, N}_s - X^{i, N}_s)^\top D_mL_s(X^{i, N}_s, \alpha^{i, N}_s, m^N_s, X^{i, N}_s) ds-  (\bar{X}^{i, N}_T - X^{i, N}_T)^\top Y^{i, N}_T\bigg]
    \end{eqnarray*}
    Using Lemma \ref{lem: em estm} below, we further have
    \begin{eqnarray*}
        &&\frac{1}{T}\mathbb{E}\bigg[\int_0^T L_s(\bar{X}^{i, N}_s, \bar{\alpha}_s, \bar{m}^{i, N}_s) - L_s(\bar{X}^{i, N}_s, \bar{\alpha}_s, m^N_s)ds\bigg] \\
        &\geq& \frac{1}{T}\mathbb{E}\bigg[\int_0^T \frac{1}{N}D_mL_s(\bar{X}^{i, N}_s, \bar{\alpha}^{i, N}_s, m^N_s, X^{i, N}_s)^\top(\bar{X}^{i, N}_s - X^{i, N}_s) - \frac{\ell_m}{N}\Vert \bar{X}^{i, N}_s - X^{i, N}_s \Vert^2 ds\bigg].
    \end{eqnarray*}
    Thus, by Corollary \ref{cor: tht estm},
    \begin{eqnarray*}
        &&\frac{1}{T}\mathbb{E}\bigg[\int_0^T L_s(\bar{X}^{i, N}_s, \bar{\alpha}_s, \bar{m}^{i, N}_s) - L_s(X^{i, N}_s, \alpha^{i, N}_s, m^N_s)ds\bigg] \\
        &\geq& \frac{1}{T}\mathbb{E}\bigg[-(\bar{X}^{i, N}_T - X^{i, N}_T)^\top Y^{i, N}_T + \int_0^T \frac{1}{2}\bigg(C_L - \frac{\ell_m}{N}(5\ell_\Theta + 1)\bigg)\Vert \bar{\alpha}_s - \alpha^{i, N}_s\Vert^2\\
        &+&(\bar{\alpha}_s - \alpha^{i, N}_s)^\top\big(D_aL_s(X^{i, N}_s, \alpha^{i, N}_s, m^N_s)+(B^1_s)^\top Y^{i, N}_s + (\Sigma^1_s)^\top Z^{i, i, N}_s + (\Sigma^{0,1}_s)^\top Z^{i,0,N}_s\big)ds\bigg]
    \end{eqnarray*}
    so that the result follows by taking $N_0 \geq \frac{2\ell_m(5\ell_\Theta + 1)}{C_L}$.
\end{proof}
\begin{lemma}\label{lem: em estm}
    Consider any $\Phi: \mathcal{P}_2(\mathbb{R}^n) \rightarrow \mathbb{R}$ that admits a Lions derivative that is $\ell_\Phi$-Lipschitz continuous. Then, for any $x^1, \dots, x^N, \tilde{x}^1, \dots, \tilde{x}^N \in \mathbb{R}^n$, we have
    $$\bigg\vert \Phi(\tilde{m}^N) - \Phi(m^N) - \frac{1}{N} \sum_{i=1}^N D_m\Phi(m^N, x^i)^\top(\tilde{x}^i-x^i) \bigg\vert \leq  \frac{\ell_\Phi}{N}\sum_{i = 1}^N \Vert \tilde{x}^i - x^i \Vert^2$$
    where $m^N$ is the empirical measure of $x^1, \dots, x^N$ and $\tilde{m}^N$ is the empirical measure of $\tilde{x}^1 \dots, \tilde{x}^N$.
\end{lemma}
\begin{proof}
    Let us write $x^i_\lambda = \lambda \tilde{x}^i + (1-\lambda)x^i$ and $m^N_\lambda$ as the empirical measure of $x^1_\lambda, \dots, x^N_\lambda$. Then,
    \begin{eqnarray*}
        &&\Phi(\tilde{m}^N) - \Phi(m^N) \\
        &=& \frac{1}{N} \sum_{i=1}^N D_m\Phi(m^N, x^i)^\top(\tilde{x}^i-x^i) + \int_0^1 \frac{1}{N}\sum_{i=1}^N (D_m\Phi(m^N_\lambda, x^i_\lambda) - D_m\Phi(m^N, x^i))^\top(\tilde{x}^i - x^i) d\lambda.
    \end{eqnarray*}
    For the second term, we have
    \begin{eqnarray*}
        && \bigg\vert \int_0^1 \frac{1}{N}\sum_{i=1}^N (D_m\Phi(m^N_\lambda, x^i_\lambda) - D_m\Phi(m^N, x^i))(\tilde{x}^i - x^i)^\top(\tilde{x}^i - x^i) d\lambda \bigg\vert\\
        &\leq&\frac{\ell_\Phi}{N}\sum_{i = 1}^N \int_0^1 (\mathcal{W}_2(m^N_\lambda, m^N) + \Vert x^i_\lambda - x^i\Vert)\Vert \tilde{x}^i - x^i \Vert d\lambda \\
        &\leq& \frac{\ell_\Phi}{N}\sum_{i = 1}^N \int_0^1 \lambda \bigg(\bigg(\frac{1}{N} \sum_{j=1}^N \Vert \tilde{x}^j - x^j \Vert^2\bigg)^{\frac{1}{2}}\Vert \tilde{x}^i - x^i\Vert + \Vert \tilde{x}^i - x^i \Vert^2\bigg)d\lambda \leq \frac{\ell_\Phi}{N}\sum_{i=1}^N \Vert \tilde{x}^i - x^i \Vert^2.
    \end{eqnarray*}

\end{proof}

\begin{theorem}\label{thm: exst NE}
    Let Assumptions \ref{assum:exists} and \ref{assum:NPG} be satisfied. Then, there exists $N_0 \geq 1$ such that for $N \geq N_0$, \eqref{eq:N-FBSDE} admits a unique solution $(\hat{X}^{i, N}, \hat{Y}^{i, N}, \hat{Z}^{i, j, N}, \hat{Z}^{i, 0, N}) \in (\mathbb{S}^2(\Omega^N, \mathbb{R}^n \times\mathbb{R}^n) \times \mathbb{V}^2(\Omega^N, (\mathbb{R}^{n \times d})^N \times \mathbb{R}^{n \times d}))^N$ with corresponding $\hat{\boldsymbol{\alpha}}^N \in \mathcal{A}_N^N$. Further, there is $C_a>0$ independent of $N$ such that for sufficiently small $\beta>0$, we have $\Vert \hat{\alpha}^{i, N}\Vert_\beta^2 \leq \frac{C_a}{\beta}$.\par
    This $\hat{\boldsymbol{\alpha}}^N$ is the unique canonical Nash equilibrium.
\end{theorem}
\begin{proof}
    The proof for well posedness of \eqref{eq:N-FBSDE} essentially follows the same way as for that of \eqref{eq: afn ICMFBSDE} in the mean field case, as we have done in the proof of Theorem \ref{thm: IH FBSDE E}. For instance, by considering the forward and backward equation as $Nn$ dimensional equations, the preliminary estimates in Lemma \ref{lem: prl estm} and Corollary \ref{cor: tht estm} still apply, although the constant $\ell_\Theta$ is potentially larger due to a different larger Lipschitz constant of the driver of the backward equation, but independent of $N$.\par
    The main difference to \eqref{eq: afn ICMFBSDE} is that for the $N$ player game, $L$ also depends on $x$ through the empirical measure. Relying on \cite[Lemma 3.9.]{TangpiJackson}, Displacement monotonicity then still applies to the $D_xL$ term of the driver but not the $D_mL$ term. Let us demonstrate how the previous estimates can still be recovered in light of the proof of uniqueness.\par
    Consider any two solutions  $(X^{i,N}, Y^{i,N}, Z^{i,j,N}, Z^{i,0,N})$ and $(\tilde{X}^{i,N}, \tilde{Y}^{i,N}, \tilde{Z}^{i,j,N}, \tilde{Z}^{i,0,N})$ to \eqref{eq:N-FBSDE} and respective controls $\boldsymbol{\alpha}^N$ and $\tilde{\boldsymbol{\alpha}}^N$. We write $\tilde{m}^N_t = \frac{1}{N}\sum_{i=1}^N \delta_{\tilde{X}^{i, N}_t}$, $\Delta\boldsymbol{\alpha}^N = \boldsymbol{\alpha}^N - \tilde{\boldsymbol{\alpha}}^N$ and $(\Delta X^{i,N}, \Delta Y^{i,N}, \Delta Z^{i,j,N}, \Delta Z^{i,0,N})$ accordingly. Using Itô's lemma, \cite[Lemma 3.9.]{TangpiJackson}, and Corollary \ref{cor: tht estm},
    \begin{eqnarray}\label{eq: dm estm}
        &&\mathbb{E}\bigg[\sum_{i = 1}^N e^{2\beta T}(\Delta X^{i, N}_T)^\top\Delta Y^{i, N}_T - e^{2\beta t}(\Delta X^{i, N}_t)^\top\Delta Y^{i, N}_t\bigg] = \mathbb{E}\bigg[\sum_{i = 1}^N \int_t^T e^{2\beta s}(2\beta(\Delta X^{i, N}_s)^\top\Delta Y^{i, N}_s \notag\\
        &+&(\Delta \alpha^{i, N}_s)^\top((B^1_s)^\top \Delta Y^{i, N}_s + (\Sigma^1_s)^\top \Delta Z^{i, i, N}_s + (\Sigma^{0, 1}_s)^\top \Delta Z^{i, 0, N}_s) \notag\\
        &-& (\Delta X^{i, N}_s)^\top(D_xL(X^{i, N}_s, \alpha^{i, N}_s, m^N_s)-D_xL(\tilde{X}^{i, N}_s, \tilde{\alpha}^{i, N}_s, \tilde{m}^N_s))\notag\\
        &-&\frac{1}{N}(\Delta X^{i, N}_s)^\top(D_mL(X^{i, N}_s, \alpha^{i, N}_s, m^N_s,X^{i, N}_s)-D_mL(\tilde{X}^{i, N}_s, \tilde{\alpha}^{i, N}_s, \tilde{m}^N_s, \tilde{X}^{i, N}_s))  )ds\bigg]\notag\\
        &\leq&\mathbb{E}\bigg[\sum_{i = 1}^N \int_t^T e^{2\beta s} (\ell_\Theta\vert \beta \vert + \frac{7\ell_m\ell_\Theta}{2N} + \frac{\ell_m}{2N} -C_L) \Vert \Delta \alpha^{i, N}_s \Vert^2 ds\bigg]
    \end{eqnarray}
    so that as long as $N_0 \geq \frac{2\ell_m(7\ell_\Theta + 1)}{C_L}$ and $\vert \beta \vert \leq \frac{C_L}{4\ell_\Theta}$, we have
    $$\frac{C_L}{2}\mathbb{E}\bigg[\sum_{i=1}^N \int_t^T e^{2\beta s}\Vert \Delta \alpha^{i, N}_s \Vert^2 ds\bigg] \leq \mathbb{E}\bigg[\sum_{i = 1}^N  e^{2\beta t}(\Delta X^{i, N}_t)^\top\Delta Y^{i, N}_t - e^{2\beta T}(\Delta X^{i, N}_T)^\top\Delta Y^{i, N}_T\bigg].$$
    Since $\Delta X^{i, N}_0 = 0$, and $X^{i, N}, Y^{i, N} \in \mathbb{S}^2(\Omega, \mathbb{R}^n)$, so that, $\lim_{T\rightarrow \infty} \mathbb{E}[e^{2\beta T}(\Delta X^{i, N}_T)^\top \Delta Y^{i, N}_T] = 0$ for $\beta < 0$,
    we have $\boldsymbol{\alpha}^N = \tilde{\boldsymbol{\alpha}}^N$ and consequently, uniqueness for \eqref{eq:N-FBSDE}.\par
    Existence of solutions is again proven using the method of continuation. The same argument as above can be used to adapt Lemma \ref{lem: IH alph estm} to \eqref{eq:N-FBSDE}, and the remaining argument in the proof of Theorem \ref{thm: IH FBSDE E} stays the same. In particular, the constant $C_a$ is found the same way as the upper bound for $\Vert \hat{\alpha}\Vert_\beta$ is established, and one can check that $C_a$ can indeed be taken independently of $N$.\par
    Lastly, once a solution is found, it follows by Lemma \ref{lem: NP opt} that $\hat{\alpha}$ is a Nash equilibrium.
\end{proof}

\section{Convergence of the canonical equilibria}\label{sec: cnv CE}
In this section, we show the convergence of the previously constructed canonical equilibria. In fact, we will show a stronger convergence result than the one in Theorem \ref{thm: unq}. Note that the convergence of the value function then becomes an immediate consequence.
\begin{theorem}\label{thm: ceSDE cvg}
    Let Assumptions \ref{assum:exists}, \ref{assum:NPG}, and \ref{assum:PC} hold. Consider $(X^{i, N}, Y^{i, N}, Z^{i, j, N}, Z^{i,0,N})$ and $\boldsymbol{\alpha}^N$ as the solution to \eqref{eq:N-FBSDE} and for each $i$, let $(X^{i}, Y^i, Z^i, Z^{i,0})$ solve the FBSDE \eqref{eq: afn ICMFBSDE} with $W$ and $\xi$ replaced by $W^i$ and $\xi^i$, and put $\alpha^i_t:= \hat{\alpha}_t(X_t^i, m_t, Y_t^i, \Bar{Z}_t^i)$.\par
    The processes $(X^{i}, Y^i, Z^i, Z^{i,0})$ are $\F^0$-conditional copies of $(X, Y, Z, Z^0)$, the solution of \eqref{eq: afn ICMFBSDE} with Brownian motion $W$, and, for small enough $\beta$, there is a constant $C$ independent of $\beta$, such that for a potentially larger $N_0$, for any $N \geq N_0$ and each $i$,
    $$\Vert \alpha^{i, N} - \alpha^i \Vert_\beta^2 \leq \frac{C}{\beta N}, \quad \Vert X^{i, N} - X^i \Vert_\beta^2 \leq \frac{C}{\beta N}.$$
\end{theorem}
\begin{proof}
    We introduce the processes $(\Delta X^{i}, \Delta Y^i, \Delta Z^i, \Delta Z^{i,0}) := (X^{i,N} - X^i, Y^{i,N} - Y^i, Z^{i,i,N} - Z^i, Z^{i,0,N} - Z^{i,0}) $ and $\Delta \alpha^i := \alpha^{i,N} - \alpha^i$. Let $\widetilde m^N_t:= \frac1N\sum_{j=1}^N\delta_{X^j_t}$ be the empirical measure of the conditionally independent random variables $X^1_t,\dots, X^N_t$ and introduce the terms
    \begin{equation*}
        E^{N,i,x}_t: =D_xL_t(X^{i}_t, \alpha^{i}_t, m_t) - D_xL_t(X^{i}_t, \alpha^{i}_t, \widetilde m^N_t)\mbox{ and } E^{N,i,a}_t := D_aL_t(X^{i}_t, \alpha^{i}_t, m_t) - D_aL_t(X^{i}_t, \alpha^{i}_t, \widetilde m^N_t).
    \end{equation*}
    Following the same calculation as in the previous proof, for $N\geq N_0 \geq \frac{2\ell_m(7\ell_\Theta + 1)}{C_L}$ and $\vert \beta \vert \leq \frac{C_L}{4\ell_\Theta}$, we have
    $$\frac{C_L}{4} \sum_{i = 1}^N \Vert \Delta \alpha^i \Vert_\beta^2 \leq \frac{3}{C_L}\sum_{i=1}^N\Vert E^{N, i, a}\Vert_\beta^2 + \ell_\Theta\bigg(\Vert E^{N, i, x}\Vert_\beta^2 + \frac{1}{N^2}\Vert D_mL_\cdot(X^i_\cdot, \alpha^i_\cdot, \tilde{m}^N_\cdot, X^i_\cdot)\Vert_\beta^2\bigg).$$
    By Theorem \ref{thm: IH FBSDE E} and because of Assumption \ref{assum:NPG}, we know $D_mL_\cdot(X^i_\cdot, \alpha^i_\cdot, \tilde{m}^N_\cdot, X^i_\cdot) \in \mathbb{V}^2(\Omega, \mathbb{R}^n)$, and that $\beta\Vert D_mL_\cdot(X^i_\cdot, \alpha^i_\cdot, \tilde{m}^N_\cdot, X^i_\cdot)\Vert_\beta^2$ is bounded in $N$ and $\beta$. It thus only remains to discuss the other two error terms. Define $\tilde{m}^{N, -i}_t = \frac{1}{N-1}\sum_{j \neq i}^N \delta_{X^j_t}$. Then,
    $$\mathbb{E}[\Vert E^{N, i, x}_t - (D_xL_t(X^i_t, \alpha^i_t, m_t) - D_xL_t(X^i_t, \alpha^i_t, \tilde{m}^{N, -i}_t))\Vert^2] \leq \ell_L^2 \mathbb{E}[\mathcal{W}_2(\tilde{m}^N_t, \tilde{m}^{N, -i}_t)^2] \leq \frac{2\ell_L^2}{N}\mathbb{E}[\Vert X^i_t\Vert^2].$$
    Additionally, as $(X^i_t, \alpha^i_t)$ and $\tilde{m}^{N, -i}$ are conditionally independent, we can apply Lemma \ref{lem: empcnv} to see that $\mathbb{E}[\Vert D_xL_t(X^i_t, \alpha^i_t, m_t) - D_xL_t(X^i_t, \alpha^i_t, \tilde{m}^{N, -i}_t) \Vert^2] \leq \frac{2\ell_\delta^2}{N-1}\mathbb{E}[\Vert X^i_t\Vert^2]$. The term $E^{N, i, a}$ is considered the same way. Recall by Theorem \ref{thm: IH FBSDE E} that $X \in V^2(\Omega, \mathbb{R}^n)$. Finally, after summing these bounds, we can find a constant $C$ such that
    $$C_L\Vert \Delta \boldsymbol{\alpha}^N\Vert_{\beta, T}^2 \leq \frac{C}{\beta}.$$
    To conclude the proof, note that for any $1 \leq i, j \leq N$, we have $\Vert \Delta \alpha^i \Vert_\beta = \Vert \Delta \alpha^j \Vert_\beta$. Indeed, following a similar argument as in \cite[Lemma 3.12]{TangpiJackson}, $\hat{\boldsymbol{\alpha}}^N$ needs to be symmetric over all players due to uniqueness of solutions for \eqref{eq:N-FBSDE}.
\end{proof}
Let us state here an improved version of \cite[Lemma 9]{TangpiJackson} that we used in the previous proof. The result is also similar in spirit to \cite[Theorem 2.11]{Chassagneux22} and \cite[Lemma 5.10]{Delarue19}, but requires weaker smoothness assumptions, i.e.\ we do not require twice differentiability.
\begin{lemma}\label{lem: empcnv}
    Consider a function $\Phi: \mathcal{P}_2(\mathbb{R}^{d_1}) \rightarrow \mathbb{R}^{d_2}$ that admits a linear derivative $\delta_m \Phi$ that is $\ell_\Phi$-Lipschitz in both variables. Given any $m \in \mathcal{P}_2(\mathbb{R}^{d_1})$, on a common probability space, let $(\xi^i)_{1 \leq i\leq N}$ be i.i.d.\ with law $m$ and denote $m^N_\xi = \frac{1}{N} \sum_{i = 1}^N \delta_{\xi^i}$. Then,
    $$\mathbb{E}[\Vert \Phi(m^N_\xi) - \Phi(m)\Vert^2] \leq \frac{2\ell_\Phi^2}{N}\int \Vert y \Vert^2 m(dy).$$
\end{lemma}
\begin{proof}
    Let us first write $\mathbb{E}[\Vert \Phi(m^N_\xi) - \Phi(m)\Vert^2] = \mathbb{E}[\Vert \Phi(m^N_\xi) - \mathbb{E}[\Phi(m^N_\xi)]\Vert^2] + \Vert \mathbb{E}[\Phi(m^N_\xi)] - \Phi(m)\Vert^2$. For the first term, by \cite[Theorem 3.1]{Boucheron}, with $\tilde{\xi}$ being the same as $\xi$ but with $\xi^1$ replaced by an independent copy $\tilde{\xi}^1$, we have 
    \begin{eqnarray*}
        &&\mathbb{E}[\Vert \Phi(m^N_\xi) - \mathbb{E}[\Phi(m^N_\xi)]\Vert^2] \leq \frac{N}{2}\mathbb{E}[\Vert \Phi(m^N_\xi) - \Phi(m^N_{\tilde{\xi}})\Vert^2] \\
        &=&\frac{N}{2}\mathbb{E}\bigg[\Vert \frac{1}{N}\int_0^1 \delta_m \Phi (\lambda m^N_\xi +(1-\lambda) m^N_{\tilde{\xi}},\xi^1) - \delta_m \Phi (\lambda m^N_\xi +(1-\lambda) m^N_{\tilde{\xi}},\tilde{\xi}^1) d\lambda \Vert^2\bigg]\\
        &\leq&\frac{\ell_\Phi^2}{N}\int \Vert y \Vert^2 m(dy) .
    \end{eqnarray*}
    For the second term, we have
    \begin{eqnarray*}
        &&\Vert \mathbb{E}[\Phi(m^N_\xi)] - \Phi(m)\Vert^2 \\
        &=& \bigg\Vert \mathbb{E}\bigg[\int_0^1 \frac{1}{N} \sum_{i = 1}^N \delta_m\Phi(\lambda m^N_\xi + (1-\lambda)m, \xi^i) - \int \delta_m \Phi(\lambda m^N_\xi + (1-\lambda)m, y)m(dy)d\lambda\bigg] \bigg\Vert^2\\
        &\leq& \mathbb{E}\bigg[\int_0^1 \Vert \delta_m \Phi(\lambda m^N_\xi + (1-\lambda)m, \xi^1) - \delta_m\Phi(\lambda m^N_{\tilde{\xi}} + (1-\lambda)m, \xi^1)\Vert d\lambda\bigg]^2 \\
        &\leq& \frac{\ell_\Phi^2}{2} \mathbb{E}[\mathcal{W}_2(m^N_\xi, m^N_{\tilde{\xi}})^2]\leq\frac{\ell_\Phi^2}{N}\int \Vert y\Vert^2m(dy).
    \end{eqnarray*}
\end{proof}

\section{Uniqueness results for ergodic equilibria}\label{sec: unq}
In the previous section, we have characterized the behavior of canonical mean field and Nash equilibria. In the ergodic setting, the canonical equilibria are not the unique equilibria, but can still characterize the fundamental behavior of general equilibria, leading to some weak notion of uniqueness.
\subsection{Weak uniqueness for  mean field equilibria}\label{sec: unq MFG}
Let us prove the remaining part of Theorem \ref{thm: ce}.
\begin{proof}[Proof of Theorem \ref{thm: ce} (ii)]
    First, note that by Theorem \ref{thm:nsc smp},
    $$\limsup_{T\rightarrow\infty}\frac{1}{T}\mathbb{E}\bigg[\int(\hat{\alpha}_s - \alpha_s)^\top D_ah_s(X_s, \alpha_s, m_s, Y_s, \Bar{Z}_s)ds\bigg] \geq 0$$
    where $(Y, \Bar{Z}) \in \mathbb{S}^2(\Omega, \mathbb{R}^n) \times \mathbb{V}^2(\Omega, \mathbb{R}^{n \times 2d})$ is the unique solution of
    $$Y_t = Y_T + \int_t^T D_xh_s(X_s, \alpha_s, m_s, Y_s, \Bar{Z}_s)ds - \int_t^T \Bar{Z}_s d\Bar{W}_s.$$
    By a similar calculation as in the proof of Lemma \ref{lem: IH alph estm}, we have that for any $T\geq 0$,
    $$C_L \mathbb{E}\bigg[\int_0^T \Vert \hat{\alpha}_s - \alpha_s\Vert^2 ds\bigg] \leq -\mathbb{E}\bigg[\int_0^T(\hat{\alpha}_s-\alpha_s)^\top D_ah_s(X_s, \alpha_s, m_s, Y_s, \Bar{Z}_s)ds+(\hat{X}_T - X_T)(\hat{Y}_T - Y_T)\bigg]$$
    showing $\liminf_{T\rightarrow \infty} \frac{1}{T}\mathbb{E}[\int_0^T \Vert \hat{\alpha}_s - \alpha_s \Vert^2 ds] = 0$. The bound for the states follows from Corollary \ref{cor: tht estm}.
    
\end{proof}

Let us further demonstrate that it is not possible to strengthen this uniqueness result in general.
\begin{example}\label{exp: mf NU}
    Consider the game with $n=1$, $A = \mathbb{R}$, $B^0 = \Sigma^1 = \Sigma^2 = \Sigma^{0, 0}= \Sigma^{0, 1} = \Sigma^{0, 2} =0$, $B^1 = 1$, $B^2 = -1$, $\Sigma^0 = 1$, and $L_t(x, a, m) = \frac{a^2}{2} + \int y m(dy)$. Our assumptions are clearly satisfied. It is easy to check that the canonical mean field equilibrium is given by $\hat{\alpha} = 0$. Alternatively, for any $a \in [-1, 0)$, we can also consider the control $\alpha_t = \sum_{k \geq 0}\mathbf{1}_{[2^{k + 1}-2, 2^{k + 1}-2 + 2^k)}a$ which alternates between $0$ and $a$ on time intervals of lengths that grow arbitrarily large. On each of these intervals, $\int y m_t(dy)$ approaches either $0$ or $a$ exponentially fast. Note that $\frac{a^2}{2} + a < 0$. One can thus see that $J(m, \alpha) = 0$, and that $\alpha$ minimizes $J(m, \cdot)$. Therefore, $(m, \alpha)$ is also a mean field equilibrium, but we actually have $\limsup_{T\rightarrow\infty} \frac{1}{T}\mathbb{E}[\int_0^T \Vert \hat{\alpha}_s - \alpha_s \Vert^2 ds] = a^2 > 0$.
\end{example}

Although we have chosen this example to be set in a very simple setting, it still demonstrates how the behavior of general equilibria can differ from the canonical one. Indeed, also in a general framework, general mean field equilibria can deviate from the canonical one arbitrarily often on arbitrarily long time intervals by choosing a control that directs the state into a state with lower cost. For instance, it can deviate to the optimal state of the corresponding central planner problem, in which $m$ is not held fixed but follows the dynamics of the controlled state. Although on these intervals, the control is not optimal in the sense of the mean field game, this suboptimality is not captured in the cost due to the $\limsup$.

\subsection{Weak uniqueness for Nash equilibria}\label{sec: unq NPG}
We now finish the proof of Theorem \ref{thm: unq} and thus also Theorem \ref{thm: gnr NE cnv}. Let us first point out the main difficulty that arises compared to the finite horizon case, as e.g.\ in \cite{TangpiJackson}. In the finite horizon case, following \cite[Lemma 7]{TangpiJackson}, Nash equilibria are unique for sufficiently large $N$. This is proven by relying on displacement monotonicity using similar estimates as in the proof of uniqueness of canonical equilibria in Theorem \ref{thm: exst NE}. Now, for general Nash equilibria $\boldsymbol{\alpha}_N^N$, considering the adjoint processes
\begin{eqnarray*}
    Y^{i,N}_t &=& Y^{i, N}_T + \int_t^T D_xh_s(X^{i,N}_s,\alpha^{i,N}_s, m^N_s, Y^{i,N}_s,Z^{i,i,N}_s, Z^{i,0,N}_s )\\ 
           &+& \frac1ND_mL_s(X^{i,N}_s,\alpha^{i,N}_s, m^N_s, X^{i,N}_s)ds 
         - \sum_{j=1}^N\int_t^T Z^{i,j,N}_sdW^j_s - \int_t^T Z^{i,0,N}_sdW_s^0,
\end{eqnarray*}
the necessary condition of the ergodic maximum principle in Theorem \ref{thm:nsc smp} cannot guarantee $\alpha^{i, N}_t = \hat{\alpha}_t(X^{i, N}_t, m^N_t, Y^{i, N}_t, Z^{i, i, N}_t, Z^{i, 0, N}_t)$, but only
$$\limsup_{T \rightarrow \infty} \frac{1}{T} \mathbb{E}\bigg[\int_0^T (\beta_s -\alpha^{i, N}_s)^\top D_ah_s(X^{i, N}_s,\alpha^{i, N}_s,Y^{i, N}_s,Z^{i, i, N}_s,Z^{i, 0, N}_s)ds \bigg]\geq 0$$
for any $\beta \in \mathcal{A}_N$. Notably, considering another $\bar{\boldsymbol{\alpha}} \in \mathcal{A}_N^N$, we generally cannot infer
\begin{equation}\label{eq: dm sum estm}
    \limsup_{T \rightarrow \infty} \sum_{i=1}^N \frac{1}{T} \mathbb{E}\bigg[\int_0^T (\bar{\alpha}^{i, N}_s -\alpha^{i, N}_s)^\top D_ah_s(X^{i, N}_s,\alpha^{i, N}_s,Y^{i, N}_s,Z^{i, i, N}_s,Z^{i, 0, N}_s)ds \bigg]\geq 0
\end{equation}
anymore, preventing us from applying the previous approach. Intuitively, this is because to be optimal for the ergodic costs, optimal controls in general do not need to behave optimally at all times, but can deviate over arbitrarily large periods of time as long as the optimal behavior is attained sufficiently often. This substantially complicates the analysis of games, since a priori, these periods of optimal behavior do not need to overlap. Thus, the main step of the proof is to find periods of time in which all players need to simultaneously play at least approximately optimally.
\begin{proof}[Proof of Theorem \ref{thm: unq} (ii)]
    Let $\boldsymbol{\alpha}^N$ be any Nash equilibrium, not necessarily equal to the canonical Nash equilibrium $\hat{\boldsymbol{\alpha}}^N$, and we consider the adjoint processes $(Y^{i, N}, Z^{i, i, N}, Z^{i, 0, N})$ as above. As we have described, it is difficult to work with $\alpha^{i, N}$ directly since the necessary condition of the ergodic maximum principle is not strong enough. For $1 \leq i \leq N$, let us therefore construct another auxiliary control. Keeping all other controls fixed, consider only for player $i$, for large enough $N$, the solution $(\tilde{X}^{i, N}, \tilde{Y}^{i, N}, \tilde{Z}^{i, j, N}, \tilde{Z}^{i,0, N})$ of the FBSDE
    \begin{equation*}
        \begin{cases}
            \tilde{X}^{i,N}_t = \xi^i + \int_0^t (B^0_s + B^1_s \tilde{\alpha}^{i, N}_s + B^2_s \tilde{X}^{i,N}_s) ds + \int_0^t (\Bar{\Sigma}^0_s + \Bar{\Sigma}^1_s\tilde{\alpha}^{i, N}_s + \Bar{\Sigma}^2_s \tilde{X}^{i,N}_s) d\Bar{W}^i_s\\ 
            \tilde{Y}^{i,N}_t = \tilde{Y}^{i, N}_T + \int_t^T D_xh_s(\tilde{X}^{i,N}_s,\tilde{\alpha}^{i,N}_s, \tilde{m}^{i, N}_s, \tilde{Y}^{i,N}_s,\tilde{Z}^{i,i,N}_s, \tilde{Z}^{i,0,N}_s )\\
            + \frac1ND_mL_s(\tilde{X}^{i,N}_s,\tilde{\alpha}^{i,N}_s, \tilde{m}^{i, N}_s, \tilde{X}^{i,N}_s)ds- \sum_{j=1}^N\int_t^T \tilde{Z}^{i,j,N}_sdW^j_s - \int_t^T \tilde{Z}^{i,0,N}_sdW_s^0\\
             \tilde{\alpha}^{i, N}_t = \hat{\alpha}_t( \tilde{X}^{i, N}_t, \tilde{m}^{i, N}_t, \tilde{Y}^{i, N}_t, \tilde{Z}^{i, i, N}_t, \tilde{Z}^{i,0, N}_t), \tilde{m}^{i, N}_t = \frac{1}{N} (\delta_{\tilde{X}^{i, N}_t} +\sum_{j \neq i} \delta_{X^{j, N}_t}),
        \end{cases}
    \end{equation*}
    which is uniquely solvable by adapting the argument of Theorem \ref{thm: exst NE}. Since $\boldsymbol{\alpha}^N$ was taken to be a Nash equilibrium, $J^{i, N}(\boldsymbol{\alpha}^N) \leq J^{i, N}(\boldsymbol{\alpha}^{-i, N}, \tilde{\alpha}^{i, N})$, but by Lemma \ref{lem: NP opt}, we actually have $J^{i, N}(\boldsymbol{\alpha}^N) = J^{i, N}(\boldsymbol{\alpha}^{-i, N}, \tilde{\alpha}^{i, N})$. In particular, given $\boldsymbol{\alpha}^{-i, N}$, we see that $\tilde{\alpha}^{i, N}$ is another optimal control for player $i$, although note that $(\boldsymbol{\alpha}^{-i, N}, \tilde{\alpha}^{i, N})$ is not necessarily another Nash equilibrium. Still, $\tilde{\alpha}^{i, N}$ is a useful control to consider. As we argue below, when $\frac{1}{T}\mathbb{E}[\int_0^T L_s(X_s, \tilde{\alpha}^{i, N}_s, \tilde{m}^{i, N}_s) ds]$ is close to $J^{i, N}(\boldsymbol{\alpha}^N)$, the controls of the other players need to be approximately optimal, allowing us to show an approximate version of \eqref{eq: dm sum estm}.\par
    Consider any $j \neq i$. To compare the controls of two players, we need a way to compare them subject to the same underlying noise. Accordingly, let us define the transposition of noise
    \begin{eqnarray*}
        \tau^{j, N, i}: \Omega^N \rightarrow \Omega^N&,& (\xi^1, \dots, \xi^i, \dots, \xi^j, \dots, \xi^N, W^0, W^1, \dots, W^i, \dots, W^j, \dots, W^N)\\
        &\mapsto&(\xi^1, \dots, \xi^j, \dots, \xi^i, \dots, \xi^N, W^0, W^1, \dots, W^j, \dots, W^i, \dots, W^N).
    \end{eqnarray*}
    Recall that the control $\alpha^{j, N}$ can, for each time $t\geq 0$, also be considered as a map of the form
    \begin{eqnarray*}
        &&(\xi^1, \dots, \xi^i, \dots, \xi^j, \dots, \xi^N, W^0, W^1, \dots, W^i, \dots, W^j, \dots, W^N)\\
        &\mapsto&\alpha^{j, N}_t(\xi^1, \dots, \xi^i, \dots, \xi^j, \dots, \xi^N, W^0_{\vert [0, t]}, W^1_{\vert [0, t]}, \dots, W^i_{\vert [0, t]}, \dots, W^j_{\vert [0, t]}, \dots, W^N_{\vert [0, t]}).
    \end{eqnarray*}
    Let us thus define $\alpha^{j, N, i} := \alpha^{j, N} \circ \tau^{j, N, i}$. We can understand $\alpha^{j, N, i}$ as the control $\alpha^{j, N}$, but applied by player $i$ instead of player $j$. Writing $X^{j, N, i}$ for the state of player $i$ under the control $\alpha^{j, N, i}$, we see that $X^{j, N, i} = X^{j, N} \circ \tau^{j, N, i}$. We will write  $m^{j, N, i}_t$ for the empirical measure of $(X^{1, N}_t, \dots, X^{j, N, i}_t, \dots, X^{j, N}_t, \dots, X^{N, N}_t)
    $.\par
    Let us also consider $\tilde{\alpha}^{i, N, j} := \tilde{\alpha}^{i, N} \circ \tau^{j, N, i}$ for when player $j$ plays the control $\tilde{\alpha}^{i, N}$. Note that although $\tilde{\alpha}^{i, N}$ is optimal for player $i$, since player $j$ faces a different empirical measure in the optimization problem, $\tilde{\alpha}^{i, N, j}$ does not need to be optimal for player $j$, i.e.\ in general, we do not have $J^{j, N}(\boldsymbol{\alpha}^{-i, N}, \tilde{\alpha}^{i, N, j}) = J^{j, N}(\boldsymbol{\alpha}^N)$. However, when player $i$ plays control $\alpha^{j, N, i}$ instead, player $j$ will face the same optimization problem that player $i$ formerly faced. In particular, in this case, both $\alpha^{i, N, j}$ as well as $\tilde{\alpha}^{i, N, j}$ are optimal for player $j$. That is, if we write $\boldsymbol{\alpha}^{j, N, i} = (\boldsymbol{\alpha}^{-i, N}, \alpha^{j, N, i})$, we have $J^{j, N}((\boldsymbol{\alpha}^{i, N, j})^{-j, N}, \alpha^{i, N, j}) = J^{j, N}((\boldsymbol{\alpha}^{i, N, j})^{-j, N}, \tilde{\alpha}^{i, N, j}) = \inf_{\beta \in \mathcal{A}_N}J^{j, N}((\boldsymbol{\alpha}^{i, N, j})^{-j, N}, \beta)$. Additionally, $\tilde{\alpha}^{i, N, j}$ is not only optimal, but writing $\tilde{m}^{i, N, j}_t = \frac{1}{N}(\delta_{\tilde{X}^{i, N, j}_t} + \delta_{X^{j, N, i}_t} + \sum_{l\neq i, j} \delta_{X^{l, N}_t}) = \tilde{m}^{i, N}_t \circ \tau^{j, N, i}$, we see that $\tilde{\alpha}^{i, N, j}$ solves the FBSDE
    \begin{equation*}
        \begin{cases}
            \tilde{X}^{i,N,j}_t = \xi^j + \int_0^t (B^0_s + B^1_s \tilde{\alpha}^{i, N, j}_s + B^2_s \tilde{X}^{i,N,j}_s) ds + \int_0^t (\Bar{\Sigma}^0_s + \Bar{\Sigma}^1_s\tilde{\alpha}^{i, N, j}_s + \Bar{\Sigma}^2_s \tilde{X}^{i,N,j}_s) d\Bar{W}^j_s\\ 
            \tilde{Y}^{i,N,j}_t = \tilde{Y}^{i, N, j}_T + \int_t^T D_xh_s(\tilde{X}^{i,N,j}_s,\tilde{\alpha}^{i,N,j}_s, \tilde{m}^{i, N,j}_s, \tilde{Y}^{i,N,j}_s,\tilde{Z}^{i,j,N,j}_s, \tilde{Z}^{i,0,N,j}_s )\\
            + \frac1ND_mL_s(\tilde{X}^{i,N,j}_s,\tilde{\alpha}^{i,N,j}_s, \tilde{m}^{i, N,j}_s, \tilde{X}^{i,N,j}_s)ds- \sum_{l=1}^N\int_t^T \tilde{Z}^{i,l,N,j}_sdW^l_s - \int_t^T \tilde{Z}^{i,0,N,j}_sdW_s^0.\\
            \tilde{\alpha}^{i, N, j}_t = \hat{\alpha}_t( \tilde{X}^{i, N, j}_t, \tilde{m}^{i, N, j}_t, \tilde{Y}^{i, N, j}_t, \tilde{Z}^{i, j, N, j}_t, \tilde{Z}^{i, 0, N, j}_t)
        \end{cases}
    \end{equation*}
    since, by construction, we have $(\tilde{X}^{i, N, j}_t, \tilde{Y}^{i, N, j}_t, \tilde{Z}^{i, l, N, j}_t) = (\tilde{X}^{i, N}_t, \tilde{Y}^{i, N}_t, \tilde{Z}^{i, \pi^{i, j}(l), N}_t) \circ \tau^{j, N, i}$ with $\pi^{i, j}:\lbrace 1, \dots, N \rbrace \rightarrow \lbrace 1, \dots, N \rbrace$ denoting the permutation swapping only $i$ and $j$.\par    
    Now, for sufficiently large $N$, consider the canonical Nash equilibrium $\hat{\boldsymbol{\alpha}}^N$, i.e.\ the unique $\hat{\boldsymbol{\alpha}}^N$ that solves \eqref{eq:N-FBSDE}. We can again consider $\hat{\alpha}^{j, N, i} := \hat{\alpha}^{j, N} \circ \tau^{j, N, i}$ as the control $\hat{\alpha}^{j, N}$, but applied by player $i$. However arguing similarly to \cite[Lemma 8]{TangpiJackson}, we actually have $\hat{\alpha}^{j, N, i} = \hat{\alpha}^{i, N}$ by the previously proven symmetry of the $\hat{\alpha}^{i, N}$ relying on uniqueness of solutions of \eqref{eq:N-FBSDE}.\par
    Using displacement monotonicity, like in \eqref{eq: dm estm}, we have
    \begin{eqnarray*}
        &&\sum_{j = 1}^N \mathbb{E}\bigg[\int_0^T \Big(C_L - \frac{\ell_m(7\ell_\Theta + 1)}{2N}\Big) \Vert \hat{\alpha}^{j, N}_s - \alpha^{j, N}_s \Vert^2ds + (\hat{X}^{j, N}_T - X^{j, N}_T)(\hat{Y}^{j, N}_T - Y^{j, N}_T)\bigg]\\
        &\leq& \sum_{j = 1}^N \mathbb{E}\bigg[\int_0^T (\alpha^{j, N}_s - \hat{\alpha}^{j, N}_s)^\top D_ah_s(X^{j, N}_s, \alpha^{j, N}_s, m^N_s, Y^{j, N}_s, Z^{j, j, N}_s, Z^{j, 0, N}_s)ds\bigg]\\
        &\leq& \sum_{j = 1}^N\mathbb{E}\bigg[\int_0^T(\alpha^{j, N}_s - \hat{\alpha}^{j, N}_s)^\top D_ah_s(\tilde{X}^{i, N, j}_s, \tilde{\alpha}^{i, N, j}_s, \tilde{m}^{i, N, j}_s, \tilde{Y}^{i, N, j}_s, \tilde{Z}^{i, j, N, j}_s, \tilde{Z}^{i, 0, N, j}_s)\\
        &+&(\alpha^{j, N}_s - \hat{\alpha}^{j, N}_s)^\top \Big(D_ah_s(X^{j, N}_s, \alpha^{j, N}_s, m^N_s, Y^{j, N}_s, Z^{j, j, N}_s, Z^{j,0,N}_s) \\
        &-& D_ah_s(\tilde{X}^{i, N, j}_s, \tilde{\alpha}^{i, N, j}_s, \tilde{m}^{i, N, j}_s, \tilde{Y}^{i, N, j}_s, Z^{i, j, N, j}_s, Z^{i,0,N, j}_s)\Big)ds\bigg].
    \end{eqnarray*}
    Since $\tilde{\alpha}^{i, N, j}_t = \hat{\alpha}_t( \tilde{X}^{i, N, j}_t, \tilde{m}^{i, N, j}_t, \tilde{Y}^{i, N, j}_t, \tilde{Z}^{i, j, N, j}_t, \tilde{Z}^{i, 0, N, j}_t)$ and thus
    $$\sum_{j = 1}^N\mathbb{E}\bigg[\int_0^T(\hat{\alpha}^{j, N}_s - \tilde{\alpha}^{i, N, j}_s)^\top D_ah_s(\tilde{X}^{i, N, j}_s, \tilde{\alpha}^{i, N, j}_s, \tilde{m}^{i, N, j}_s, \tilde{Y}^{i, N, j}_s, \tilde{Z}^{i, j, N, j}_s, \tilde{Z}^{i, 0, N, j}_s)ds\bigg] \geq 0,$$
    by Lemma \ref{lem: NP opt},
    \begin{eqnarray*}
        &&\sum_{j = 1}^N\mathbb{E}\bigg[\int_0^T(\alpha^{j, N}_s - \hat{\alpha}^{j, N}_s)^\top D_ah_s(\tilde{X}^{i, N, j}_s, \tilde{\alpha}^{i, N, j}_s, \tilde{m}^{i, N, j}_s, \tilde{Y}^{i, N, j}_s, \tilde{Z}^{i, j, N, j}_s, \tilde{Z}^{i, 0, N, j}_s)ds\bigg]\\
        &\leq&\sum_{j = 1}^N\mathbb{E}\bigg[\int_0^T(\alpha^{j, N}_s - \tilde{\alpha}^{i, N, j}_s)^\top D_ah_s(\tilde{X}^{i, N, j}_s, \tilde{\alpha}^{i, N, j}_s, \tilde{m}^{i, N, j}_s, \tilde{Y}^{i, N, j}_s, \tilde{Z}^{i, j, N, j}_s, \tilde{Z}^{i, 0, N, j}_s)ds\bigg]\\
        &\leq&\sum_{j = 1}^N\mathbb{E}\bigg[\int_0^TL_s(X^{j, N}_s, \alpha^{j, N}_s, m^{j, N, i}_s) - L_s(\tilde{X}^{i, N, j}_s, \tilde{\alpha}^{i, N, j}_s, \tilde{m}^{i, N, j}_s)ds + (X^{j, N}_T - \tilde{X}^{i, N, j}_T)\tilde{Y}^{i, N, j}_T\bigg].
    \end{eqnarray*}
    Further, by Corollary \ref{cor: tht estm} and again Lemma \ref{lem: NP opt}, for some constant $C_h > 0$ independent of $N$,
    \begin{eqnarray*}
        &&\sum_{j = 1}^N \mathbb{E}\bigg[\int_0^T (\alpha^{j, N}_s - \hat{\alpha}^{j, N}_s)^\top \Big(D_ah_s(X^{j, N}_s, \alpha^{j, N}_s, m^N_s, Y^{j, N}_s, Z^{j, j, N}_s, Z^{j,0,N}_s) \\
        &-& D_ah_s(\tilde{X}^{i, N, j}_s, \tilde{\alpha}^{i, N, j}_s, \tilde{m}^{i, N, j}_s, \tilde{Y}^{i, N, j}_s, Z^{i, j, N, j}_s, Z^{i,0,N, j}_s)\Big)ds\bigg]\\
        &\leq& \sum_{j = 1}^N \mathbb{E}\bigg[\int_0^T \frac{3}{C_L}\Big\lbrace\ell_L^2(\Vert X^{j, N}_s - \tilde{X}^{i, N, j}_s\Vert^2 + \Vert \alpha^{j, N}_s - \tilde{\alpha}^{i, N, j}_s\Vert^2 + \mathcal{W}_2(m^N_s, \tilde{m}^{i, N, j}_s)^2) \\
        &+& M^2(\Vert Y^{j, N}_s - \tilde{Y}^{i, N, j}_s \Vert^2 + \Vert Z^{j, j, N}_s - \tilde{Z}^{i, j, N, j}_s \Vert^2 + \Vert Z^{j,0,N}_s - \tilde{Z}^{i, 0, N, j}_s \Vert^2)\Big\rbrace+ \frac{C_L}{2} \Vert \hat{\alpha}^{j, N}_s - \alpha^{j, N}_s \Vert^2 ds\bigg]\\
        &\leq& \sum_{j = 1}^N \mathbb{E}\bigg[\int_0^T C_h \Vert \alpha^{j, N}_s - \tilde{\alpha}^{i, N, j}_s \Vert^2 +\frac{C_h}{N} \Vert \alpha^{i, N}_s - \alpha^{j, N, i}_s \Vert^2 + \frac{C_L}{2} \Vert \hat{\alpha}^{j, N}_s - \alpha^{j, N}_s \Vert^2ds\\
        &+&C_h \Vert Y^{j, N}_T - \tilde{Y}^{i, N, j}_T \Vert^2\bigg]\\
        &\leq&\sum_{j = 1}^N \mathbb{E}\bigg[ \int_0^T \frac{8C_h}{C_L}\Big(L_s(X^{j, N}_s, \alpha^{j, N}_s, m^{j, N, i}_s) - L_s(\tilde{X}^{i, N, j}_s, \tilde{\alpha}^{i, N, j}_s, \tilde{m}^{i, N, j}_s)\Big) + \frac{C_L}{2}\Vert \hat{\alpha}^{j, N}_s - \alpha^{j, N}_s \Vert^2ds\\
        &+& C_h \Vert Y^{j, N}_T - \tilde{Y}^{i, N, j}_T \Vert^2 + \frac{8C_h}{C_L}(X^{j, N}_T - \tilde{X}^{i, N, j}_T)\tilde{Y}^{i, N, j}_T\bigg].
    \end{eqnarray*}
    Together, for $N\geq \frac{2l_m(7\ell_\Theta + 1)}{C_L}$, this shows
    \begin{eqnarray}\label{eq: hat prlm estm}
        &&\sum_{j = 1}^N \mathbb{E}\bigg[\int_0^T \frac{C_L}{4} \Vert \hat{\alpha}^{j, N}_s - \alpha^{j, N}_s \Vert^2ds\bigg] \leq \sum_{j = 1}^N \mathbb{E}\bigg[\int_0^T \Big(\frac{C_L}{2} - \frac{\ell_m(7\ell_\Theta + 1)}{2N}\Big) \Vert \hat{\alpha}^{j, N}_s - \alpha^{j, N}_s \Vert^2ds\bigg]\nonumber\\
        &\leq& \sum_{j = 1}^N \mathbb{E}\bigg[\int_0^T \Big(1 + \frac{8C_h}{C_L}\Big)(L_s(X^{j, N}_s, \alpha^{j, N}_s, m^{j, N, i}_s) - L_s(\tilde{X}^{i, N, j}_s, \tilde{\alpha}^{i, N, j}_s, \tilde{m}^{i, N, j}_s))ds\\
        &+&C_h \Vert Y^{j, N}_T - \tilde{Y}^{i, N, j}_T \Vert^2  + \Big(1 + \frac{8C_h}{C_L}\Big)(X^{j, N}_T - \tilde{X}^{i, N, j}_T)\tilde{Y}^{i, N, j}_T -(\hat{X}^{j, N}_T - X^{j, N}_T)(\hat{Y}^{j, N}_T - Y^{j, N}_T)\bigg].\nonumber
    \end{eqnarray}
    Since the underlying noise is symmetric in all players, i.e.\ $\mathbb{P}^N \circ (\tau^{j, N, i})^{-1} = \mathbb{P}^N$, we have
    \begin{equation}\label{eq: sym tld}
        \mathbb{E}\bigg[\int_0^T \Vert \alpha^{j,N}_s - \tilde{\alpha}^{i, N, j}_s \Vert^2 ds\bigg] = \mathbb{E}\bigg[\int_0^T \Vert \alpha^{j, N, i}_s - \tilde{\alpha}^{i, N}_s\Vert^2 ds \circ \tau^{j, N, i}\bigg] =\mathbb{E}\bigg[\int_0^T \Vert \alpha^{j, N, i}_s - \tilde{\alpha}^{i, N}_s\Vert^2 ds\bigg],
    \end{equation}
    and
    \begin{equation}\label{eq: sym hat}
        \mathbb{E}\bigg[\int_0^T \Vert \alpha^{j, N}_s - \hat{\alpha}^{j, N}_s \Vert^2 ds\bigg] = \mathbb{E}\bigg[\int_0^T \Vert \alpha^{j, N, i}_s - \hat{\alpha}^{i, N}_s\Vert^2 ds \circ \tau^{j, N, i} \bigg] = \mathbb{E}\bigg[\int_0^T \Vert \alpha^{j, N, i}_s - \hat{\alpha}^{i, N}_s\Vert^2 ds\bigg].
    \end{equation}    
    Using \eqref{eq: sym tld} and \eqref{eq: sym hat}, by Lemma \ref{lem: em estm} and again Corollary \ref{cor: tht estm} and Lemma \ref{lem: NP opt}, note that for $j \neq i$,
    \begin{eqnarray*}
        &&\mathbb{E}\bigg[\int_0^T L_s (X^{j, N}_s, \alpha^{j, N}_s, m^{j, N, i}_s) - L_s(X^{j, N}_s, \alpha^{j, N}_s, m^N_s)ds\bigg]\\
        &\leq& \frac{1}{N} \mathbb{E}\bigg[\int_0^T \Vert X^{i, N}_s - X^{j, N, i}_s\Vert \Vert D_mL_s(\hat{X}^{j, N}_s, \hat{\alpha}^{j, N}_s , \hat{m}^N_s , \hat{X}^{i, N}_s)\Vert + \ell_m \Vert X^{i, N}_s - X^{j, N, i}_s\Vert^2\\
        &+&\Vert X^{i, N}_s - X^{j, N, i}_s \Vert \Vert D_mL_s(X^{j, N}_s, \alpha^{j, N}_s, m^{j, N, i}_s, X^{j, N, i}_s) - D_mL_s(\hat{X}^{j, N}_s, \hat{\alpha}^{j, N}_s, \hat{m}^N_s, \hat{X}^{i, N}_s)\Vert ds\bigg]\\
        &\leq&\frac{1}{N} \mathbb{E}\bigg[\int_0^T 2\ell_m(2\ell_\Theta + 1)\Vert \alpha^{j, N, i}_s - \hat{\alpha}^{i, N}_s \Vert^2 + \frac{\ell_m\ell_\Theta}{N}\Big(\Vert \alpha^{j, N, i}_s - \hat{\alpha}^{i, N}_s \Vert^2 + \sum_{l \neq i } \Vert \alpha^{l, N}_s - \hat{\alpha}^{l, N}_s \Vert^2\Big) \\
        &+& 2(\ell_m + 1)\ell_\Theta(\Vert \alpha^{j, N, i}_s - \tilde{\alpha}^{i, N}_s\Vert ^2 + \Vert \alpha^{i, N}_s - \tilde{\alpha}^{i, N}_s \Vert^2) + \frac{\ell_m}{2}\Vert  D_mL_s(\hat{X}^{j, N}_s, \hat{\alpha}^{j, N}_s , \hat{m}^N_s , \hat{X}^{i, N}_s) \Vert^2 ds \bigg]\\
        &\leq&\frac{1}{N} \mathbb{E}\bigg[\int_0^T 2\ell_m(2\ell_\Theta + 1)\Vert \alpha^{j, N}_s - \hat{\alpha}^{j, N}_s \Vert^2 + \frac{2\ell_m\ell_\Theta}{N}\sum_{l = 1}^N \Vert \alpha^{l, N}_s - \hat{\alpha}^{l, N}_s \Vert^2 \\
        &+&\frac{8}{C_L}(\ell_m + 1)\ell_\Theta\Big(L_s(X^{j, N}_s, \alpha^{j, N}_s, m^{j, N, i}_s) - L_s(\tilde{X}^{i, N, j}_s, \tilde{\alpha}^{i, N, j}_s, \tilde{m}^{i, N, j}_s)\Big)\\
        &+&\frac{8}{C_L}(\ell_m + 1)\ell_\Theta\Big(L_s(X^{i, N}_s, \alpha^{i, N}_s, m^N_s) - L_s(\tilde{X}^{i, N}_s, \tilde{\alpha}^{i, N}_s, \tilde{m}^{i, N}_s)\Big)\\
        &+& \frac{\ell_m}{2}\Vert  D_mL_s(\hat{X}^{j, N}_s, \hat{\alpha}^{j, N}_s , \hat{m}^N_s , \hat{X}^{i, N}_s) \Vert^2 ds \\
        &+& \frac{8}{C_L}(\ell_m + 1)\ell_\Theta\Big((X^{j, N}_T - \tilde{X}^{i, N, j}_T)\tilde{Y}^{i, N, j}_T + (X^{i, N}_T - \tilde{X}^{i, N}_T)\tilde{Y}^{i, N}_T\Big) \bigg].  
    \end{eqnarray*}
    By Theorem \ref{thm: exst NE} and Lemma \ref{lem: erg bnd}, there are $\tilde{C}_a > 0$ and $T_0 > 0$ independent of $N$ such that $\frac{1}{T}\mathbb{E}[\int_0^T \Vert  D_mL_s(\hat{X}^{j, N}_s, \hat{\alpha}^{j, N}_s , \hat{m}^N_s , \hat{X}^{i, N}_s) \Vert^2 ds] \leq \tilde{C}_a$ for $T \geq T_0$. Assuming $T \geq T_0$ from now on, we have
    \begin{eqnarray*}
        &&\bigg(1 - \frac{8(\ell_m + 1)\ell_\Theta}{C_L N}\bigg)\mathbb{E}\bigg[\int_0^T L_s(X^{j, N}_s, \alpha^{j, N}_s, m^{j, N, i}_s) - L_s(\tilde{X}^{i, N, j}_s, \tilde{\alpha}^{i, N, j}_s, \tilde{m}^{i, N, j}_s)ds \\
        &+& (X^{j, N}_T - \tilde{X}^{i, N,j}_T)\tilde{Y}^{i, N,j}_T\bigg]\\
        &\leq&\frac{\ell_m\tilde{C}_a}{2N} + \mathbb{E}\bigg[\int_0^T L_s(X^{j, N}_s, \alpha^{j, N}_s, m^N_s) - L_s(\tilde{X}^{i, N, j}_s, \tilde{\alpha}^{i, N, j}_s, \tilde{m}^{i, N, j}_s) \\
        &+&\frac{1}{N}\bigg(2\ell_m(2\ell_\Theta + 1)\Vert \alpha^{j, N}_s- \hat{\alpha}^{j, N}_s \Vert^2 + \frac{2\ell_m\ell_\Theta}{N}\sum_{l=1}^N\Vert \alpha^{l, N}_s - \hat{\alpha}^{l, N}_s\Vert^2 \\
        &+& \frac{8(\ell_m + 1)\ell_\Theta}{C_L}(L_s(X^{i, N}_s, \alpha^{i, N}_s, m^N_s)-L_s(\tilde{X}^{i, N}_s, \tilde{\alpha}^{i, N}_s, \tilde{m}^{i, N}_s))\bigg)ds \\
        &+& \frac{8(\ell_m+1)\ell_\Theta}{C_L N}(X^{i, N}_T - \tilde{X}^{i, N}_T)\tilde{Y}^{i, N}_T - (X^{j, N}_T - \tilde{X}^{i, N, j}_T)\tilde{Y}^{i, N,j}_T\bigg].
    \end{eqnarray*}
    Recall by Lemma \ref{lem: NP opt} and optimality of $\tilde{\alpha}^{i, N, j}$ that
    $$\mathbb{E}\bigg[\int_0^T L_s(X^{j, N}_s, \alpha^{j, N}_s, m^{j, N, i}_s) - L_s(\tilde{X}^{i, N, j}_s, \tilde{\alpha}^{i, N, j}_s, \tilde{m}^{i, N, j}_s)ds + (X^{j, N}_T - \tilde{X}^{i, N, j}_T)\tilde{Y}^{i, N, j}_T\bigg] \geq 0.$$
    Therefore, for $N \geq \frac{16(\ell_m + 1)\ell_\Theta}{C_L}$, we have
    \begin{eqnarray}\label{eq: L bound}
        &&\mathbb{E}\bigg[\int_0^T L_s(X^{j, N}_s, \alpha^{j, N}_s, m^{j, N, i}_s) - L_s(\tilde{X}^{i, N, j}_s, \tilde{\alpha}^{i, N, j}_s, \tilde{m}^{i, N, j}_s)ds+(X^{j, N}_T - \tilde{X}^{i, N, j}_T)\tilde{Y}^{i, N, j}_T\bigg] \notag\\
        &\leq& \frac{\ell_m \tilde{C}_a}{N}+ 2\mathbb{E}\bigg[\int_0^T L_s(X^{j, N}_s, \alpha^{j, N}_s, m^N_s) - L_s(\tilde{X}^{i, N}_s, \tilde{\alpha}^{i, N}_s, \tilde{m}^{i, N}_s)\notag\\
        &+&\frac{1}{N}\bigg(2\ell_m(2\ell_\Theta + 1)\Vert \alpha^{j, N}_s- \hat{\alpha}^{j, N}_s \Vert^2 + \frac{2\ell_m\ell_\Theta}{N}\sum_{l=1}^N\Vert \alpha^{l, N}_s - \hat{\alpha}^{l, N}_s\Vert^2 \notag\\
        &+& \frac{8(\ell_m + 1)\ell_\Theta}{C_L}(L_s(X^{i, N}_s, \alpha^{i, N}_s, m^N_s)-L_s(\tilde{X}^{i, N}_s, \tilde{\alpha}^{i, N}_s, \tilde{m}^{i, N}_s))\bigg)ds\notag \\
        &+& \frac{8(\ell_m+1)\ell_\Theta}{C_L N}(X^{i, N}_T - \tilde{X}^{i, N}_T)\tilde{Y}^{i, N}_T -(X^{j, N}_T - \tilde{X}^{i, N, j}_T)\tilde{Y}^{i, N, j}_T\bigg].
    \end{eqnarray}
    Combining this estimate with \eqref{eq: hat prlm estm}, this implies that there are constants $C, C', C''>0$ such that for sufficiently large $N$,
    \begin{eqnarray*}
        &&\sum_{j=1}^N \mathbb{E}\bigg[\int_0^T \Vert \hat{\alpha}^{j, N}_s - \alpha^{j, N}_s \Vert^2 ds\bigg]\leq C + \mathbb{E}\bigg[ \int_0^T C'( L_s(X^{i, N}_s, \alpha^{i, N}_s, m^N_s) - L_s(\tilde{X}^{i, N}_s, \tilde{\alpha}^{i, N}_s, \tilde{m}^{i, N}_s))\\
        &+&C''\sum_{j \neq i} L_s(X^{j, N}_s, \alpha^{j, N}_s, m^N_s) - L_s(\tilde{X}^{i, N}_s, \tilde{\alpha}^{i, N}_s, \tilde{m}^{i, N}_s)ds\\
        &+& C \sum_{j = 1}^N \Vert X^{j, N}_T \Vert^2 + \Vert\hat{X}^{j, N}_T\Vert^2 + \Vert \tilde{X}^{i, N}_T\Vert^2 + \Vert Y^{j, N}_T\Vert^2 + \Vert \hat{Y}^{j, N}_T\Vert^2 + \Vert \tilde{Y}^{i, N}_T\Vert^2\bigg]
    \end{eqnarray*}
    so that $\liminf_{T\rightarrow \infty} \frac{1}{T}\sum_{j = 1}^N\mathbb{E}[\int_0^T\Vert \hat{\alpha}^{j, N}_s - \alpha^{j, N}_s \Vert^2 ds] \leq C + C''\sum_{j \neq i} (J^{j, N}(\boldsymbol{\alpha}^{N}) - J^{i, N}(\boldsymbol{\alpha}^N))$, recalling that the last line is bounded in $T$. Since so far, $i$ was taken arbitrarily, we can choose $i \in \arg\max_{1\leq j\leq N} J^{j, N}(\boldsymbol{\alpha}^N)$. This way, we conclude $\liminf_{T\rightarrow\infty} \sum_{j = 1}^N \frac{1}{T}\mathbb{E}[\int_0^T \Vert \hat{\alpha}^{j, N}_s - \alpha^{j, N}_s\Vert^2 ds] \leq C$.\par
    Let us now prove the bound for each individual player $j$. First note that again by \eqref{eq: sym tld} and \eqref{eq: sym hat},
    \begin{eqnarray}\label{eq: tld prlm estm}
        &&\frac{N}{2}\mathbb{E}\bigg[\int_0^T \Vert \tilde{\alpha}^{i, N}_s - \hat{\alpha}^{i, N}_s \Vert ^2 ds\bigg] \leq \sum_{j = 1}^N \mathbb{E}\bigg[\int_0^T \Vert \tilde{\alpha}^{i, N, j}_s - \alpha^{j, N}_s\Vert^2 + \Vert \alpha^{j, N}_s - \hat{\alpha}^{j, N}_s\Vert^2 ds\bigg]\\
        &\leq& \frac{4}{C_L} \sum_{j = 1}^N \mathbb{E}\bigg[\int_0^T \Big(2 + \frac{8C_h}{C_L}\Big)(L_s(X^{j, N}_s, \alpha^{j, N}_s, m^{j, N, i}_s) - L_s(\tilde{X}^{i, N, j}_s, \tilde{\alpha}^{i, N, j}_s, \tilde{m}^{i, N, j}_s))ds\notag\\
        &+&C_h \Vert Y^{j, N}_T - \tilde{Y}^{i, N, j}_T \Vert^2  + \Big(2 + \frac{8C_h}{C_L}\Big)(X^{j, N}_T - \tilde{X}^{i, N, j}_T)\tilde{Y}^{i, N, j}_T -(\hat{X}^{j, N}_T - X^{j, N}_T)(\hat{Y}^{j, N}_T - Y^{j, N}_T)\bigg]\notag
    \end{eqnarray}
    where the last line again uses \eqref{eq: hat prlm estm} and Lemma \ref{lem: NP opt}. Again by the symmetry of $\hat{\boldsymbol{\alpha}}^N$, we have
    \begin{equation}\label{eq: sym tld hat}
        \mathbb{E}\bigg[\int_0^T \Vert \hat{\alpha}^{j, N}_s - \tilde{\alpha}^{i, N, j}_s \Vert^2 ds\bigg] = \mathbb{E}\bigg[\int_0^T \Vert \hat{\alpha}^{i, N}_s - \tilde{\alpha}^{i, N}_s\Vert^2 ds \circ \tau^{j, N, i}\bigg] = \mathbb{E}\bigg[\int_0^T \Vert \hat{\alpha}^{i, N}_s - \tilde{\alpha}^{i, N}_s\Vert^2 ds\bigg],
    \end{equation}
    Therefore, by \eqref{eq: tld prlm estm} and Lemma \ref{lem: NP opt},
    \begin{eqnarray*}
        &&\frac{1}{2}\mathbb{E}\bigg[\int_0^T \Vert \alpha^{j, N}_s - \hat{\alpha}^{j, N}_s \Vert^2 ds\bigg] \leq \mathbb{E}\bigg[\int_0^T \Vert \alpha^{j, N}_s - \tilde{\alpha}^{i, N, j}_s \Vert^2 + \Vert \tilde{\alpha}^{i, N}_s - \hat{\alpha}^{i, N}_s \Vert^2\bigg]\\
        &\leq&\frac{4}{C_L}\mathbb{E}\bigg[\int_0^T L_s(X^{j, N}_s, \alpha^{j, N}_s, m^{j, N, i}_s) - L_s(\tilde{X}^{i, N, j}_s, \tilde{\alpha}^{i, N, j}_s, \tilde{m}^{i, N, j}_s) ds + (X^{j, N}_T - \tilde{X}^{i, N, j}_T)\tilde{Y}^{i, N, j}_T\\
        &+& \frac{2}{N}\sum_{l = 1}^N\bigg( \int_0^T \Big(2 + \frac{8C_h}{C_L}\Big)(L_s(X^{l, N}_s, \alpha^{l, N}_s, m^{l, N, i}_s) - L_s(\tilde{X}^{i, N, l}_s, \tilde{\alpha}^{i, N, l}_s, \tilde{m}^{i, N, l}_s))ds \\
        &+& C_h \Vert Y^{l, N}_T - \tilde{Y}^{i, N, l}_T \Vert^2  + \Big(2 + \frac{8C_h}{C_L}\Big)(X^{l, N}_T - \tilde{X}^{i, N, l}_T)\tilde{Y}^{i, N, l}_T -(\hat{X}^{l, N}_T - X^{l, N}_T)(\hat{Y}^{l, N}_T - Y^{l, N}_T) \bigg)\bigg].
    \end{eqnarray*}
    Combining this with \eqref{eq: L bound}, we ultimately can find constants $\Bar{C}, \Bar{C}', \Bar{C}'', \Bar{C}'''>0$, such that for large enough $N$,
    \begin{eqnarray*}
        &&\mathbb{E}\bigg[\int_0^T \Vert \alpha^{j, N}_s - \hat{\alpha}^{j, N}_s \Vert^2 ds\bigg] \leq \frac{\Bar{C}}{N} + \mathbb{E}\bigg[ \int_0^T \Bar{C}'(L_s(X^{j, N}_s, \alpha^{j, N}_s, m^N_s) - L_s(\tilde{X}^{i, N}_s, \tilde{\alpha}^{i, N}_s, \tilde{m}^{i, N}_s))\\
        &+&\frac{\Bar{C}''}{N}( L_s(X^{i, N}_s, \alpha^{i, N}_s, m^N_s) - L_s(\tilde{X}^{i, N}_s, \tilde{\alpha}^{i, N}_s, \tilde{m}^{i, N}_s))\\
        &+&\frac{\Bar{C}'''}{N}\sum_{l \neq i}(L_s(X^{l, N}_s, \alpha^{l, N}_s, m^N_s) - L_s(\tilde{X}^{l, N}_s, \tilde{\alpha}^{l, N}_s, \tilde{m}^{l, N}_s))\\
        &+& \frac{\Bar{C}}{N}\sum_{l = 1}^N \Vert X^{l, N}_T \Vert^2 + \Vert\hat{X}^{l, N}_T\Vert^2 + \Vert \tilde{X}^{i, N}_T\Vert^2 + \Vert Y^{l, N}_T\Vert^2 + \Vert \hat{Y}^{l, N}_T\Vert^2 + \Vert \tilde{Y}^{i, N}_T\Vert^2\bigg].
    \end{eqnarray*}
    Taking the limit the same way as above, we see that $\liminf_{T\rightarrow \infty}\frac{1}{T}\mathbb{E}[\int_0^T \Vert \alpha^{j, N}_s - \hat{\alpha}^{j, N}_s \Vert^2 ds] \leq \frac{\Bar{C}}{N}$.
\end{proof}

\begin{remark}
    In contrast to the canonical Nash equilibrium, the controls of general Nash equilibria do not need to be symmetric over all players. Still, from the proof above, for sufficiently large populations, we can see that arbitrarily often on sufficiently long time intervals, the controls of all players need to be close together. That is, for some $C>0$, we have for any $i, j$ that $\vert J^{i, N}(\boldsymbol{\alpha}^N) - J^{j, N}(\boldsymbol{\alpha}^N)\vert \leq \frac{C}{N}$ and $\liminf_{T \rightarrow \infty} \frac{1}{T}\mathbb{E}[\int_0^T \Vert \alpha^{j, N, i}_s - \alpha^{i, N}_s \Vert^2 ds] \leq \frac{C}{N}$. This is also illustrated in the example below.
\end{remark}

\begin{example}\label{exp: gnr NE}
    Let us demonstrate that uniqueness of Nash equilibria fails even in the following weak ergodic sense, i.e.\ that there are Nash equilibria for which we have $\liminf_{T\rightarrow \infty} \frac{1}{T}\mathbb{E}[\int_0^T \Vert \alpha^{i, N}_s - \hat{\alpha}^{i, N}_s\Vert^2 ds] > 0$. For $N\geq 2$, we consider the game with
    $$n = d = 1, A = \mathbb{R}, B^0 = \Sigma^1 = \Sigma^2 = \Sigma^{0,0} = \Sigma^{0,1} = \Sigma^{0,2} = 0, B^1 = 1, B^2 = -1, \Sigma^0= 1,$$
    and
    $$L(x, a, m) = \frac{1}{2} \vert a \vert^2 + \int y m(dy) + \frac{1}{2}(x - \int ym(dy))^2.$$
    This way, Assumptions \ref{assum:exists} and \ref{assum:NPG} are satisfied.\par
    We first find the unique canonical Nash equilibrium. Write $\kappa_N  = (\frac{2N-1}{N})^{\frac{1}{2}}$ and $e\in \mathbb{R}^N$ for the vector of ones. First note that since the matrix $-\kappa_N I + \frac{1}{N}(\kappa_N - 1) ee^\top$ is negative definite, there is a unique $\hat{\boldsymbol{\alpha}}^N\in \mathcal{A}_N^N$ that satisfies $\hat{\alpha}^{i, N}_t = (1 - \kappa_N)(\hat{X}^{i, N}_t - \frac{1}{N}\sum_{j = 1}^N \hat{X}^{j, N}_t) - \frac{1}{N}$ with the $\hat{X}^{i, N}$ being the unique strong solution of $\hat{X}^{i,N}_t =\xi^i +  \int_0^t -\kappa_N \hat{X}^{i, N}_s + (\kappa_N-1)\frac{1}{N}\sum_{j = 1}^N \hat{X}^{j, N}_s -\frac{1}{N}ds + W^i_t$. Note that $D_xL(x^i, a, \frac{1}{N}\sum_{j=1}^N\delta_{x^j})+\frac{1}{N}D_mL(x^i, a, \frac{1}{N}\sum_{j=1}^N\delta_{x^j}, x^i) = \frac{N-1}{N}(x^i - \frac{1}{N}\sum_{j = 1}^N x^j) + \frac{1}{N}$ for any $x^1,\dots,x^N$. Then, we see that the unique solution to
    \begin{equation*}
        \begin{cases}
            \hat{X}^{i,N}_t =\xi^i +  \int_0^t \hat{\alpha}^{i, N}_s-\hat{X}^{i, N}_s ds + W^i_t\\ 
            \hat{Y}^{i,N}_t = \hat{Y}^{i, N}_T + \int_t^T \frac{N-1}{N}(\hat{X}^{i, N}_s - \frac{1}{N}\sum_{j = 1}^N \hat{X}^{j, N}_s) + \frac{1}{N} - \hat{Y}^{i, N}_s ds- \sum_{j=1}^N\int_t^T \hat{Z}^{i,j,N}_sdW^j_s
        \end{cases}
    \end{equation*}
    satisfies $\hat{Y}^{i, N}_t = (\kappa_N - 1)(\hat{X}^{i, N}_t - \frac{1}{N}\sum_{j = 1}^N\hat{X}^{j, N}_t) + \frac{1}{N}$ and $\hat{Z}^{i, i, N}_t = \frac{N-1}{N}(\kappa_N-1)$ and $\hat{Z}^{i, j, N}_t = -\frac{1}{N}(\kappa_N - 1)$ for $j\neq i$. In particular, we see that $\hat{\alpha}^{i, N}_t = - \hat{Y}^{i, N}_t = \hat{\alpha}_t( \hat{X}^{i, N}_t, \hat{m}^N_t, \hat{Y}^{i, N}_t, \hat{Z}^{i, i, N}_t)$, showing that $\hat{\boldsymbol{\alpha}}^N$ is the unique canonical Nash equilibrium. Note that $\kappa_N \rightarrow \sqrt{2}$ for $N \rightarrow \infty$. This is consistent with the unique canonical mean field equilibrium being given by $\hat{\alpha}_t= (1 - \sqrt{2})(\hat{X}_t - \int y \hat{m}_t(dy))$.\par
    Let us also calculate $J^{i, N}(\hat{\boldsymbol{\alpha}}^N)$. For this, note that the law of $(\hat{X}^{1, N}_t, \dots, \hat{X}^{N, N}_t)$ converges to the unique stationary distribution
    \begin{eqnarray*}
        &&\mathcal{N}\bigg(-\frac{1}{N}(\kappa_NI-\frac{1}{N}(\kappa_N-1)ee^\top\bigg)^{-1}e, \frac{1}{2}\bigg(\kappa_NI-\frac{1}{N}(\kappa_N-1)ee^\top\bigg)^{-1}\bigg)\\
        &=&\mathcal{N}\bigg(-\frac{1}{N}e,\frac{1}{2}\bigg(\frac{1}{\kappa_N}I + \frac{\kappa_N-1}{N\kappa_N} ee^\top\bigg)\bigg).
    \end{eqnarray*} 
    Accordingly, the law $\frac{1}{N}\sum_{j=1}^N \hat{X}^{j, N}_t$ converges to $\mathcal{N}(-\frac{1}{N}, \frac{1}{2N})$ and the one of $\hat{X}^{i, N}_t - \frac{1}{N}\sum_{j=1}^N \hat{X}^{j, N}_t$ to $\mathcal{N}(0, \frac{N-1}{2N\kappa_N})$. Accordingly,
    $$J^{i, N}(\hat{\boldsymbol{\alpha}}^N) = - \frac{1}{N}+ \frac{1}{2N^2} + \frac{N-1}{4N\kappa_N}((1-\kappa_N)^2 + 1).$$
    Let us now construct the following deviations. Fix some $1 \leq i \leq N$. Consider $\boldsymbol{\alpha}^{N} \in \mathcal{A}_N^N$ such that $\alpha^{i, N}_t = (1 - \kappa_N)(X^{i, N}_t - \frac{1}{N}\sum_{j = 1}^N X^{j, N}_t) - \frac{1}{1 + (N-1)\kappa_N}$ and $\alpha^{j, N}_t = (1 - \kappa_N)(X^{j, N}_t - \frac{1}{N}\sum_{l = 1}^N X^{l, N}_t)$ for $j \neq i$. Considering the adjoint equation
    $$Y^{i,N}_t = Y^{i, N}_T + \int_t^T \frac{N-1}{N}\bigg(X^{i, N}_s - \frac{1}{N}\sum_{j = 1}^N X^{j, N}_s\bigg) + \frac{1}{N} - Y^{i, N}_s ds- \sum_{j=1}^N\int_t^T Z^{i,j,N}_sdW^j_s$$
    only for player $i$, we see that $Y^{i, N}_t = (\kappa_N - 1)(X^{i, N}_t - \frac{1}{N}\sum_{j = 1}^N X^{j, N}_t) + \frac{1}{1 + (N-1)\kappa_N}$ so that in particular, $\alpha^{i, N}_t = - Y^{i, N}_t = \hat{\alpha}_t( X^{i, N}_t, m^N_t, Y^{i,N}_t, Z^{i, i, N}_t)$. Therefore, $J^{i, N}(\boldsymbol{\alpha}^N) = \inf_{\beta \in \mathcal{A}_N} J^{i, N}(\boldsymbol{\alpha}^{-i, N}, \beta)$.
    Similarly, we have that the stationary distribution of $(X^{1, N}_t, \dots, X^{N, N}_t)$ is
    $$\mathcal{N}\bigg(-\frac{1}{1+(N-1)\kappa_N}\bigg(\frac{1}{\kappa_N}e_i + \frac{\kappa_N-1}{N\kappa_N}\bigg),\frac{1}{2}\bigg(\frac{1}{\kappa_N}I + \frac{\kappa_N-1}{N\kappa_N} ee^\top\bigg)\bigg)$$
    where $e_i$ denotes the vector $(\delta_{ij})_{1\leq j \leq N}$. Consequently, the stationary distribution of $\frac{1}{N}\sum_{l=1}^NX^{l, N}_t$ is $\mathcal{N}(-\frac{1}{N(1 + (N-1)\kappa_N)}, \frac{1}{2N})$, the one of $X^{i, N}_t-\frac{1}{N}\sum_{l=1}^NX^{l, N}_t$ is $\mathcal{N}(-\frac{N-1}{\kappa_NN(1+(N-1)\kappa_N)}, \frac{N-1}{2N\kappa_N})$, and the one of $X^{j, N}_t-\frac{1}{N}\sum_{l=1}^NX^{l, N}_t$ is $\mathcal{N}(\frac{1}{\kappa_NN(1+(N-1)\kappa_N)}, \frac{N-1}{2N\kappa_N})$ for $j\neq i$. Therefore,
    $$J^{i, N}(\boldsymbol{\alpha}^N) =-\frac{1}{N(1+(N-1)\kappa_N)}+\frac{(N + \kappa_N - 1)^2 + (N-1)^2}{2(1 + (N-1)\kappa_N)^2\kappa_N^2N^2} + \frac{N-1}{4N\kappa_N}((1-\kappa_N)^2 + 1)$$
    and
    $$J^{j, N}(\boldsymbol{\alpha}^N) =-\frac{1}{N(1+(N-1)\kappa_N)}+\frac{(\kappa_N-1)^2 + 1}{2(1 + (N-1)\kappa_N)^2\kappa_N^2N^2} + \frac{N-1}{4N\kappa_N}((1-\kappa_N)^2 + 1)$$
    for $j\neq i$. Particularly,
    $J^{i, N}(\boldsymbol{\alpha}^N) - J^{j, N}(\boldsymbol{\alpha}^N) = \frac{N + \kappa_N - 2}{(1 + (N-1)\kappa_N)^2\kappa_N^2N}>0$. At the same time, also observe for large $N$ that $J^{j, N}(\boldsymbol{\alpha}^N) > J^{j, N}(\hat{\boldsymbol{\alpha}}^N)$.\par
    Further, note that $\hat{\boldsymbol{\alpha}}^N_t - \boldsymbol{\alpha}^N_t$ converges to $-\frac{\kappa_N - 1}{\kappa_N(1+(N-1)\kappa_N)}(e^i - \frac{1}{N}e)+\frac{1}{1+(N-1)\kappa_N}e^i-\frac{1}{N}e=\frac{1}{\kappa_N(1+(N-1)\kappa_N)}e^i - \frac{(N-1)\kappa_N^2+1}{N\kappa_N(1+(N-1)\kappa_N)}e$ with all negative entries.\par
    Lastly, let us construct a Nash equilibrium by rotating the previously considered deviating player among all players. We do so by partitioning time into increasingly large time intervals with the deviating player changing over each interval. That is, we consider $\boldsymbol{\alpha}^N \in \mathcal{A}_N^N$ such that
    $$\alpha^{i, N}_t  = (1 - \kappa_N )\bigg(X^{i, N}_t - \frac{1}{N}\sum_{j = 1}^N X^{j, N}_t\bigg) - \frac{1}{1+(N-1)\kappa_N} \sum_{k \geq 0} \mathbf{1}_{[N(2^k - 1) + (i-1)2^k, N(2^k - 1) + i 2^k)}(t).$$
    Since the time intervals are increasing, on asymptotically sufficiently long intervals, each player will both follow the behavior of the deviating player, as well as the behavior of the other players. This way, we can see that for any $\beta \in \mathcal{A}_N$, we have
    \begin{eqnarray*}
        &&J^{i, N}(\boldsymbol{\alpha}^{-i, N}, \beta) \geq J^{i, N}(\boldsymbol{\alpha}^N) \\
        &=&-\frac{1}{N(1+(N-1)\kappa_N)}+\frac{(N + \kappa_N - 1)^2 + (N-1)^2}{2(1 + (N-1)\kappa_N)^2\kappa_N^2N^2} + \frac{N-1}{4N\kappa_N}((1-\kappa_N)^2 + 1)
    \end{eqnarray*}
    so that $\boldsymbol{\alpha}^N$ constitutes a Nash equilibrium. Finally, note that
    $$\liminf_{T\rightarrow\infty} \frac{1}{T} \int_0^T \Vert \hat{\alpha}^{i, N}_s - \alpha^{i, N}_s \Vert^2 ds = \bigg(\frac{(N-1)\kappa_N^2-N + 1}{N\kappa_N(1+(N-1)\kappa_N)}\bigg)^2$$
    is strictly positive for each $N$, but converges to zero for $N \rightarrow \infty$.
\end{example}

\subsection{Uniqueness of Nash equilibria in the time homogeneous setting}\label{sec: unq fb}
We will now provide the proof of Theorem \ref{thm:Nplayer-MaxPrin}.
\begin{proof}[Proof of Theorem \ref{thm:Nplayer-MaxPrin}]
    Let $\boldsymbol{\alpha}^N \in \mathcal{A}_N^N$ be any Nash equilibrium in Markovian form. We consider $(X^{i,N}, Y^{i,N}, Z^{i,j,N}, Z^{i,0,N})$ as the solution of \eqref{eq:N-FBSDE} with the control $\boldsymbol{\alpha}^N$ considered as given instead of defined through the optimality condition. Write also $\mathbb{X}^N = (X^{1, N}, \dots, X^{N, N})$. Note that under the additional Assumption \ref{asmp: erg}, $\mathbb{X}^N$ is a strong Markov process by \cite[Theorem 2.2.12.]{Borkar}. Since $\boldsymbol{\alpha}^N$ is in Markovian form, it follows that $\alpha^{i,N}_t = \varphi^i(\X_t^N)$ for some Borel-measurable function $\varphi^i:(\R^n)^N\to A$.
    Thus, following the proof of \cite[Proposition B.5]{Car-Tan-Zhang24}, the infinite horizon FBSDE \eqref{eq:N-FBSDE} is Markovian in the sense that there are Borel-measurable functions $u^{i, N}:(\R^n)^N \to \R^n$, $v^{i,j, N}:(\R^n)^N\to \R^{n\times d}$ and $v^{i,0, N}:(\R^n)^N\to \R^{n\times d}$ such that 
    \begin{equation*}
        Y^{i,N}_t = u^{i, N}(\X_t^N)\, \P\text{-a.s. for all } t\ge0, \mbox{ and } Z^{i,j,N}_t =  v^{i,j, N}(\X^N_t),\;\; Z^{i,0, N}_t = v^{i,0, N}(\X^N_t) \;\; dt \times \mathbb{P} \text{-a.e.}
    \end{equation*}
    Take $1 \leq i \leq N$ arbitrarily. Now, for any other measurable $\tilde{\varphi}: (\mathbb{R}^{n})^N \rightarrow A$, we have $\beta:= \tilde{\varphi}(\mathbb{X}^N_\cdot) \in \mathcal{A}_N$. Since $\boldsymbol{\alpha}^N$ is a Nash equilibrium, by Theorem \ref{thm:nsc smp},
    \begin{equation}
    \label{eq:optim.asymp.proof}
        \limsup_{T\to \infty}\frac1T\E\bigg[\int_0^T(\beta_t - \alpha^{i,N}_t)^\top D_ah(X^{i,N}_t,\alpha^{i,N}_t, m^N_t, Y^{i,N}_t)dt \bigg ]\ge0.
    \end{equation}
    Following the arguments of \cite[Theorems 6.2 and 6.3]{Car-Tan-Zhang24}, $\mathbb{X}^N$ admits a unique stationary measure $\mu^N$ that is the limit in total variation (and thus also in the topology of setwise convergence) of the measures $\frac{1}{T}\mathbb{E}[\int_0^T \delta_{\X^N_s}ds]$. For any $t \geq 0$,
    \begin{eqnarray*}
        &&\mathbb{E}[((\beta_t-\alpha^{i, N}_t)^\top D_ah(X^{i, N}_t, \alpha^{i, N}_t, m^N_t, Y^{i, N}_t))^2] \\
        &\leq& 20\Bar{A}^2\bigg(\Vert D_ah(0, 0, \delta_0)\Vert^2 + \ell_L^2\Bar{A}^2 + \mathbb{E}\bigg[\ell_L^2\Vert X^{i, N}_t \Vert^2 + \frac{\ell_L^2}{N}\sum_{j = 1}^N \Vert X^{j, N}_t \Vert^2 + M^2 \Vert Y^{i, N}_t \Vert^2\bigg]\bigg).
    \end{eqnarray*}
    By Lemma \ref{lem: prl estm}, the right hand side is uniformly bounded in $t$. Thus, by Lemma \ref{lem: sw top},
    \begin{eqnarray*}
        0&\leq&\limsup_{T\to \infty}\frac1T\E\bigg[\int_0^T(\beta_t - \alpha^{i,N}_t)^\top D_ah(X^{i,N}_t,\alpha^{i,N}_t, m^N_t, Y^{i,N}_t)dt \bigg ]\\
        &=&\lim_{T\to \infty}\frac1T\E\bigg[\int_0^T(\beta_t - \alpha^{i,N}_t)^\top D_ah(X^{i,N}_t,\alpha^{i,N}_t, m^N_t, Y^{i,N}_t)dt \bigg ]\\
        &=& \int_{(\mathbb{R}^n)^N} (\tilde{\varphi}(\bx) - \varphi^i(\bx))^\top D_ah(x^i, \varphi^i(\bx), m^N_\bx, u^{i, N}(\bx))\mu^N(d\bx)
    \end{eqnarray*}
    where $m^N_\bx = \frac{1}{N} \sum_{i = 1}^N \delta_{x^i}$. Since the function $\tilde{\varphi}$ can be chosen as any measurable function, this shows $\mu^n$ a.e., $\varphi^i(\bx) = \hat{\alpha}(x^i, m^N_\bx, u^{i, N}(\bx))$. Since the dynamics of $\mathbb{X}^N$ admits non degenerate noise, $\mu^n$ and $\mathcal{L}(\mathbb{X}^N_t)_{t>0}$ are both equivalent to the Lebesgue measure so that $dt \times \mathbb{P}$ a.e., $\alpha^{i, N}_t = \hat{\alpha}(X^{i, N}_t, m^N_t, Y^{i, N}_t)$. In particular, $\boldsymbol{\alpha}^N$ must be a solution to \eqref{eq:N-FBSDE} so that for sufficiently large $N$, by uniqueness of solutions, $\boldsymbol{\alpha}^N = \hat{\boldsymbol{\alpha}}^N$.
\end{proof}
\begin{remark}
    In the previous result, we have seen that in the time homogeneous setting of Assumption \ref{asmp: erg} (as well as Assumptions \ref{assum:exists} and \ref{assum:NPG}), the canonical Nash equilibrium has to be of Markovian form, and the ergodic behavior of the system is given by its unique stationary distribution. As general Nash equilibria do not have to be time homogeneous or Markovian, we of course cannot speak of stationary measures. Instead, their ergodic behavior can be captured by their occupation measures. Let us briefly delineate how.\par
    Consider any $\boldsymbol{\alpha}^N \in \mathcal{A}_N^N$. We define $\mathcal{O}(\boldsymbol{\alpha}^N)\subset \mathcal{P}((\mathbb{R}^n)^N \times A^N)$ as the set of limit points with respect to the weak topology of
    $$\left\lbrace \frac{1}{T}\mathbb{E}\left[\int_0^T \delta_{(X^{1, N}_s, \dots, X^{N, N}_s, \alpha^{1, N}_s, \dots, \alpha^{N, N}_s)}ds\right]\right\rbrace_{T>0}$$
    as $T \rightarrow \infty$. By Lemma \ref{lem: prl estm}, we know that $\sup_{T \in [0, \infty)} \frac{1}{T}\mathbb{E}[\int_0^T \sum_{i=1}^N \Vert X^{i, N}_s\Vert^2ds] < \infty$. When $m_0 \in \mathcal{P}_p(\mathbb{R}^n)$ for some $2 < p \leq 2 k + 1$, using similar estimates, it is even possible to show $\sup_{T \in [0, \infty)} \frac{1}{T}\mathbb{E}[\int_0^T \sum_{i=1}^N \Vert X^{i, N}_s\Vert^p ds] < \infty$. In this case, this set is tight so that $\mathcal{O}(\boldsymbol{\alpha}^N)$ must be compact. Note that since $L$ is continuous and of quadratic growth, we have
    $$J^{i, N}(\boldsymbol{\alpha}^N) = \sup_{\nu \in \mathcal{O}(\boldsymbol{\alpha}^N)} \int L(x^i, a^i, m^N_{(x^1, \dots, x^N)}) \nu(dx^1, \dots, dx^N, da^1, \dots, da^N)$$
    with the supremum being attained.\par
    In case that $\boldsymbol{\alpha}^N = \hat{\boldsymbol{\alpha}}^N$ is the canonical Nash equilibrium, by the discussion above, $\mathcal{O}(\hat{\boldsymbol{\alpha}}^N)$ reduces to a singleton $\lbrace \hat{\nu} \rbrace$ given by the unique stationary distribution. Then, $\hat{\nu}$ is optimal for each player in the sense that for any $i$ and any $\beta \in \mathcal{A}_N$, we have for any $\nu \in \mathcal{O}(\hat{\boldsymbol{\alpha}}^{-i, N}, \beta)$ that $\int L(x^i, a^i, m^N_{(x^1, \dots, x^N)}) d\hat{\nu} \leq \int L(x^i, a^i, m^N_{(x^1, \dots, x^N)}) d\nu$.\par
    When $\boldsymbol{\alpha}^N$ is any Nash equilibrium, $\mathcal{O}(\boldsymbol{\alpha}^N)$ can be larger. In this case, any $\nu^i$ such that $\int L(x^i, a^i, m^N_{(x^1, \dots, x^N)}) d\nu = J^{i, N}(\alpha^N)$ is optimal for player $i$ in the sense that for any $\beta \in \mathcal{A}_N$, we have for any $\nu \in \mathcal{O}(\boldsymbol{\alpha}^{-i, N}, \beta)$ that $\int L(x^i, a^i, m^N_{(x^1, \dots, x^N)}) d\nu^i \leq \int L(x^i, a^i, m^N_{(x^1, \dots, x^N)}) d\nu$. In contrast, $\nu^i$ does not need to be optimal for the other players in this sense anymore. Notably, $\mathcal{O}(\boldsymbol{\alpha}^N)$ can also contain elements $\nu$ that do not need to be optimal for any player, as long as $\int L(x^i, a^i, m^N_{(x^1, \dots, x^N)}) d\nu < J^{i, N}(\alpha^N)$ for all $i$. For instance, $\mathcal{O}(\alpha^N)$ can contain the stationary distribution of the optimal solution to the corresponding cooperative control problem in a similar fashion as we have described in \ref{exp: mf NU}. 
\end{remark}

\section{Ergodic games in the $\liminf$ formulation} \label{sec: liminf}
Recall that both for the mean field game and the $N$-player game, we defined the cost as the $\limsup$ of the long time average of the running cost. One can also consider the same games with the $\limsup$ replaced by a $\liminf$, i.e.\ with the costs
\begin{equation}\label{eq: cost NP inf}
    J_-^{i,N}(\boldsymbol{\alpha}^N) := \liminf_{T\to\infty} \frac{1}{T}\E\bigg[\int_0^TL_t(X^{i,N}_t, \alpha^{i,N}_t, m^N_t)dt \bigg]
\end{equation}
and
\begin{equation}\label{eq: cost MF inf}
    J_-(m,\alpha) :=  \liminf_{T\rightarrow\infty} \frac{1}{T}\mathbb{E}\bigg[\int_0^T L_t(X_t, \alpha_t, m_t)dt\bigg]
\end{equation}
Nash equilibria and mean field equilibria for the cost \eqref{eq: cost NP inf} and \eqref{eq: cost MF inf} are defined the same way. By the nature of the ergodic stochastic maximum principle in Theorem \ref{thm: sfc smp} and \ref{thm:nsc smp}, as well as an adaptation of Lemma \ref{lem: NP opt}, it is immediate that the canonical equilibria we have constructed before remain equilibria in this setting.
\begin{theorem}\label{thm: liminf}
    Let Assumption \ref{assum:exists} be satisfied. Then, the canonical mean field equilibrium $(\hat{m}, \hat{\alpha})$ as in Theorem \ref{thm: ce} is also a mean field equilibrium for the cost \eqref{eq: cost MF inf}. Further, any other mean field equilibrium $(m, \alpha)$ for the cost \eqref{eq: cost MF inf} satisfies
    $$\liminf_{T\to \infty}\frac1T\E\bigg[\int_0^T\Vert X_s - \hat{X}_s\Vert^2 ds\bigg] = \liminf_{T\to \infty}\frac1T\E\bigg[\int_0^T\Vert \alpha_s-\hat{\alpha}_s\Vert^2ds\bigg] = 0.$$
    Additionally, let Assumption \ref{assum:NPG} be satisfied. Then, as in Theorem \ref{thm: unq}, for $N \geq N_0$, the canonical Nash equilibrium $\hat{\alpha}^N$ is also a Nash equilibrium for the cost \eqref{eq: cost NP inf}.
\end{theorem}
Notably, Theorem \ref{thm: liminf} is true without assuming that the coefficients are deterministic and time homogeneous. In particular, $J(\hat{m}, \hat{\alpha})$ and $J_-(\hat{m}, \hat{\alpha})$ do not need to coincide in general.
\begin{remark}
    Other results regarding only the canonical equilibria of course remain true as well, such as Theorems \ref{thm: ceSDE cvg} and \ref{thm:Nplayer-MaxPrin}.
\end{remark}
On the other hand, our results regarding general Nash equilibria including Theorems \ref{thm: gnr NE cnv} and \ref{thm: unq} will generally fail. Indeed, general Nash equilibria for the cost in the $\liminf$ formulation can display behavior that fundamentally differs from the ones of canonical Nash equilibria. This phenomenon is primarily a result due to time inhomogeneity. As we pointed out above, for general equilibria, in the ergodic problem, optimality of the control is not required for all time, but only for certain periods. Still, as we have seen in the proof of Theorem \ref{thm: unq}, for Nash equilibria of costs in the $\limsup$ formulation, when one control is close to optimality, the others have to be as well. This breaks down for costs in the $\liminf$ formulation, and the periods of approximate optimality do not need to overlap among all the players. This can result in dynamics that do not converge to mean field equilibria in any sensible notion. Intuitively, this offset of optimal behavior leads to players not necessarily playing against a population that tries to play optimally as well. This way, in contrast to the mean field setting, the population does not need to mirror the behavior of an individual player anymore.
\begin{example}\label{exp: liminf}
    Consider the same linear quadratic setting as in Example \ref{exp: gnr NE}. The canonical Nash equilibrium as well as the canonical mean field equilibrium for the corresponding mean field game stay the same, also in the $\liminf$ formulation. Since the cost function is time homogeneous, we can further see that $J_-^{i, N}(\hat{\boldsymbol{\alpha}}^N) = J^{i, N}(\hat{\boldsymbol{\alpha}}^N)$ and $J_-(m, \hat{\alpha}) = J(m, \hat{\alpha})$.\par
    Fix some $1 \leq i \leq N$. Now, consider $\boldsymbol{\alpha}^N$ such that $\alpha^{i, N}_t = (1-\kappa_N)(X^{i, N}_t - \frac{1}{N}\sum_{l=1}^N X^{l, N}_t) - 1 + \frac{1}{\kappa_N + \frac{1}{N-1}}$ and otherwise $\alpha^{j, N}_t = (1-\kappa_N)(X^{j, N}_t - \frac{1}{N}\sum_{l=1}^N X^{l, N}_t) - 1$. One can check that $J_-^{i, N}(\boldsymbol{\alpha}^N) = \inf_{\beta \in \mathcal{A}_N} J_-^{i, N}(\boldsymbol{\alpha}^{-i, N}, \beta)$ and that $J_-^{i, N}(\boldsymbol{\alpha}^N) < \inf_{\beta \in \mathcal{A}_N}J_-^{j, N}(\boldsymbol{\alpha}^{-j, N}, \beta) < J_-^{j, N}(\boldsymbol{\alpha}^{N})$.\par
    Just like in Example \ref{exp: gnr NE}, one can define another $\boldsymbol{\alpha}^N$ by rotating the role of player $i$ over all players. Consequently, such a control will be a Nash equilibrium for the cost in the $\liminf$ formulation. This Nash equilibrium fundamentally differs from the canonical one. Indeed, for any $i$, we have $\liminf_{T \rightarrow \infty} \frac{1}{T} \mathbb{E}[\int_0^T \Vert \alpha^{i, N}_s - \hat{\alpha}^{i, N}_s \Vert^2ds] = (\frac{N-1}{N(\kappa_N + \frac{1}{N-1})}(\kappa_N - \frac{1}{\kappa_N}))^2$ which converges to $\frac{1}{4}$ for $N\rightarrow \infty$.\par
    At the same time, we can see that $m^N_t$ will actually converge to the law of the optimizer of the corresponding mean field control problem with cost $\check{J}_-(\alpha) := \liminf_{T\rightarrow\infty} \frac{1}{T}\mathbb{E}[\int_0^T \frac{1}{2}\Vert \alpha_s \Vert^2 + \mathbb{E}[X_s] + \frac{1}{2}(X_s - \mathbb{E}[X_s])^2]$. Indeed, one can see that the unique $\check{\alpha} \in \mathfrak{A}$ such that $\check{\alpha}_t = -(\sqrt{2}-1)(\check{X}_t - \mathbb{E}[\check{X}_t]) - 1$ is minimal for $\check{J}_-$ and that $\mathbb{E}[\mathcal{W}_2(m^N_t, \mathcal{L}(\check{X}_t))^2] \rightarrow 0$ for any $t \geq 0$.
\end{example}

\begin{appendix}
    \section{Ergodic maximum principle in the affine case}\label{apdx: SMP}

An essential part of our arguments is a version of the stochastic maximum principle for ergodic stochastic control problems.
This section is a digression from the main theme of the paper to develop this result.
To this end, we will adapt the approach of \cite{Orrieri} to our setting, where the coefficients of the state dynamics and the cost function are allowed to be time inhomogeneous and stochastic. Such problems remain mostly unstudied in ergodic control literature and extend periodic models as considered by Barles and Souganidis \cite{Barles01} or Cohen and Fedyashov \cite{Cohen14}, as well as the fully time inhomogeneous model considered by Ankirchner and Engelhardt \cite{Ankirchner22}. The approach we consider also differs from the one considered by Lin, Lise, and Touzi \cite{Lin26} based on path dependent ergodic BSDEs.

In this section, we consider stochastic optimal control problems
\begin{equation*}
     \label{eq:Eproblem.gen}
     V^{\sup} = \inf_{\alpha \in \mathbb{V}^2(\Omega, A)}J^{\sup}(\alpha)\quad \mbox{and}\quad V^{\inf} = \inf_{\alpha \in \mathbb{V}^2(\Omega, A)}J^{\inf}(\alpha)
 \end{equation*} 
 with the cost functions
$$J^{\sup}(\alpha):=\limsup_{T\rightarrow\infty} \frac{1}{T}\mathbb{E}\bigg[\int_0^T f_s(X_s, \alpha_s)ds\bigg], \;\; J^{\inf}(\alpha):=\liminf_{T\rightarrow\infty}\frac{1}{T} \mathbb{E}\bigg[\int_0^T f_s(X_s, \alpha_s)ds\bigg]$$
for a general progressively measurable running cost $f: [0, \infty) \times \Omega \times \mathbb{R}^n \times A\to \R$, $\alpha \in \mathbb{V}^2(\Omega, A)$ and $X$ satisfying 
$$X_t = \xi + \int_0^t (B^0_s + B^1_s \alpha_s + B^2_s X_s) ds + \int_0^t (\Bar{\Sigma}^0_s + \Bar{\Sigma}^1_s \alpha_s + \Bar{\Sigma}^2_s X_s) d\Bar{W}_s.$$
with the coefficients as in Assumption \ref{assum:exists}. For $f$, we make the following assumptions:
\begin{assumption}
    \label{ass:SMP.appendix}
    $f$ is $dt \times \mathbb{P}$ a.e. continuously differentiable in $(x,a)$ with Lipschitz derivative. Moreover, we have $\sqrt{f_\cdot(0, 0)} \in \mathbb{V}^2(\Omega, \mathbb{R}), D_xf_\cdot(0, 0) \in \mathbb{V}^2(\Omega, \mathbb{R}^n), D_af_\cdot(0, 0) \in \mathbb{V}^2(\Omega, \mathbb{R}^k)$.
\end{assumption}

Given a control $\alpha$, we also consider the backward (adjoint) equation
$$Y_t = Y_T + \int_t^T D_xh_s(X_s,\alpha_s,Y_s,Z_s,Z^0_s)ds - \int_t^T Z_s d{W}_s - \int_t^TZ^0_sdW^0_s
$$
 where $h$ is the Hamiltonian given by
 $$ h_t(x, a, y, \Bar{z}) = f_t(x, a) + y^\top (B^0_t + B^1_t a + B^2_t x) + tr(\Bar{z}^\top (\Bar{\Sigma}^0_t + \Bar{\Sigma}^1_t a + \Bar{\Sigma}^2_t x))\quad, \mbox{with } \bar z = (z,z^0).$$

Arguing exactly as in Lemma \ref{lem: prl estm}, it follows that for each $\alpha \in \mathbb{V}^2(\Omega, A)$ a unique $X \in \mathbb{S}^2(\Omega, \mathbb{R}^n)$ satisfying the controlled SDE exists, and that the adjoint equation is well posed.\par
We start by proving a result for the spaces $\mathbb{T}^2_\beta$ that we used when we defined $\mathbb{V}^2$.
\begin{lemma}\label{lem: T spc}
    Let $\phi \in \mathbb{T}^2_\beta(\mathcal{S}, E)$. Then, for any $0 < \beta' \leq \beta$, we have $\beta' \Vert \phi \Vert_{\beta'}^2 \leq \beta \Vert \phi \Vert_\beta^2$.
\end{lemma}
\begin{proof}
    Note that we can write $\Vert \phi \Vert_{\beta, t}^2 = \mathbb{E}[\int_0^\infty e^{-2\beta \vert s-t\vert}\Vert \phi_s\Vert_E^2 ds]$. Extending this notation to negative $t$, we see that $\Vert \phi \Vert^2_{\beta, t} \leq \Vert \phi \Vert^2_{\beta, 0}$ for $t \leq 0$. Further, note that for any $s \in \mathbb{R}$,
    $$\beta e^{-2\beta' \vert s \vert} - \beta' e^{-2 \beta \vert s \vert} = (\beta^2 - \beta'^2) \int_{-\infty}^\infty e^{-2\beta \vert s - r \vert}e^{-2\beta' \vert r \vert} dr.$$
    Accordingly by Tonelli's theorem, for any $t\geq 0$,
    \begin{eqnarray*}
        &&\int_0^\infty (\beta e^{-2\beta' \vert s - t \vert} - \beta' e^{-2 \beta \vert s-t \vert}) \Vert \phi_s \Vert^2 ds = (\beta^2  - \beta'^2) \int_0^\infty \int_{-\infty}^\infty e^{-2 \beta \vert s - t- r\vert } e^{-2\beta' \vert r \vert} \Vert \phi_s \Vert^2dr ds\\
        &=& (\beta^2 - \beta'^2)\int_{-\infty}^\infty e^{-2\beta'\vert r \vert } \Vert \phi \Vert_{\beta, t + r}^2 dr \leq \frac{\beta^2 - \beta'^2}{\beta'} \Vert \phi \Vert_\beta^2 < \infty,
    \end{eqnarray*}
    from which the statement follows by taking the supremum over $t$.
\end{proof}

This lets us argue well-posedness of ergodic cost functionals.
\begin{lemma}\label{lem: erg bnd}
    For any non negative progressively measurable real valued process $f$ and $\tilde{\beta}>0$, we have
    $$\limsup_{T \rightarrow \infty} \frac{1}{T} \mathbb{E}\bigg[\int_0^T f_s ds\bigg] \leq e\sup_{0<\beta<\tilde{\beta}} \beta\mathbb{E}\bigg[\int_0^\infty e^{-\beta s} f_s ds\bigg].$$
\end{lemma}
\begin{proof}
    The result follows since for $T$ big enough such that $\beta = \frac{1}{T} < \tilde{\beta}$, we have for any $s \leq T$ that $\beta e^{-\beta s} \geq \frac{1}{eT}$ and thus $\frac{1}{T}\mathbb{E}[\int_0^T  f_sds]\leq e \beta \mathbb{E}[\int_0^\infty e^{-\beta s} f_s ds]$.
\end{proof}
We now state a sufficient condition as well as a necessary condition for optimality for both ergodic control problems. 
\begin{theorem}
    \label{thm:nsc smp}
    Let Assumption \ref{ass:SMP.appendix} be satisfied.
    Let $\alpha$ be an optimal control for either $J^{\inf}$ or $J^{\sup}$ with associated state process $X$ and adjoint process $(Y,Z)$. Then, for any $\beta \in \mathbb{V}^2(\Omega, A)$,
    \begin{equation*}
        \limsup_{T \rightarrow \infty} \frac{1}{T} \mathbb{E}\bigg[\int_0^T (\beta_s -\alpha_s)^\top D_ah_s(X_s,\alpha_s,Y_s,Z_s,Z_s^0)ds \bigg]\geq 0.
    \end{equation*}
\end{theorem}

\begin{theorem}\label{thm: sfc smp}
    Let Assumption \ref{ass:SMP.appendix} be satisfied and further assume that $(x,a)\mapsto h_t(x,a,y,z)$ is $dt\times \mathbb{P}$ a.e. convex for all $(y,z)$.
    Let us be given an admissible control $\alpha$ with associated state process $X$ and adjoint process $(Y,Z)$.
    If for any $\beta \in \mathbb{V}^2(\Omega, A)$ we have
    \begin{equation}
    \label{eq:optim.condi.smp.appendix}
        \liminf_{T \rightarrow \infty} \frac{1}{T} \mathbb{E}\bigg[\int_0^T (\beta_s -\alpha_s)^\top D_ah_s(X_s,\alpha_s,Y_s,Z_s,Z_s^0)ds \bigg]\geq 0,
    \end{equation}
    then $\alpha$ is minimal both for $J^{\inf}$ and $J^{\sup}$.
\end{theorem}

Despite the fact that the cost function in our case depends on $(t,\omega)$, the proofs of Theorems \ref{thm: sfc smp} and \ref{thm:nsc smp} follow exactly by the same arguments as in \cite[Theorem 5, Theorem 6]{Orrieri}. Let us also point out that \cite{Orrieri} restricts the space of admissible controls to $\mathbb{S}^2(\Omega, A)$, but their estimates hold true when considering the space $\mathbb{V}^2(\Omega, A)$. We do not repeat the arguments.

\section{$\mathbb{L}^1$ convergence under the setwise topology}\label{apdx: sw}
Recall that a sequence of probability measures $(\mu^n)$ defined on a common space $(\Omega, \mathcal{F})$ is said to converge setwise to a measure $\mu$ on the same space, if for any measurable set $A$, we have $\lim_{n\rightarrow \infty} \mu^n[A] = \mu[A]$. Equivalently, $\mu^n$ converges to $\mu$ setwise if and only if $\lim_{n\rightarrow \infty}\int f d\mu^n = \int f d\mu$ for all bounded measurable $f$.
\begin{lemma}\label{lem: sw top}
   Let $(\mu^n)_{n\geq 1}$ converge setwise to some $\mu$. Then, for any measurable map $f: \Omega \rightarrow \mathbb{R}$, we have $\int \vert f \vert d\mu \leq \sup_{n\geq 1}\int \vert f \vert d\mu^n$.\par    
    If further, $\sup_{n \geq 1} \int \phi(\vert f \vert)d\mu^n < \infty$ for some measurable function $\phi:[0, \infty) \rightarrow (0, \infty)$ so that $\lim_{t\rightarrow\infty}\frac{\phi(t)}{t} = \infty$, we have $\int f d\mu^n \rightarrow \int f d\mu$. 
\end{lemma}
\begin{proof}
    Consider any $K \geq 1$. By setwise convergence, we have
    $$\int \min(\vert f \vert, K) d\mu = \lim_{n \rightarrow \infty} \min(\vert f \vert, K) d\mu^n \leq \sup_{n\geq 1} \vert f \vert d\mu^n,$$
    so that the first statement follows from the monotone convergence theorem.\par
    For the second statement, note that by the discussion above, $\int \phi(\vert f \vert) d\mu \leq \sup_{n \geq 1} \int \phi(\vert f \vert) d\mu^n < \infty$. Then, for any $\epsilon > 0$, choose $R > 0$ such that $\sup_{t \geq R} \frac{t}{\phi(t)} \leq \frac{\epsilon}{4} (\sup_{n \geq 1} \int \phi(\vert f \vert) d\mu^n)^{-1}$. Then,
    $$\vert \int f d(\mu - \mu^n) \vert \leq \vert \int f \mathbf{1}_{\vert f \vert \leq R} d(\mu - \mu^n) \vert + \int \vert f\vert \mathbf{1}_{\vert f \vert > R} d(\mu + \mu^n).$$
    By setwise convergence, the first term is bounded by $\frac{\epsilon}{2}$ for sufficiently large $n$. The second term is bounded by $\frac{\epsilon}{2}$ by the choice of $R$. Since $\epsilon$ was arbitrary, this shows our desired convergence. 
    
\end{proof}

\end{appendix}

\bibliographystyle{plain}
\bibliography{refs.bib}

@article{peng1999fully,
  title={Fully coupled forward-backward stochastic differential equations and applications to optimal control},
  author={Peng, Shige and Wu, Zhen},
  journal={SIAM Journal on Control and Optimization},
  volume={37},
  number={3},
  pages={825--843},
  year={1999},
  publisher={SIAM}
}

@article{Car-Tan-Zhang24,
	author = {Ren\'e Carmona and Ludovic Tangpi and Kaiwen Zhang},
	journal = {Preprint},
	title = {A probabilistic approach to discounted infinite horizon and invariant mean field games},
	year = {2024}}

@article{PossamaiTangpi,
  title={Non-asymptotic convergence rates for mean-field games: weak formulation and {M}c{K}ean--{V}lasov {BSDE}s},
  author={Possama{\"\i}, Dylan and Tangpi, Ludovic},
  journal={Applied Mathematics \& Optimization},
  volume={91},
  number={3},
  pages={58},
  year={2025},
  publisher={Springer}
}

@inproceedings{Pardoux98,
	address = {Boston, MA},
	author = {Pardoux, {\'E}tienne},
	booktitle = {Stochastic Analysis and Related Topics VI},
	editor = {Decreusefond, Laurent and Oksendal, Bernt and Gjerde, Jon and \"Ust\"unel, Ali S\"uleyman},
	isbn = {978-1-4612-2022-0},
	pages = {79--127},
	publisher = {Birkh\"auser Boston},
	title = {Backward Stochastic Differential Equations and Viscosity Solutions of Systems of Semilinear Parabolic and Elliptic {PDE}s of Second Order},
	year = {1998}}

@article{LasryLions,
	author = {Lasry, Jean-Michel and Lions, Pierre-Louis},
	doi = {10.1007/s11537-007-0657-8},
	journal = {Japanese Journal of Mathematics},
	month = {03},
	pages = {229-260},
	title = {Mean Field Games},
	volume = {2},
	year = {2007}}

@book{CarmonaDelarue,
	author = {Carmona, Ren{\'e} and Delarue, Fran{\c c}ois},
	isbn = {9783319589206},
	publisher = {Springer International Publishing},
	series = {Probability Theory and Stochastic Modelling},
	title = {Probabilistic Theory of Mean Field Games with Applications I: Mean Field {FBSDE}s, Control, and Games},
	url = {https://books.google.com/books?id=fZFODwAAQBAJ},
	year = {2018}}

@article{Huang,
	author = {Huang, Minyi},
	day = {01},
	doi = {10.1007/s13235-013-0092-9},
	issn = {2153-0793},
	journal = {Dynamic Games and Applications},
	month = {Dec},
	number = {4},
	pages = {446-472},
	title = {A Mean Field Capital Accumulation Game with {HARA} Utility},
	url = {https://doi.org/10.1007/s13235-013-0092-9},
	volume = {3},
	year = {2013}}

@article{Bayraktar,
	author = {Bayraktar, Erhan and Zhang, Xin},
	day = {07},
	doi = {10.1007/s00245-022-09926-4},
	issn = {1432-0606},
	journal = {Applied Mathematics {\&} Optimization},
	month = {Nov},
	number = {1},
	pages = {13},
	title = {Solvability of Infinite Horizon {M}c{K}ean--{V}lasov {FBSDE}s in Mean Field Control Problems and Games},
	url = {https://doi.org/10.1007/s00245-022-09926-4},
	volume = {87},
	year = {2022}}

@article{cardaliaguetPorretta,
  title={Long time behavior of the master equation in mean field game theory},
  author={Cardaliaguet, Pierre and Porretta, Alessio},
  journal={Analysis \& PDE},
  volume={12},
  number={6},
  pages={1397--1453},
  year={2019},
  publisher={Mathematical Sciences Publishers}
}

@article{CirantPorretta,
  title={Long time behavior and turnpike solutions in mildly non-monotone mean field games},
  author={Cirant, Marco and Porretta, Alessio},
  journal={ESAIM: Control, Optimisation and Calculus of Variations},
  volume={27},
  year={2021}
}

@article{CLLP12,
	author = {Pierre Cardaliaguet and Jean-Michel Lasry and Pierre-Louis Lions and Alessio Porretta},
	doi = {10.3934/nhm.2012.7.279},
	issn = {1556-1801},
	journal = {Networks and Heterogeneous Media},
	number = {2},
	pages = {279-301},
	title = {Long time average of mean field games},
	url = {https://www.aimsciences.org/article/id/2905de1e-4071-4a5f-ae03-c05a7a8b99ba},
	volume = {7},
	year = {2012}}

@article{CLLP13,
  title={Long time average of mean field games with a nonlocal coupling},
  author={Cardaliaguet, Pierre and Lasry, Jean-Michel and Lions, Pierre-Louis and Porretta, Alessio},
  journal={SIAM Journal on Control and Optimization},
  volume={51},
  number={5},
  pages={3558--3591},
  year={2013},
  publisher={SIAM}
}

@article{TangpiJackson,
  title={Quantitative convergence for displacement monotone mean field games with controlled volatility},
  author={Jackson, Joe and Tangpi, Ludovic},
  journal={Mathematics of Operations Research},
  volume={49},
  number={4},
  pages={2527--2564},
  year={2024},
  publisher={INFORMS}
}

@article{Cormier,
	author = {Carmona, Ren{\'e} and Cormier, Quentin and Soner, H Mete},
	journal = {Communications in Partial Differential Equations},
	number = {9},
	pages = {1214--1244},
	publisher = {Taylor \& Francis},
	title = {Synchronization in a {K}uramoto mean field game},
	volume = {48},
	year = {2023}}

@inproceedings{HuangCainesMalhame04,
	author = {Huang, Minyi and Caines, Peter and Malhame, Roland},
	doi = {10.1109/CDC.2003.1272542},
	isbn = {0-7803-7924-1},
	month = {01},
	pages = {98 - 103 Vol.1},
	title = {Individual and mass behaviour in large population stochastic wireless power control problems: centralized and {N}ash equilibrium solutions},
	year = {2004}}

@article{CainesHuangMalhame06,
	author = {Peter E. Caines and Minyi Huang and Roland P. Malham{\'e}},
	journal = {Commun. Inf. Syst.},
	pages = {221-252},
	title = {Large population stochastic dynamic games: {c}losed-loop {M}c{K}ean-{V}lasov systems and the {N}ash certainty equivalence principle},
	url = {https://api.semanticscholar.org/CorpusID:18757901},
	volume = {6},
	year = {2006}}

@article{LasryLionsI,
	author = {Jean-Michel Lasry and Pierre-Louis Lions},
	doi = {https://doi.org/10.1016/j.crma.2006.09.019},
	issn = {1631-073X},
	journal = {Comptes Rendus Mathematique},
	number = {9},
	pages = {619-625},
	title = {Jeux {\`a} champ moyen. {I} -- Le cas stationnaire},
	url = {https://www.sciencedirect.com/science/article/pii/S1631073X06003682},
	volume = {343},
	year = {2006}}

@article{LasryLionsII,
	author = {Jean-Michel Lasry and Pierre-Louis Lions},
	doi = {https://doi.org/10.1016/j.crma.2006.09.018},
	issn = {1631-073X},
	journal = {Comptes Rendus Mathematique},
	number = {10},
	pages = {679-684},
	title = {Jeux {\`a} champ moyen. {II} -- Horizon fini et contr{\^o}le optimal},
	url = {https://www.sciencedirect.com/science/article/pii/S1631073X06003670},
	volume = {343},
	year = {2006}}

@book{cardaliaguet19,
	author = {Cardaliaguet, Pierre and Delarue, Fran{\c{c}}ois and Lasry, Jean-Michel and Lions, Pierre-Louis},
	publisher = {Princeton University Press},
	title = {The master equation and the convergence problem in mean field games:(ams-201)},
	year = {2019}}

@article{CarmonaGraves,
	author = {Carmona, Ren{\'e} and Graves, Christy V},
	journal = {Dynamic Games and Applications},
	pages = {79--99},
	publisher = {Springer},
	title = {Jet lag recovery: Synchronization of circadian oscillators as a mean field game},
	volume = {10},
	year = {2020}}

@article{Hofer,
  title={Synchronization games},
  author={H{\"o}fer, Felix and Soner, H Mete},
  journal={Mathematics of Operations Research},
  volume={51},
  number={2},
  pages={1443--1462},
  year={2026},
  publisher={INFORMS}
}

@article{Orrieri,
	author = {Orrieri, Carlo and Tessitore, Gianmario and Veverka, Petr},
	journal = {Applied Mathematics \& Optimization},
	pages = {567--591},
	publisher = {Springer},
	title = {Ergodic maximum principle for stochastic systems},
	volume = {79},
	year = {2019}}

@article{Arapostathis,
	author = {Arapostathis, Ari and Biswas, Anup and Carroll, Johnson},
	journal = {Journal de Math{\'e}matiques Pures et Appliqu{\'e}es},
	number = {2},
	pages = {205--251},
	publisher = {Elsevier},
	title = {On solutions of mean field games with ergodic cost},
	volume = {107},
	year = {2017}}

@article{Delarue19,
author = {Fran{\c{c}}ois Delarue and Daniel Lacker and Kavita Ramanan},
title = {{From the master equation to mean field game limit theory: a central limit theorem}},
volume = {24},
journal = {Electronic Journal of Probability},

publisher = {Institute of Mathematical Statistics and Bernoulli Society},
year = {2019},
doi = {10.1214/19-EJP298},
URL = {https://doi.org/10.1214/19-EJP298}
}

@book{Borkar,
  title={Ergodic control of diffusion processes},
  author={Arapostathis, Ari and Borkar, Vivek S and Ghosh, Mrinal K},
  number={143},
  year={2012},
  publisher={Cambridge University Press}
}

@misc{Boucheron,
  title={Concentration inequalities: A nonasymptotic theory of independence oxford, {UK}: Oxford univ},
  author={Boucheron, S and Lugosi, G and Massart, P},
  year={2013},
  publisher={Press}
}

@article{Meszaros24,
  title={Mean field games systems under displacement monotonicity},
  author={M{\'e}sz{\'a}ros, Alp{\'a}r R and Mou, Chenchen},
  journal={SIAM Journal on Mathematical Analysis},
  volume={56},
  number={1},
  pages={529--553},
  year={2024},
  publisher={SIAM}
}

@article{Lacker16,
  title={A general characterization of the mean field limit for stochastic differential games},
  author={Lacker, Daniel},
  journal={Probability Theory and Related Fields},
  volume={165},
  number={3},
  pages={581--648},
  year={2016},
  publisher={Springer}
}

@article{Lacker20,
  title={On the convergence of closed-loop {N}ash equilibria to the mean field game limit},
  author={Lacker, Daniel},
  journal={The Annals of Applied Probability},
  volume={30},
  number={4},
  pages={1693--1761},
  year={2020},
  publisher={JSTOR}
}

@article{Fischer17,
author = {Markus Fischer},
title = {{On the connection between symmetric $N$-player games and mean field games}},
volume = {27},
journal = {The Annals of Applied Probability},
number = {2},
publisher = {Institute of Mathematical Statistics},
pages = {757 -- 810},
year = {2017},
doi = {10.1214/16-AAP1215},
URL = {https://doi.org/10.1214/16-AAP1215}
}

@article{Cirant24,
  title={Long time behavior and stabilization for displacement monotone mean field games},
  author={Cirant, Marco and M{\'e}sz{\'a}ros, Alp{\'a}r R},
  journal={arXiv preprint arXiv:2412.14903},
  year={2024}
}

@article{Cecchin26,
  title={The exponential turnpike phenomenon for mean field game systems: {W}eakly monotone drifts and small interactions},
  author={Cecchin, Alekos and Conforti, Giovanni and Durmus, Alain and Eichinger, Katharina},
  journal={Electronic Journal of Probability},
  volume={31},
  pages={1--70},
  year={2026},
  publisher={The Institute of Mathematical Statistics and the Bernoulli Society}
}

@article{CarmonaZeng,
  title={Leveraging the turnpike effect for mean field games numerics},
  author={Carmona, Ren{\'e} A and Zeng, Claire},
  journal={IEEE Open Journal of Control Systems},
  volume={3},
  pages={389--404},
  year={2024},
  publisher={IEEE}
}

@article{Feleqi13,
  title={The derivation of ergodic mean field game equations for several populations of players},
  author={Feleqi, Ermal},
  journal={Dynamic Games and Applications},
  volume={3},
  number={4},
  pages={523--536},
  year={2013},
  publisher={Springer}
}

@article{Bardi14,
  title={Linear-quadratic {N}-person and mean-field games with ergodic cost},
  author={Bardi, Martino and Priuli, Fabio S},
  journal={SIAM Journal on Control and Optimization},
  volume={52},
  number={5},
  pages={3022--3052},
  year={2014},
  publisher={SIAM}
}

@article{Rainer20,
  title={An example of multiple mean field limits in ergodic differential games},
  author={Cardaliaguet, Pierre and Rainer, Catherine},
  journal={Nonlinear Differential Equations and Applications NoDEA},
  volume={27},
  number={3},
  pages={25},
  year={2020},
  publisher={Springer}
}

@article{Lauriere22,
  title={Convergence of large population games to mean field games with interaction through the controls},
  author={Lauri{\`e}re, Mathieu and Tangpi, Ludovic},
  journal={SIAM Journal on Mathematical Analysis},
  volume={54},
  number={3},
  pages={3535--3574},
  year={2022},
  publisher={SIAM}
}

@article{Gangbo,
  title={Mean field games master equations with nonseparable {H}amiltonians and displacement monotonicity},
  author={Gangbo, Wilfrid and M{\'e}sz{\'a}ros, Alp{\'a}r R and Mou, Chenchen and Zhang, Jianfeng},
  journal={The Annals of Probability},
  volume={50},
  number={6},
  pages={2178--2217},
  year={2022},
  publisher={JSTOR}
}

@article{Barles01,
  title={Space-time periodic solutions and long-time behavior of solutions to quasi-linear parabolic equations},
  author={Barles, Guy and Souganidis, Panagiotis E},
  journal={SIAM journal on mathematical analysis},
  volume={32},
  number={6},
  pages={1311--1323},
  year={2001},
  publisher={SIAM}
}

@article{Cohen14,
  title={Ergodic {BSDE}s with jumps and time dependence},
  author={Cohen, Samuel N and Fedyashov, Victor},
  journal={arXiv preprint arXiv:1406.4329},
  year={2014}
}

@article{Ankirchner22,
  title={Long term average cost control problems without ergodicity},
  author={Ankirchner, Stefan and Engelhardt, Stefan},
  journal={Applied Mathematics \& Optimization},
  volume={86},
  number={3},
  pages={42},
  year={2022},
  publisher={Springer}
}

@article{Chassagneux22,
  title={Weak quantitative propagation of chaos via differential calculus on the space of measures},
  author={Chassagneux, Jean-Fran{\c{c}}ois and Szpruch, Lukasz and Tse, Alvin},
  journal={The Annals of Applied Probability},
  volume={32},
  number={3},
  pages={1929--1969},
  year={2022},
  publisher={JSTOR}
}

@article{Hua24,
  title={Infinite horizon {M}c{K}ean-{V}lasov {FBSDE}s and applications to mean field control problems},
  author={Hua, Tianjiao and Luo, Peng},
  journal={arXiv preprint arXiv:2403.14396},
  year={2024}
}

@article{Lin26,
  title={Path-Dependent Ergodic Optimal Control and Backward Stochastic Differential Equations},
  author={Lin, Xuyang and Lise, Mathieu and Touzi, Nizar},
  journal={arXiv preprint arXiv:2606.06757},
  year={2026}
}

@article{Meszaros25,
  title={Quantitative convergence for displacement monotone mean field games of control},
  author={Jackson, Joe and M{\'e}sz{\'a}ros, Alp{\'a}r R},
  journal={arXiv preprint arXiv:2507.17014},
  year={2025}
}
\end{document}